\documentclass{article}
\usepackage{graphicx} 

\usepackage{appendix,fullpage}
\usepackage{amsmath}
\usepackage{amsthm}
\usepackage{amssymb}
\usepackage{multirow}
\usepackage{mathtools}
\usepackage[a4paper]{geometry}
\usepackage{hyperref}
\usepackage{xcolor}
\usepackage{color}
\usepackage{float} 
\usepackage{pgfplots}
\usepgfplotslibrary{groupplots}
\pgfplotsset{compat=1.18}
\pgfmathsetmacro{\Rbis}{2.514869}
\pgfmathsetmacro{\C}{0.895587}

\newtheorem{example}{Example}
\newtheorem{remark}{Remark}
\newtheorem{assumption}{Assumption}
\newtheorem{proposition}{Proposition}
\newtheorem{definition}{Definition}
\newtheorem{corollary}{Corollary}
\newtheorem{lemma}{Lemma}

\newtheorem{theorem}{Theorem}
\newcommand{\Sd}{{\mathbb{S}^{d-1}}}
\newcommand{\VolS}{\text{Vol}\left(\Sd\right)}
\newcommand{\R}{\mathbb{R}}
\newcommand{\E}{\mathbb{E}}
\newcommand{\N}{\mathcal{N}}
\newcommand{\growth}{ r}
\newcommand{\reg}{ \mathcal{R}}
\newcommand{\search}{ \Phi}
\newcommand{\base}{\varphi}
\newcommand{\data}{\mathcal{F}}
\newcommand{\normC}{C_{\operatorname{norm}}}
\newcommand{\Tr}{\text{Tr}}

\newcommand{\mi}{m_1}
\newcommand{\mii}{m_2}
\newcommand{\miii}{m_4}

\newcommand{\mv}{m_3}
\newcommand{\mvi}{m_5}
\newcommand{\mvii}{m_6}
\newcommand{\score}[1]{s_{#1}}

\newcommand{\gnaive}[1]{g^{\mathbf{naive}}_{#1}}
\newcommand{\gdiff}[1]{g^{\mathbf{FD}}_{#1}}
\newcommand{\gmirror}[1]{g^{\mathbf{M}}_{#1}}
\newcommand{\gmirrorfd}[1]{g^{\mathbf{MFD}}_{#1}}
\newcommand{\gqdiff}[2]{g^{\mathbf{LOO},#2}_{#1}}
\newcommand{\bbN}{\mathbb{N}}
\newcommand{\Lip}{M_f}
\newcommand{\Smo}{L_f}

\newcommand{\SmoGen}{L}

\newcommand{\abg}{\alpha}
\newcommand{\bbg}{\bar{\alpha}}

\newcommand{\geng}{\mathbf{g}}
\newcommand{\Cr}{C_\growth}
\newcommand{\estg}{\hat{g}}

\newcommand{\ciao}[1]{}

\title{A Stochastic Optimization Perspective on Evolution Strategies}
\author{Hippolyte Labarri\`ere\footnote{MaLGa, DIBRIS, Universit\`a degli Studi di
Genova, Genoa, Italy.} \and Cesare Molinari\footnote{MaLGa, DIMA, Universit\`a degli Studi di
Genova, Genoa, Italy.} \and Lorenzo Rosasco \footnotemark[1] \footnote{SAIL Unit, Istituto Italiano di Tecnologia, Genoa, Italy.} \and Silvia Villa\footnotemark[2]
}
\date{}

\begin{document}

\maketitle

\begin{abstract}

Evolution strategies (ES) are among the most effective zeroth-order methods in practice. Yet their design largely relies on heuristic arguments, and theoretical results remain scattered across the literature. Here, we take a unifying stochastic optimization perspective, placing ES within the broader framework of continuous optimization. Specifically, we view ES as \emph{adaptive smoothing}:
the minimization of \(f\) is lifted to the minimization of its expectation under an elliptical location-scale search distribution, whose location and scale are both optimized, and an entropic regularization makes the lifted problem well posed. 
We first establish structural properties of the lifted objective: existence and localization of minimizers, inheritance of Lipschitz continuity, smoothness and convexity from \(f\), and an inequality converting any accuracy on the lifted objective into an accuracy on \(f\). We then derive explicit second moment and variance bounds for score-function gradient estimates (finite differences, mirrored sampling and leave-one-out baselines) for Lipschitz and smooth functions, without convexity. These bounds show that the noise grows with the distance to the solution, violating the bounded variance assumption typically used to obtain convergence guarantees, but still satisfying a Blum-Gladyshev condition. Plugging them into projected stochastic gradient descent yields explicit convergence rates and oracle complexities for covariance-adapting ES in the convex setting.
\end{abstract}

\section{Introduction}\label{sec:intro}

We consider the minimization problem
\begin{equation}\label{eq:min_f}
    \min_{x\in\R^d}f(x),
\end{equation}
where only evaluations of \(f\) are available. Among zeroth-order methods, Evolution Strategies (ES) \cite{beyer2002evolution}, and in particular the Covariance Matrix Adaptation Evolution Strategy (CMA-ES) \cite{hansen2001completely,hansen2016cma} and Natural Evolution Strategies (NES) \cite{wierstra2014natural,glasmachers2010exponential}, are among the most effective methods in practice, from black-box benchmarks to policy search in reinforcement learning \cite{salimans2017evolution}. At each iteration, an ES samples candidate points from a search distribution, typically a Gaussian \(\N(\mu,\Sigma^2)\), evaluates \(f\) at these points, and updates both the location \(\mu\) and the scale \(\Sigma\) of the distribution. Despite this practical success, the theoretical understanding of ES remains partial with results scattered in the literature. Practical ES combine a large number of mechanisms (rank-based weights, step-size and covariance adaptation through evolution paths, mirrored sampling, restarts, \ldots) whose joint analysis is out of reach. Existing guarantees either rely on drift analyses of specific variants on restricted function classes \cite{akimoto2022global}, or describe idealized continuous-time dynamics, as in the Information-Geometric Optimization (IGO) framework \cite{ollivier2017information}, without finite-time guarantees for the discrete algorithms. Recent works analyzing ES-like methods in the nonconvex setting \cite{zhao2025second,seung2026low} assume that the variance of the gradient estimates is bounded, an assumption which, as we show, does not hold in general.

A different viewpoint,  which we adopt here,  is to view ES as \emph{smoothing} methods. Gaussian smoothing replaces \(f\) by \(\mu\mapsto\E_{z\sim\N(0,I_d)}[f(\mu+\sigma z)]\), whose gradient can be estimated from function values only, and is well understood when the smoothing radius \(\sigma\) is fixed and isotropic \cite{nesterov2017random,ghadimi2013stochastic,duchi2015optimal,berahas2022theoretical}. ES go one step further, since they also optimize the shape of the smoothing: they can be seen as stochastic methods for the lifted problem
\begin{equation}\label{eq:lifted_intro}
\min_{\mu\in\R^d,\,\Sigma\in\mathcal{S}^d_{++}}\data(\mu,\Sigma):=\E_{x\sim\search_{\mu,\Sigma}}[f(x)],
\end{equation}
where \(\search_{\mu,\Sigma}\) is a location-scale search distribution, parameterized both by its mean \(\mu\) and its scaling matrix \(\Sigma\). This \emph{adaptive smoothing} viewpoint is appealing in nonconvex settings: a large scale averages out spurious local minima, in the spirit of graduated optimization and homotopy methods \cite{mobahi2015link,hazan2016graduated}, while a shrinking scale concentrates the search distribution around a minimizer. However, problem \eqref{eq:lifted_intro} is ill posed: its infimum is approached as \(\Sigma\to0\), where the search distribution degenerates into a Dirac mass and the gradient estimates blow up.

Following \cite{ye2023mirror}, we make the lifted problem well posed by adding an entropic regularization, i.e. we consider
\begin{equation}\label{eq:base_pb}
    \min_{\mu\in\R^d,\,\Sigma\in\mathcal{S}^d_{++}}\E_{x\sim\search_{\mu,\Sigma}}\left[f(x)+\beta\log\search_{\mu,\Sigma}(x)\right],\qquad\beta>0,
\end{equation}
which, for elliptical location-scale families, reduces to the minimization of \[\mathcal{L}(\mu,\Sigma):=\data(\mu,\Sigma)-\beta\log|\Sigma|.\] The entropic regularization prevents the collapse of the search distribution, and \(\beta\) tunes the trade-off between exploration and accuracy: the solutions of \eqref{eq:base_pb} approach a minimizer of \(f\) as \(\beta\to0\), so that decreasing \(\beta\) plays the role of a cooling schedule, as in simulated annealing \cite{kalai2006simulated}. Moreover, \eqref{eq:base_pb} is exactly a variational inference problem: when \(e^{-f/\beta}\) is integrable, it amounts to minimizing the Kullback-Leibler divergence between \(\search_{\mu,\Sigma}\) and the Gibbs measure proportional to \(e^{-f/\beta}\). This connects ES to Black-Box Variational Inference (BBVI) \cite{ranganath2014black,titsias2014doubly}, whose recent optimization theory \cite{domke2020smooth,domke2023provable,kim2023convergence,labarriere2026sgd} we build upon.

Unlike BBVI, where gradients of \(f\) are typically available and reparameterization estimates can be used, ES can only access function values, and therefore rely on score-function estimates of \(\nabla\data\). As we show, the variance of these estimates grows with the distance to the solution, already for quadratic functions (Example~\ref{ex:unbounded}). The classical bounded variance assumption therefore fails, and the noise instead satisfies a Blum-Gladyshev type condition \cite{blum1954approximation,gladyshev1965stochastic}, under which most standard convergence proofs do not apply directly. Establishing convergence guarantees for ES therefore requires explicit control of how this noise grows, together with an understanding of which properties of $f$ carry over to the lifted objective $\mathcal{L}$.

\paragraph{Contributions.} We provide a stochastic optimization foundation for ES seen as entropy-regularized adaptive smoothing over elliptical location-scale families.
\begin{enumerate}
    \item \textbf{Structure of the lifted problem (Section~\ref{sec:struct}).} We give conditions for the existence of minimizers of \(\mathcal{L}\), localize them away from degenerate scales, and show that Lipschitz continuity, smoothness and convexity of \(f\) are inherited by \(\mathcal{L}\). We prove that for convex \(f\), any \((\mu,\Sigma)\) satisfies
    \[f(\mu)-\min f\le\left(\sqrt{\mathcal{L}(\mu,\Sigma)-\min\mathcal{L}}+\sqrt{\beta d}\right)^2,\]
    which converts any accuracy on \(\mathcal{L}\) into an accuracy on \(f\), and shows that the bias introduced by the regularization is at most \(\beta d\) (Proposition~\ref{prop:L_to_f}).
    \item \textbf{Noise of gradient-free estimates (Section~\ref{sec:gradient_estimates}).} For Lipschitz and smooth functions, without convexity, we derive explicit second moment and variance bounds for the score-function estimates used in practice: plain, finite differences, mirrored sampling, mirrored finite differences and leave-one-out baselines. All constants are explicit in terms of the base density, with exact values for Gaussian and Laplace distributions and universal lower bounds. These bounds establish Blum-Gladyshev conditions, show that the variance is bounded only under additional constraints on the conditioning of \(\Sigma\) and Lipschitzness of \(f\), and quantify the trade-offs between estimates.
    \item \textbf{Convergence guarantees (Section~\ref{sec:convergence}).} We show that ES with these estimates is an instance of projected stochastic gradient descent with an explicit projection onto spectral constraint sets, and derive explicit convergence rates and oracle complexities in the convex Lipschitz and smooth settings.
\end{enumerate}
Our variance bounds do not rely on convexity, and we view them, together with the structural results, as building blocks for the analysis of other ES-type methods, e.g. in nonconvex settings or with natural-gradient updates.

\section{Related work}\label{sec:related}

ES were introduced by Rechenberg and Schwefel and developed into many variants \cite{beyer2002evolution}, among which CMA-ES \cite{hansen2001completely,hansen2016cma} and NES \cite{wierstra2014natural,glasmachers2010exponential} adapt a full covariance matrix; NES performs natural-gradient \cite{amari1998natural} steps on the expected fitness with rank-based utilities. ES were also shown to be competitive with reinforcement learning methods on policy search tasks \cite{salimans2017evolution}. On the theoretical side, linear convergence of ES with step-size adaptation, and covariance adaptation with bounded condition number, was proved for monotone transformations of positively homogeneous and quadratically bounded functions \cite{akimoto2022global}. The IGO framework \cite{ollivier2017information} interprets rank-based ES as discretizations of a natural-gradient flow on the parameters of the search distribution, and explicit rates for related flows were recently derived \cite{ye2025explicit}. Closest to our setting, MiNES \cite{ye2023mirror} considers an entropy-regularized Gaussian objective and characterizes its minimizers for smooth strongly convex functions with Lipschitz Hessian, and INGO \cite{lyu2021blackbox} proves convergence rates for convex functions of an implicit natural-gradient method with full Gaussian covariance. In contrast, we consider general elliptical families, the vanilla (Euclidean) gradient method with standard ES estimates, and derive the noise model from the assumptions on \(f\) instead of assuming it.

Gaussian smoothing with a fixed isotropic covariance underlies a large part of zeroth-order optimization \cite{nesterov2017random,ghadimi2013stochastic,duchi2015optimal,rando2024stochastic}; see \cite{berahas2022theoretical,bollapragada2025convergence} for comparisons of gradient approximations. Recent zeroth-order methods adapt the smoothing distribution or exploit curvature information \cite{zhao2025second,seung2026low,sholokhov2026parameter}, and their nonconvex analyses assume bounded variance of the gradient estimates. Smoothing is also the basis of graduated optimization and homotopy methods for nonconvex problems \cite{mobahi2015link,hazan2016graduated}, which motivate the adaptive smoothing viewpoint adopted here.

Minimizing the expectation of \(f\) under a parameterized distribution is known as variational optimization \cite{staines2012variational}; adding an entropy term leads to the variational inference problem of approximating the Gibbs measure \(\propto e^{-f/\beta}\), which was also exploited to design optimization methods such as the variational adaptive Newton method \cite{khan2017variational} and the Bayesian learning rule \cite{khan2023bayesian}. For BBVI with location-scale families, smoothness and convexity of the objective were established in \cite{titsias2014doubly,domke2020smooth}, and convergence of projected or proximal stochastic gradient methods with reparameterization gradients was proved in \cite{domke2023provable,kim2023convergence,labarriere2026sgd}. These works rely on gradients of \(f\); we transpose their optimization framework to score-function estimates that only use function values, which changes the noise model.

The log-derivative trick is the basis of REINFORCE \cite{williams1992simple}; see \cite{mohamed2020monte} for a review of Monte Carlo gradient estimation. Baselines reduce the variance of score-function estimates without introducing bias \cite{williams1992simple,greensmith2004variance}, and the variance-optimal constant baseline is known in closed form \cite{weaver2013optimal}. Leave-one-out baselines were introduced in \cite{salimans2014using,Kool2019Buy4R} and are used in ES \cite{qiu2025evolution}; \cite{richter2020vargrad} compares them with the estimate without baseline for large batches. We compare them with the finite-difference baseline \(f(\mu)\) at equal cost. Entropy regularization is also standard in policy optimization \cite{haarnoja2018soft}.

The Blum-Gladyshev condition \cite{blum1954approximation,gladyshev1965stochastic} allows the second moment of the gradient estimates to grow quadratically with the distance to a reference point. Convergence of stochastic gradient methods under such conditions was studied for BBVI \cite{domke2023provable,labarriere2026sgd} and more generally in \cite{alacaoglu2025towards}, and recent works address the nonconvex setting \cite{wu2026ordinary,fazla2026lower,fazla2026does,upadhyay2026beyond}.

Among population-based methods, consensus-based optimization \cite{pinnau2017consensus} and particle swarm optimization \cite{kennedy1995particle} evolve interacting particles rather than a parametric distribution; for the former, global convergence in the mean-field regime was established in \cite{fornasier2024consensus}. Zeroth-order proximal methods \cite{naldi2026convergence} use softmin weights that can be written as utility functions in our framework (Appendix \ref{app:fitness}). These methods target global optimization through different mechanisms, and their analyses do not rely on the noise model studied here.

\section{Evolution Strategies as Adaptive Smoothing}\label{sec:lifted_pb}

This paper is articulated around an interpretation of ES as adaptive smoothing methods, requiring to introduce several tools. In this section, we state the lifted problem and provide several structural properties on the corresponding loss. This includes known results from the variational inference literature as well as novel properties tailored to the setting.

\subsection{Background on elliptic location-scale distributions}\label{sec:elliptic_ls}

Although several Evolution Strategies such as CMA-ES are built specifically for Gaussian distributions \cite{hansen2016cma}, it can be generalized naturally to optimization onto elliptic location-scale densities (see, e.g., \cite{wierstra2014natural}). Such distributions are parameterized by a location vector $\mu \in \R^d$ and a positive definite scaling matrix $\Sigma \in S^d_{++}$ such that:
\begin{equation}\label{eq:loc-sca}
\forall x\in\R^d,\quad \search_{\mu,\Sigma}(x) = \frac{1}{|\Sigma|}\search\left(\Sigma^{-1}(x-\mu)\right),
\end{equation}
where $\search$ is a base probability density function (p.d.f.) defined by a one-dimensional symmetric p.d.f. $\base$:
\begin{equation}\label{eq:base_msr}
\forall x\in\R^d,\quad \search(x)=\normC\base(\|x\|),\qquad\normC = \left(\VolS\int_0^{\infty}r^{d-1}\base(r)dr\right)^{-1}.
\end{equation}
We will assume that the base density \(\base\) is locally absolutely continuous, that it satisfies \(\lim_{r\to\infty}r^{d+k}\base(r)=0\) up to \(k=4\) and that the moments \(\left(m_i(\base)\right)_{i=1}^6\) introduced in Appendix \ref{app:proof_constants_expl} are finite. We will also suppose that \(\search\) is standardized, i.e. that \(\E_{z\sim \search}[z_i]=0\) and \(\E_{z\sim\search}[z_i^2]=1\) for any \(i\in[d]\).

Given the definition of \(\search\) in \eqref{eq:base_msr}, supposing that \(\search\) is standardized is equivalent to impose that
\[{\int_0^\infty r^{d+1}\base(r)dr} =d {\int_0^\infty r^{d-1}\base(r)dr} .\]

\subsection{Entropy-regularized adaptive smoothing}\label{sec:lifting}

Given a standardized search density \(\search\) satisfying \eqref{eq:base_msr}, we consider the problem
\begin{equation}\label{eq:entrop1}\min_{\mu\in\R^d,\,\Sigma\in\mathcal{S}^d_{++}}\E_{x\sim\search_{\mu,\Sigma}}\left[f(x)+\beta\log\search_{\mu,\Sigma}(x)\right],\end{equation}
where \(\beta>0\) weights the entropy regularization. Including the entropy regularization term ensures that the optimal density is not a Dirac mass located at a global minimizer of \(f\) making the problem ill-posed (since \(\Sigma\) should belong to \(\mathcal{S}^d_{++}\)). 

Moreover, it can then be observed that, denoting \(\pi_\beta\propto\exp\left(-\frac{f}{\beta}\right)\) the Gibbs measure associated to \(f\),
\[\begin{aligned}D_{\text{KL}}\left(\search_{\mu,\Sigma}\| \pi_\beta\right)&=\E_{x\sim\search_{\mu,\Sigma}}\left[\log\search_{\mu,\Sigma}(x)\right]-\E_{x\sim\search_{\mu,\Sigma}}\left[\log\pi_\beta(x)\right]\\
&=\E_{x\sim\search_{\mu,\Sigma}}\left[\log\search_{\mu,\Sigma}(x)\right]+\frac{1}{\beta} \E_{x\sim\search_{\mu,\Sigma}}\left[f(x)\right]+\text{cst},\end{aligned}\]
where \(D_{\text{KL}}\) denotes the Kullback-Leibler divergence. A direct consequence is that solving \eqref{eq:entrop1} is equivalent to finding the couple \(\left(\mu,\Sigma\right)\) minimizing the Kullback-Leibler divergence between the admissible distributions \(\search_{\mu,\Sigma}\) and the Gibbs measure \(\pi_\beta\).

The entropy regularization term can be simplified by exploiting the structure of \(\Phi_{\mu,\Sigma}\):
\[\begin{aligned}
\E_{x\sim\search_{\mu,\Sigma}}\left[\log\search_{\mu,\Sigma}(x)\right]=\int_{\R^d}\log \search_{\mu,\Sigma}(x)\search_{\mu,\Sigma}(x)dx&=\int_{\R^d}\log\left(|\Sigma|^{-1}\search(z)\right)\search(z)dz \\&=-\log|\Sigma|+\E_{x\sim\search}\left[\log\search(x)\right].\end{aligned}
\]
Since the second term is constant w.r.t. the parameters \(\mu\) and \(\Sigma\), the problem \eqref{eq:entrop1} is equivalent to the following one:
\begin{equation}\label{eq:final_objective} \tag{P}
\min_{\mu\in\mathbb{R}^d , \Sigma\in\mathcal{S}^d_{++} }\mathcal{L}(\mu, \Sigma), \quad \text{ where }\quad \mathcal{L}(\mu, \Sigma):= \underbrace{\E_{x \sim \search_{\mu,\Sigma}}[f(x)]}_{:=\data(\mu,\Sigma)} \underbrace{- \beta \log |\Sigma|}_{:=\reg(\Sigma)}.
\end{equation}

\subsection{Structural properties of the lifted problem}\label{sec:struct}

As stated in the previous section, the entropy regularization allows us to avoid pathological case where an optimal density would shrink to a Dirac mass, making the problem ill-posed. We make this observation formal by stating the existence of a solution to \eqref{eq:final_objective} under minimal conditions on \(f\) and \(\search\). This result is a direct application of \cite[Theorem~1]{labarriere2026sgd}.

\begin{theorem}[Well-posedness of \eqref{eq:final_objective}]\label{thm:existence}
    Let \(f:\R^d\to \R\) be a continuous function satisfying the following assumption for some \(\growth>0\):
    \[\exists(c_1,c_2)\in\R^+_*\times\R,~\forall x\in\R^d,\quad f(x)\ge c_1\|x\|^\growth-c_2,\]
    and assume that the base distribution \(\search:\R^d\to\R\) defined by \eqref{eq:base_msr} is standardized. Suppose that \(\beta>0\) and either \(\growth=2\) or \(\search\) is log-concave, then the function \(\mathcal{L}\) defined in \eqref{eq:final_objective} has at least one global minimizer on \(\R^d\times\mathcal{S}^d_{++}\).
\end{theorem}

Below, we gather several geometry properties that propagate from \(f\) to \(\mathcal{L}\). The first three statements were stated in the context of variational inference while the fourth point is proved in Appendix~\ref{sec:proof_lipschitz}.

\begin{proposition}[Geometry of \(\mathcal{L}\)]\label{prop:properties}\label{prop:lipschitz}
    Let \(f:\R^d\to\R\) and \(\search:\R^d\to\R\) be defined by \eqref{eq:base_msr}.
    \begin{enumerate}
        \item \textbf{Convexity} \cite[Proposition~1]{titsias2014doubly}: if \(f\) is convex, then \(\mathcal{L}\) is jointly convex in \((\mu,\Sigma)\).
        \item \textbf{Strong convexity} \cite[Theorem~9]{domke2020smooth}: if \(f\) is \(m\)-strongly convex and \(\search\) is log-concave and standardized, then \(\data\) is jointly \(m\)-strongly convex in \((\mu,\Sigma)\).
        \item \textbf{Smoothness} \cite[Theorem~11]{domke2020smooth}: if \(f\) is \(\Smo\)-smooth for some \(\Smo>0\) and \(\search\) is standardized, then any minimizer of \(\mathcal{L}\) belongs to
        \begin{equation}\label{eq:Theta_L}\hat\Theta_{\Smo,\beta}=\left\{(\mu,\Sigma)\in\R^d\times\mathcal{S}^d_{++},~\sigma_{\min}(\Sigma)\ge\sqrt{\frac{\beta}{\Smo}}\right\},\end{equation}
        and \(\mathcal{L}\) is \(2\Smo\)-smooth on \(\hat\Theta_{\Smo,\beta}\).
        \item \textbf{Lipschitz continuity} (Appendix~\ref{sec:proof_lipschitz}): if \(f\) is \(\Lip\)-Lipschitz for some \(\Lip>0\) and \(\search\) is standardized, then \(\data\) is \(\Lip\)-Lipschitz, any minimizer of \(\mathcal{L}\) belongs to
        \begin{equation}\label{eq:Theta_Lip}\Theta_{\Lip,\beta}=\left\{(\mu,\Sigma)\in\R^d\times\mathcal{S}^d_{++},~\sigma_{\min}(\Sigma)\ge\frac{\beta}{\Lip}\right\},\end{equation}
        and \(\mathcal{L}\) is \(2\Lip\)-Lipschitz w.r.t. the metric \(\Pi=\operatorname{diag}(I_d,\,dI_{d^2})\) on \(\Theta_{\Lip,\beta}\).
    \end{enumerate}
\end{proposition}

By including a regularization term \(\reg\) in the loss function \(\mathcal{L}\), the corresponding minimization problem is well-posed under minimal assumptions (Theorem~\ref{thm:existence}) but strictly differs from the minimization of \(f\). Indeed, denoting \(\left(\mu^*,\Sigma^*\right)\in\arg\min\mathcal{L}\), it is not true in general that \(\mu^*\in\arg\min f\) when \(\beta>0\).

We give below a fundamental inequality bridging the suboptimality gap in \(f\) and in \(\mathcal{L}\) in the convex setting. The proof is given in Appendix \ref{app:proof_L_to_f}.

\begin{proposition}\label{prop:L_to_f}
    Let $f:\R^d\to\R$ be a convex and either continuously differentiable or \(\Lip\)-Lipschitz function and \(\search\) be defined as in \eqref{eq:base_msr}. Assume that $f$ and \(\mathcal{L}\) defined in \eqref{eq:final_objective} admit a global minimizer, respectively $x^* \in \R^d$ and \(\theta^*=\left(\mu^*,\Sigma^*\right)\in\R^d\times\mathcal{S}^d_{++}\). Then, for any \((\mu,\Sigma)\in\R^d\times\mathcal{S}^d_{++}\), it holds that
    \begin{equation}\label{eq:bridge_error}
        f(\mu)-f(x^*)\le\left(\sqrt{\mathcal{L}(\mu,\Sigma)-\mathcal{L}\left(\mu^*,\Sigma^*\right)}+\sqrt{\beta d}\right)^2.
    \end{equation}
\end{proposition}

Inequality \eqref{eq:bridge_error} is crucial since it allows to derive rates on the error in \(f\) based on rates on \(\mathcal{L}\). For instance, given a target precision \(\varepsilon>0\), Proposition \ref{prop:L_to_f} ensures that:
\[
\begin{gathered}
    \beta=\frac{\varepsilon}{4d}\quad \text{and}\quad 
    \mathcal{L}(\mu,\Sigma)-\mathcal{L}(\mu^*,\Sigma^*)\le\frac{\varepsilon}{4}
\end{gathered} \quad\implies\quad f(\mu)-f(x^*)\le\varepsilon.
\]
Proposition \ref{prop:L_to_f} also implies the following inequality relating the optimal points \(\mu^*\) and \(x^*\)\footnote{Note that this inequality is obtained as a step of the proof of Proposition \ref{prop:L_to_f} (see Lemma \ref{lem:opt_pts}).}:
\[f(\mu^*)-f(x^*)\le\beta d.\]
It is worth noticing that a weaker inequality can be found in \cite[Theorem~3]{ye2023mirror}, where \(f\) is assumed to be strongly convex. Moreover, Proposition \ref{prop:L_to_f} allows considering nonsmooth Lipschitz functions as detailed in Remark \ref{rmk:nonsmooth} in Appendix \ref{app:proofs_struct}.

Given the above result, one can derive stronger guarantees by supposing that \(f\) satisfies some growth condition, as stated below. The proof is given in Appendix \ref{app:proof_charac1}.

\begin{proposition}\label{prop:bound_sigma_gamma}
    Let $f:\R^d\to\R$ be a continuously differentiable and convex function. Assume that $f$ admits a unique global minimizer $x^* \in \R^d$ and satisfies the following growth condition: there exist \(\growth\ge1\) and \(\Cr > 0\) such that for any \(x \in \R^d\),
    \[ f(x) - f(x^*) \ge \Cr\|x - x^*\|^\growth. \]
    Assume that the base distribution $\search$ defined in \eqref{eq:base_msr} is standardized and let $m_\growth = \E_{z\sim\search}[|z_1|^\growth]$. If $(\mu^*, \Sigma^*)$ is a critical point of $\mathcal{L}$ defined in \eqref{eq:final_objective}, then
    \begin{equation*}
        \|\mu^* - x^*\| \le \left(\frac{\beta d}{\Cr}\right)^{\frac{1}{\growth}} \quad \text{and} \quad \|\Sigma^*\|_F \le \frac{2\sqrt{d}}{m_\growth^{1/\growth}} \left(\frac{\beta d}{\Cr}\right)^{\frac{1}{\growth}}.
    \end{equation*}
\end{proposition}

Proposition \ref{prop:bound_sigma_gamma} illustrates the influence of the regularization parameter \(\beta\) on the solution of \(\mathcal{L}\). By making \(\beta\) tend to \(0\), one recovers that \(\mu^*\to x^*\) and the norm of \(\Sigma^*\) collapses leading to an optimal distribution \(\search_{\mu^*,\Sigma^*}\) which approaches a delta distribution centered in \(x^*\) as discussed above. 

In the nonconvex case, relating any critical point \(\left(\mu^*,\Sigma^*\right)\) of \(\mathcal{L}\) to a critical point \(\bar x\) of \(f\) is far from trivial. It is however possible to get a control on the distance from an optimal \(\mu^*\) to a minimizer \(x^*\) of \(f\) given a weak growth condition around this minimizer (and the smoothness of \(f\)). It also allows to bound the norm of \(\Sigma^*\). The proof can be found in Appendix \ref{app:proof_charac2}.

\begin{proposition}\label{prop:nonconvex_sigma_bound}
    Let $f:\R^d\to\R$ be an $L$-smooth function and suppose that there exist $c_1 > 0$ and $c_2 \ge0$ such that for any $x \in \R^d$,
    \begin{equation}\label{eq:weak_growth}
    f(x) -f(x^*) \ge c_1 \|x-x^*\|^2 - c_2,\end{equation}
    for some minimizer \(x^*\in\R^d\) of \(f\). Assume that the base distribution $\search$ is standardized. If $(\mu^*, \Sigma^*)$ is a global minimizer of the objective $\mathcal{L}$ defined in \eqref{eq:final_objective}, then
    \begin{equation*}
        \|\mu^*-x^*\|^2+\frac{1}{2}\|\Sigma^*\|^2_F\le\frac{1}{c_1}\left(c_2+\frac{\beta d}{2}\log \frac{L}{c_1}\right).
    \end{equation*}
\end{proposition}

\begin{figure}[H]
    \centering
    \begin{tikzpicture}[
  declare function={
    bump(\x,\m,\s) = \C/\s*exp(-1/(1-((\x-\m)/(\Rbis*\s))^2));
    fone(\t)       = \t^2 + 5*sin(deg(\t))^2;
    ftwo(\x)       = fone(max(abs(\x)-1,0));
  }]
\begin{groupplot}[
  group style={group size=2 by 2, horizontal sep=1.6cm, vertical sep=0.9cm,
               x descriptions at=edge bottom},
  width=6.5cm, height=4.2cm, axis lines=middle, samples=401,
  tick label style={font=\scriptsize}, label style={font=\small},
]
\nextgroupplot[domain=-4:4, xmin=-4.3, xmax=4.3, ymin=-1, ymax=22]
\addplot[dashed, gray] {x^2};
\addplot[thick, blue!70!black] {fone(x)};
\addplot[only marks, mark=*, mark size=1.6pt, red] coordinates {(0,0)};
\nextgroupplot[domain=-5:5, xmin=-5.3, xmax=5.3, ymin=-1, ymax=22]
\addplot[dashed, gray] {x^2/2-1};
\addplot[thick, blue!70!black] {ftwo(x)};
\addplot[ultra thick, red, domain=-1:1] {0};
\nextgroupplot[xmin=-4.3, xmax=4.3, ymin=0, ymax=2.5,
  xlabel={$x$}]
\addplot[thick, orange!40,        domain={-0.999*\Rbis*0.9}:{0.999*\Rbis*0.9}]   {bump(x,0,0.9)};
\addplot[thick, orange!70,        domain={-0.999*\Rbis*0.4}:{0.999*\Rbis*0.4}]   {bump(x,0,0.4)};
\addplot[thick, orange!100!black, domain={-0.999*\Rbis*0.15}:{0.999*\Rbis*0.15}] {bump(x,0,0.15)};
\nextgroupplot[xmin=-5.3, xmax=5.3, ymin=0, ymax=1.2, xlabel={$x$}, axis on top]
\fill[red!10] (axis cs:-1,0) rectangle (axis cs:1,1.2);
\addplot[thick, orange!40,        domain={-0.999*\Rbis*0.55}:{0.999*\Rbis*0.55}] {bump(x,0,0.55)};
\addplot[thick, orange!100!black, domain={-0.999}:{0.999}]                {bump(x,0,1/\Rbis)};
\end{groupplot}
\end{tikzpicture}
    \caption{Left: $c_2=0$ with $f(x)=x^2+5\sin^2 x$; right: $c_2>0$ with
$f(x)=g\big((|x|-1)_+\big)$, $g(t)=t^2+5\sin^2 t$. Top: $f$ (solid) and the
lower bound $c_1x^2-c_2$ (dashed); the set of minimizers is shown in red.
Bottom: illustrative bump densities, darker for smaller $\beta$. On the left they
collapse onto the unique minimizer as $\beta\to0$; on the right they stay
supported on the whole plateau (shaded) for any small $\beta$.}
    \label{fig:min}
\end{figure}
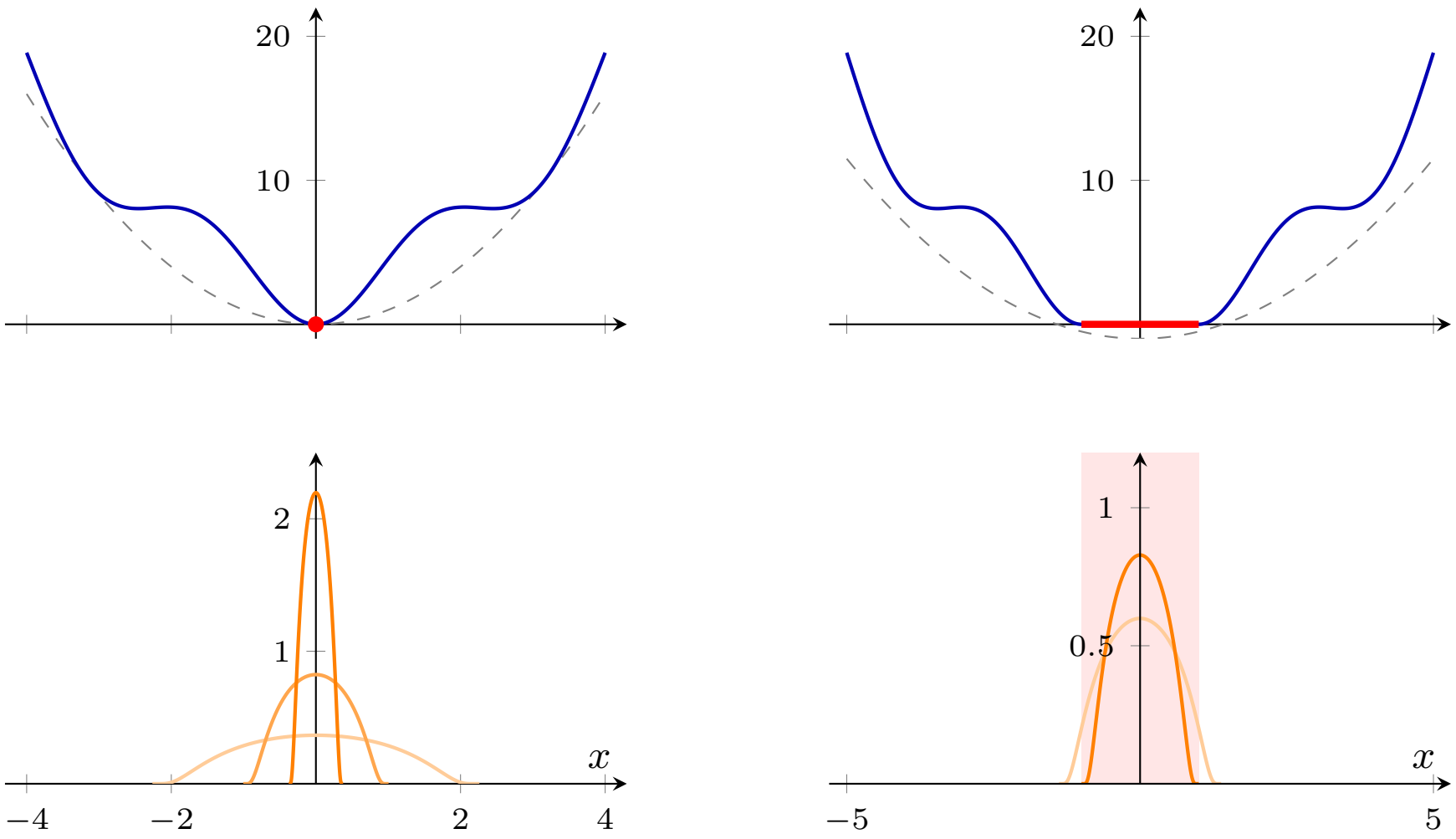

As shown in Figure \ref{fig:min}, when \(c_2=0\), assuming \eqref{eq:weak_growth} implies the uniqueness of the minimizer \(x^*\) of \(f\) together with its quadratic growth. Despite the nonconvex nature of \(f\), this implies that setting the entropy parameter \(\beta\) close to \(0\) makes the optimal density \(\search_{\mu^*,\Sigma^*}\) shrink to a delta at \(x^*\). If \(c_2>0\), the function \(f\) can admit a plateau of minimizers and without further assumptions on \(\search\), it is not possible to guarantee that any optimal density shrinks to a delta when \(\beta \to0\).

\section{Approximating the gradient with derivative-free estimates} 
\label{sec:gradient_estimates}

As stated in Section \ref{sec:lifted_pb}, we propose to write Evolution Strategies as methods solving the problem \eqref{eq:final_objective}. In this regard, the structural properties of \(\mathcal{L}\) motivate studying gradient-based approaches. 

\subsection{Gradient formulation}

Recall that we aim at minimizing the objective function \(\mathcal{L}\) defined as \(\mathcal{L}(\mu,\Sigma)=\data(\mu,\Sigma)+\reg(\Sigma)\) where \(\data:\mu,\Sigma\mapsto \E_{x\sim\search_{\mu,\Sigma}}\left[f(x)\right]\) and \(\reg:\Sigma\mapsto-\beta\log|\Sigma|\).

First, note that the gradient of \(\reg\) has a closed form: \(\nabla \reg(\Sigma)=-\beta\Sigma^{-1}\). As a consequence, the challenge of computing \(\nabla_{\mu,\Sigma}\mathcal{L}\) is essentially due to that of computing \(\nabla\data_{\mu,\Sigma}\). Estimating such gradients is a rich topic of research, we refer to \cite{mohamed2020monte} for a complete review.

Evolution Strategies only leverage function evaluations and, consequently, we consider gradient-free estimates of \(\nabla_{\mu,\Sigma} \data\). In this purpose, we build upon the following formulation of the gradient of \(\data\), exploiting the \emph{log trick} (also known as the \emph{REINFORCE trick} in the Reinforcement Learning literature \cite{williams1992simple}):
\begin{equation}\begin{aligned}\label{eq:log_trick}
    \nabla_{\mu,\Sigma}\data(\mu,\Sigma)=\int_{\R^d}f(x)\nabla_{\mu,\Sigma}\search_{\mu,\Sigma}(x)dx&=\int_{\R^d}f(x)\nabla_{\mu,\Sigma}\log\search_{\mu,\Sigma}(x)\search_{\mu,\Sigma}(x)dx\\&=\E_{x\sim\search_{\mu,\Sigma}}\left[f(x)\nabla_{\mu,\Sigma}\log\search_{\mu,\Sigma}(x)\right].\end{aligned}
\end{equation}
This expression of the gradient relies on the score function through the term \(\nabla_{\mu,\Sigma}\log\search_{\mu,\Sigma}(x)\) which, given the properties of elliptic location-scale families, can be written \(\nabla_{\mu,\Sigma}\log\search_{\mu,\Sigma}(\mu+\Sigma z)\) where \(z\sim\search\). For the sake of conciseness, we will use the following notation for the score
\[\begin{gathered}\score{\mu}(\mu+\Sigma z)=\bigl.\frac{\partial}{\partial\bar\mu}\left(\log\search_{\bar\mu,\bar\Sigma}(\bar x)\right)\bigr|_{\bar\mu=\mu,~\bar\Sigma=\Sigma,~\bar x=\mu+\Sigma z}~,\\
\score{\Sigma}(\mu+\Sigma z)=\bigl.\frac{\partial}{\partial\bar\Sigma}\left(\log\search_{\bar\mu,\bar\Sigma}(\bar x)\right)\bigr|_{\bar\mu=\mu,~\bar\Sigma=\Sigma,~\bar x=\mu+\Sigma z}~,
\end{gathered}\]
which leads to the following reference expression for \(\nabla_{\mu,\Sigma}\data\):
\[\nabla_{\mu,\Sigma}\data(\mu,\Sigma)=\E_{z\sim\search}\left[f(\mu+\Sigma z)\score{\mu,\Sigma}(\mu+\Sigma z)\right].\]
It follows that, as long as the score can be computed, \(\nabla_{\mu,\Sigma}\data(\mu,\Sigma)\) can be estimated via Monte Carlo estimates, sampling from \(\search\).

Since we consider elliptic location-scale distributions, the score function is available in closed-form and only depends on the base density \(\base\). Indeed, elementary computations show that for any \(\mu\in\R^d\), \(\Sigma\in \mathcal{S}^d_{++}\) and \(z\in\R^d\),
\begin{equation}\label{eq:score}\begin{gathered}\quad \score{\mu}(\mu+\Sigma z)=-\Sigma^{-1}\frac{z}{\|z\|}\frac{\base'(\|z\|)}{\base(\|z\|)},\\\score{\Sigma}(\mu+\Sigma z)=-\Sigma^{-1}\left(I_d+\frac{zz^T}{\|z\|}\frac{\base'(\|z\|)}{\base(\|z\|)}\right).\end{gathered}\end{equation}
We point out that the above expression of \(\score{\Sigma}\) is the unconstrained derivative in \(\Sigma\). Since \(\mathcal{S}^d_{++}\) is open in \(\mathcal{S}^d\), the gradient for the Frobenius inner product on \(\mathcal{S}^d\) is its symmetric part \(S^{\text{sym}}_{\Sigma}=\frac{S_{\Sigma}+S_{\Sigma}^T}{2}\), as \(\langle S_{\Sigma},H\rangle_F=\langle S^{\text{sym}}_{\Sigma},H\rangle_F\) for any \(H\in\mathcal{S}^d\) \cite{srinivasan2023gradient}. We keep the unconstrained score in the manuscript for the sake of clarity, since it has no impact on our analysis. First, since \(\|S^{\text{sym}}_{\Sigma}\|_F\le\|S_{\Sigma}\|_F\) pointwise, the moments of \(\score{\Sigma}\) given in Proposition~\ref{prop:score_values} upper-bound those of \(S^{\text{sym}}_{\Sigma}\) (taking \(\Gamma\succeq 0\) in item 5), with equality when \(\Sigma\propto I_d\). Second, the gradient estimates are implicitly symmetrized in Section~\ref{sec:cvg_statements} when projecting onto \(\mathcal{K}\subset\mathcal{S}^d\): for any \(A\in\R^{d\times d}\), the Frobenius projection satisfies \(\mathcal{P}_{\mathcal{K}}(A)=\mathcal{P}_{\mathcal{K}}\bigl(\frac{A+A^T}{2}\bigr)\).

\begin{example}[Gaussian case]
    In the case of normal distributions, we define the base distribution as \[\base:r\mapsto\frac{1}{\sqrt{2\pi}}\exp\left(-\frac{r^2}{2}\right).\]
    It follows that for any \(r\ge0\), \(\frac{\base'(r)}{\base(r)}=-r\) and consequently the score function of the parameterized normal distribution \(\search_{\mu,\Sigma}\) satisfies for any \(z\in\R^d\)
    \[\score{\mu}(\mu+\Sigma z)=\Sigma^{-1}z,\quad \score{\Sigma}(\mu+\Sigma z)=\Sigma^{-1}(zz^T-I_d).\]
\end{example}

\begin{remark}[Baseline]\label{rmk:integral_score}
    An important property of the score function is that its integral over \(\R^d\) is null:
    \[\int_{\R^d}\score{\mu,\Sigma}(x)\search_{\mu,\Sigma}(x)dx=\int_{\R^d}\nabla_{\mu,\Sigma}\search_{\mu,\Sigma}(x)dx=\nabla_{\mu,\Sigma}\underbrace{\int_{\R^d}\search_{\mu,\Sigma}(x)dx}_{=1}=0.\]
    Consequently, for any \(b\in\R\), it holds that
    \[\E_{x\sim\search_{\mu,\Sigma}}\left[f(x)\score{\mu,\Sigma}(x)\right]=\E_{x\sim\search_{\mu,\Sigma}}\left[\left(f(x)-b\right)\score{\mu,\Sigma}(x)\right].\]
    This allows building unbiased estimates while reducing the variance of the estimator by selecting a well-chosen parameter \(b\), called \emph{baseline} \cite{williams1992simple,greensmith2004variance,mohamed2020monte}. From the Reinforcement Learning literature \cite{weaver2013optimal}, we know that the baseline \(b^*\) optimizing the variance can be written:
    \[b^*=\frac{\E_{x\sim\search_{\mu,\Sigma}}\left[f(x)\|\score{\mu,\Sigma}(x)\|^2\right]}{\E_{x\sim\search_{\mu,\Sigma}}\left[\|\score{\mu,\Sigma}(x)\|^2\right]}.\]
    Note that this optimal value is not explicit and should be estimated in practice.
\end{remark}

\begin{remark}[Reparameterization gradient]
The gradient of \(\data\) can be written according to \(\nabla f\) by applying the \emph{reparameterization trick} \cite{salimans2013fixed,kingma2014autoencoding}. More specifically, observing that since \[\data(\mu,\Sigma)=\E_{z\sim\search}\left[f(\mu+\Sigma z)\right],\]
one can write that
\[\nabla_{\mu,\Sigma}\data(\mu,\Sigma)=\E_{z\sim\search}\left[\nabla_{\mu,\Sigma}\left(f\circ T_{\mu,\Sigma}\right)(z)\right],\quad T_{\mu,\Sigma}:z\mapsto\mu+\Sigma z.\]
By applying the chain rule, it is then straightforward to get that
\[\nabla_\mu\data(\mu,\Sigma)=\E_{z\sim\search}\left[\nabla f(\mu+\Sigma z)\right],\quad \nabla_{\Sigma}\data(\mu,\Sigma)=\E_{z\sim\search}\left[\nabla f(\mu+\Sigma z)z^T\right].\]
Approximating these expectations by sampling from \(\search\) is an efficient strategy, resulting in a smaller variance than the previous estimate. It is however relying on evaluations of \(\nabla f\). As this work focuses on gradient free methods, this class of estimates will not be considered. Our analysis for such estimates is covered in \cite{domke2023provable,labarriere2026sgd} in the context of Variational Inference.
\end{remark}

\begin{remark}[Stein's lemma]\label{rmk:stein}
Note that in the gaussian case, an important property of the gradient of \(\data\) is due to Stein's lemma \cite{stein1972bound,stein1981estimation,opper2009variational}. Indeed, it holds that
\begin{equation}\label{eq:stein}
    \nabla_\mu \data(\mu,\Sigma) = \E_{x \sim \search_{\mu,\Sigma}}[\nabla f(x)], \quad
    \nabla_\Sigma \data(\mu,\Sigma) = \E_{x \sim \search_{\mu,\Sigma}}[\nabla^2 f(x)] \Sigma.
\end{equation}
\end{remark}

\subsection{Derivative-free gradient estimates}

In this section, we introduce several derivative-free estimates of \(\nabla_{\mu,\Sigma}\data\) that will be studied later on. We focus on \(\data\) since the gradient of the regularization term is available in closed form (see Remark \ref{rmk:full_grad}). Following the discussion of the previous section, the gradient of \(\data\) can be written as follows:
\[\nabla_{\mu,\Sigma}\data(\mu,\Sigma)=\E_{z\sim\search}\left[f(\mu+\Sigma z)\score{\mu,\Sigma}(\mu+\Sigma z)\right].\]

A straightforward unbiased gradient estimate is therefore given by \(\gnaive{\mu,\Sigma}\) which, for a given \(z\sim\search\), is defined by
\begin{equation}\label{eq:gnaive}
    \gnaive{\mu,\Sigma}(\mu,\Sigma;z):=f(\mu+\Sigma z)\score{\mu,\Sigma}(\mu+\Sigma z).
\end{equation}
More generally, for any baseline \(b\in\mathbb{R}\) independent of \(z\), one can consider the estimate
\[\left(f(\mu+\Sigma z)-b\right)\score{\mu,\Sigma}(\mu+\Sigma z).\]
As discussed in Remark \ref{rmk:integral_score}, the expectation \(\E_{x\sim\search_{\mu,\Sigma}}[\score{\mu,\Sigma}(x)]\) is equal to \(0\) and consequently, such an estimate remains unbiased. The estimate \(\gnaive{\mu,\Sigma}\) corresponds to \(b=0\). Choosing instead the centered function evaluation \(b=f(\mu)\), we obtain the finite differences estimate \(\gdiff{\mu,\Sigma}\):
\begin{equation}\label{eq:gdiff}
    \gdiff{\mu,\Sigma}(\mu,\Sigma;z):=\left(f(\mu+\Sigma z)-f(\mu)\right)\score{\mu,\Sigma}(\mu+\Sigma z).
\end{equation}

Since \(\search\) is a radial density, \(z\) and \(-z\) have the same distribution, and we get that the mirror estimate \(\gmirror{\mu,\Sigma}\) defined as
\begin{equation}\label{eq:gmirror}
    \gmirror{\mu,\Sigma}(\mu,\Sigma;z):=\frac{1}{2}\left(\gnaive{\mu,\Sigma}(\mu,\Sigma;z)+\gnaive{\mu,\Sigma}(\mu,\Sigma;-z)\right),
\end{equation}
and the mirror finite differences estimate \(\gmirrorfd{\mu,\Sigma}\) defined as
\begin{equation}\label{eq:gmirrorfd}
    \gmirrorfd{\mu,\Sigma}(\mu,\Sigma;z):=\frac{1}{2}\left(\gdiff{\mu,\Sigma}(\mu,\Sigma;z)+\gdiff{\mu,\Sigma}(\mu,\Sigma;-z)\right),
\end{equation}
are both unbiased estimates. This construction is known as antithetic, or mirrored, sampling \cite{brockhoff2010mirrored,salimans2017evolution}: pairing \(z\) with \(-z\) negatively correlates the two function evaluations, which reduces the variance when \(f\) is close to linear around \(\mu\).

\begin{remark}[Developing the mirror estimates]
    Following \eqref{eq:score}, it holds that \(z\mapsto\score{\mu}(\mu+\Sigma z)\) and \(z\mapsto\score{\Sigma}(\mu+\Sigma z)\) are respectively odd and even. This allows us to write that, given \(z\sim\search\),
    \[\gmirror{\mu}(\mu,\Sigma;z)=\gmirrorfd{\mu}(\mu,\Sigma;z)=\frac{f(\mu+\Sigma z)-f(\mu-\Sigma z)}{2}\score{\mu}(\mu+\Sigma z),\]
    recovering a known gradient estimator \cite{duchi2015optimal,nesterov2017random,gao2022generalizing}. For the scaling parameter \(\Sigma\), those estimates differ and we have that
    \[\gmirror{\Sigma}(\mu,\Sigma;z)=\frac{f(\mu+\Sigma z)+f(\mu-\Sigma z)}{2}\score{\Sigma}(\mu+\Sigma z),\]
    \begin{equation}\label{eq:mfd_hessian}\gmirrorfd{\Sigma}(\mu,\Sigma;z)=\frac{f(\mu+\Sigma z)-2f(\mu)+f(\mu-\Sigma z)}{2}\score{\Sigma}(\mu+\Sigma z).\end{equation}
\end{remark}

We will consider the above estimates and their minibatch version which we define as follows. For a given gradient estimate \(\geng_{\mu,\Sigma}\), we define the \(N\)-samples gradient estimate as
\begin{equation}\label{eq:MC}
    \geng^{N}_{\mu,\Sigma}\left(\mu,\Sigma;\left(z_i\right)_{i=1}^N\right)=\frac{1}{N}\sum_{i=1}^N\geng_{\mu,\Sigma}(\mu,\Sigma;z_i),\qquad z_1,\dots,z_N\overset{\text{i.i.d.}}{\sim}\search.
\end{equation}
In the minibatch setting, the baseline can also be estimated from the samples themselves. Introduced in \cite{salimans2014using} in the context of variational Bayes and then in \cite{Kool2019Buy4R} for RL, the leave-one-out baseline reduces the variance of minibatch estimates at no additional cost in terms of function evaluations. Given \(N\geq2\) i.i.d. samples \(z_i\sim\search\), the leave-one-out estimate is defined as
\begin{equation}\label{eq:gloo}
    \gqdiff{\mu,\Sigma}{N}\left(\mu,\Sigma;\left(z_i\right)_{i=1}^N\right)=\frac{1}{N}\sum_{i=1}^N\left(f(\mu+\Sigma z_i)-\bar f_{-i}\right)\score{\mu,\Sigma}(\mu+\Sigma z_i),
\end{equation}
where \(\bar f_{-i}:=\frac{1}{N-1}\sum_{j\neq i}f(\mu+\Sigma z_j)\). Since \(\bar f_{-i}\) is independent of \(z_i\), \(\gqdiff{\mu,\Sigma}{N}\) is unbiased. Note that, unlike the previous estimates, \(\gqdiff{\mu,\Sigma}{N}\) is not of the form \eqref{eq:MC}. This estimate can be used in Evolutionary Strategies \cite{qiu2025evolution} and, under mild conditions, provably has a lower variance than the minibatch version of \(\gnaive{\mu,\Sigma}\) while remaining unbiased (see \cite{richter2020vargrad}).

Note that for \(N\) samples, each gradient estimate introduced before has a different oracle complexity (number of function evaluations required):
\begin{table}[H]
    \caption{Number of function evaluations required to compute a \(N\)-samples gradient estimate.}
    \label{tab:oracle_complexity}
    \centering
    \begin{tabular}{c|ccccc}
        \textbf{Gradient estimate} & \(\gnaive{}\) & \(\gdiff{}\) & \(\gmirror{}\) & \(\gmirrorfd{}\) & \(\gqdiff{}{N}\) \\
        \hline
        \textbf{Oracle complexity} & \(N\) & \(N+1\) & \(2N\) & \(2N+1\) & \(N\)\\
    \end{tabular}
\end{table}

\begin{remark}[Estimating \(\nabla_{\mu,\Sigma}\mathcal{L}\)]\label{rmk:full_grad} The estimates above target \(\nabla_{\mu,\Sigma}\data\), whereas the algorithm requires the gradient of the full objective \(\mathcal{L}=\data+\reg\). The gradient of the regularization term is available in closed form since for any \(\Sigma\in\mathcal{S}^d_{++}\), \(\nabla\reg(\Sigma)=-\beta\Sigma^{-1}\). Hence, given an unbiased estimate \(\geng_{\mu,\Sigma}\) of \(\nabla_{\mu,\Sigma}\data\), an unbiased estimate \(\bar\geng_{\mu,\Sigma}\) of \(\nabla_{\mu,\Sigma}\mathcal{L}\) is given by
\begin{equation}\label{eq:full_grad}
    \bar{\geng}_\mu(\mu,\Sigma;z)=\geng_\mu(\mu,\Sigma;z),\qquad\bar{\geng}_\Sigma(\mu,\Sigma;z)=\geng_{\Sigma}(\mu,\Sigma;z)-\beta\Sigma^{-1}.
\end{equation}
Since \(\bar\geng_{\mu,\Sigma}-\nabla_{\mu,\Sigma}\mathcal{L}=\geng_{\mu,\Sigma}-\nabla_{\mu,\Sigma}\data\), the variance bounds derived for \(\geng_{\mu,\Sigma}\) apply verbatim to \(\bar\geng_{\mu,\Sigma}\), while its second moment involves the additional deterministic term \(-\beta\Sigma^{-1}\) (see Appendix~\ref{app:app_bg}). Note that \(\nabla\reg\) could also be estimated rather than computed exactly, e.g.\ with the \textit{sticking the landing} estimator \cite{roeder2017sticking}.
\end{remark}


\subsection{Deriving second moment bounds for gradient estimates}\label{sec:second_moment}

In order to derive guarantees for methods built on the introduced estimates, it is necessary to compute their variance, or equivalently (in the unbiased case), their second moment. We derive such bounds, recovering a Blum-Gladyshev (BG) \cite{blum1954approximation,gladyshev1965stochastic} variance bound. More specifically, an unbiased gradient estimate \(\geng\) (i.e. such that \(\E\geng(\theta)=\nabla F(\theta)\) for any \(\theta\in\Theta\)) is said to satisfy the BG condition with parameters \((\abg,\bbg,\theta^*)\) if
\begin{equation}\tag{BG}\label{eq:BG_4}
    \forall \theta\in\Theta,\quad\E\|\geng(\theta)\|^2\le \abg\|\theta-\theta^*\|^2+\bbg.
\end{equation}

\begin{remark}[On the bounded variance assumption]\label{rmk:bounded_var}
    The Blum-Gladyshev assumption on the gradient estimates is strictly weaker than the classical bounded variance assumption, allowing the second moment to grow quadratically. It follows that the classical optimization theory does not generally hold under \eqref{eq:BG_4}, requiring further theoretical developments (see \cite{domke2023provable,alacaoglu2025towards,labarriere2026sgd}). The convergence of ES has been studied in other works in a smooth and nonconvex setting \cite{zhao2025second,seung2026low}, however supposing that the variance of the gradient estimate is bounded. The bounds demonstrated in our paper suggest that such an assumption is not satisfied without further conditions, recovering instead a \eqref{eq:BG_4} type variance noise, as illustrated by the following example.
\end{remark}

\begin{example}[Unbounded gradient estimate variance for smooth functions]\label{ex:unbounded}
    Suppose that \(f(x)=\frac{1}{2}\|x\|^2\) for any \(x\in\R^d\), which is \(\Smo\)-smooth with \(\Smo=1\), let \(\search\) be a Gaussian standardized search distribution, i.e. \(\base:r\mapsto\frac{1}{\sqrt{2\pi}}\exp\left(-\frac{r^2}{2}\right)\), and let \(\Sigma=\sigma I_d\) for some \(\sigma>0\). We recall that, for such a search distribution, the unbiased estimate \(\gmirrorfd{\mu}\) of \(\nabla_\mu\data\) writes, for any \(z\in\R^d\),
    \[\gmirrorfd{\mu}(\mu,\Sigma;z)=\frac{1}{2}\left(f(\mu+\Sigma z)-f(\mu-\Sigma z)\right)\Sigma^{-1}z=\langle\mu,\Sigma z\rangle\Sigma^{-1}z=\langle\mu,z\rangle z,\]
    so that \(\E_{z\sim\search}\|\gmirrorfd{\mu}(\mu,\Sigma;z)\|^2=\E_{z\sim\mathcal{N}(0,I_d)}\|\langle\mu,z\rangle z\|^2=(d+2)\|\mu\|^2\). Moreover, since \(\nabla f(x)=x\), we have that \(\nabla_\mu\data(\mu,\Sigma)=\E_{x\sim\search_{\mu,\Sigma}}[x]=\mu\). It follows that the variance of this gradient estimate is
    \[\E_{z\sim\search}\left\|\gmirrorfd{\mu}(\mu,\Sigma;z)-\nabla_\mu\data(\mu,\Sigma)\right\|^2=\E_{z\sim\search}\left\|\gmirrorfd{\mu}(\mu,\Sigma;z)\right\|^2-\left\|\nabla_\mu\data(\mu,\Sigma)\right\|^2=(d+1)\|\mu\|^2,\]
    which is unbounded unless it is already assumed that \(\mu\) belongs to a compact set.
\end{example}

The strategy to derive second moment bounds is straightforward. Taking the naive gradient estimate \(\gnaive{\mu,\Sigma}\), we can write that for any \(z\in\R^d\),
\[\left\|\gnaive{\mu}(\mu,\Sigma;z)\right\|^2=f(\mu+\Sigma z)^2\left\|\score{\mu}(\mu+\Sigma z)\right\|^2,\quad \left\|\gnaive{\Sigma}(\mu,\Sigma;z)\right\|_F^2=f(\mu+\Sigma z)^2\left\|\score{\Sigma}(\mu+\Sigma z)\right\|_F^2.\]
As a consequence, upper bounding \(f(\mu+\Sigma z)^2\) via assumptions such as Lipschitzness or smoothness of \(f\), and using the moments of the score function \(\score{\mu,\Sigma}\) given by Proposition~\ref{prop:score_values} for a given base density \(\base\), allows us to upper bound
\[\E_{z\sim\search}\left\|\gnaive{\mu}(\mu,\Sigma;z)\right\|^2\quad\text{and}\quad\E_{z\sim\search}\left\|\gnaive{\Sigma}(\mu,\Sigma;z)\right\|_F^2.\]
In what follows, \(x^*\in\arg\min_{x\in\R^d}f(x)\) and \(\kappa(\Sigma):=\frac{\sigma_{\max}(\Sigma)}{\sigma_{\min}(\Sigma)}\) denotes the conditioning of \(\Sigma\).

\subsubsection{Lipschitz case}

Applying this strategy to Lipschitz functions leads to bounds of the following form. For \(\gdiff{}\) and \(\gmirrorfd{}\), these bounds can be strengthened and expressed w.r.t. \(\kappa(\Sigma)\), without constraining \((\mu,\Sigma)\in\Theta_{\Lip,\beta}\). The proofs can be found in Appendices~\ref{sec:proof_bounds_Lip} and~\ref{sec:proof_qfd_lip}.

\begin{theorem}[Second moment bounds for Lipschitz functions]\label{thm:bounds_Lip_light}\label{thm:bounded_Lip}\label{thm:bounds_Lip_qfd}
Let \(f:\R^d\to\R\) be a continuous function and the search distribution \(\search\) be defined by \eqref{eq:loc-sca} and standardized. Suppose that \(f\) is \(\Lip\)-Lipschitz.
\begin{enumerate}
    \item\label{it:Lip_Theta} For any \((\mu,\Sigma)\in\Theta_{\Lip,\beta}\),
    \begin{align}
        \E_{z\sim\search}\left\|\geng_{\mu}(\mu,\Sigma;z)\right\|^2&\le a_\mu\left\|\mu- x^*\right\|^2+a_\Sigma\|\Sigma\|^2_F+a_*,\label{eq:bg_lip1}\\
        \E_{z\sim\search}\left\|\geng_{\Sigma}(\mu,\Sigma;z)\right\|_F^2&\le b_\mu\left\|\mu- x^*\right\|^2+b_\Sigma\|\Sigma\|^2_F+b_*,\label{eq:bg_lip2}
    \end{align}
    with the constants of Table~\ref{tab:constant_values_Lip}.
    \item\label{it:Lip_kappa} If \(\geng\in\left\{\gdiff{},\gmirrorfd{}\right\}\), then for any \((\mu,\Sigma)\in\R^d\times\mathcal{S}^d_{++}\),
    \begin{align}
        \E_{z\sim\search}\left\|\geng_{\mu}(\mu,\Sigma;z)\right\|^2&\le (d\kappa(\Sigma)^2+2)\mathbf{C}_2\Lip^2,\label{eq:bounded_lip_mu}\\
        \E_{z\sim\search}\left\|\geng_{\Sigma}(\mu,\Sigma;z)\right\|_F^2&\le (d\kappa(\Sigma)^2+2)\mathbf{C}_4\Lip^2.\label{eq:bounded_lip_Sigma}
    \end{align}
    \item\label{it:Lip_loo}for any \(N>1\), the variances of \(\gqdiff{\mu}{N}\) and \(\gqdiff{\Sigma}{N}\) satisfy \eqref{eq:bg_lip1} and \eqref{eq:bg_lip2} on \(\Theta_{\Lip,\beta}\) with the constants of the last row of Table~\ref{tab:constant_values_Lip}. Moreover, for any \((\mu,\Sigma)\in\R^d\times\mathcal{S}^d_{++}\),
    \[\begin{gathered}\E_{(z_i)\sim\search}\left\|\gqdiff{\mu}{N}\left(\mu,\Sigma;\left(z_i\right)_{i=1}^N\right)-\nabla_\mu\data(\mu,\Sigma)\right\|^2\le \frac{1}{N}\left((\mathbf{C}_1+\mathbf{C}_2)d\kappa(\Sigma)^2+2\mathbf{C}_2 \right)\Lip^2,\\
    \E_{(z_i)\sim\search}\left\|\gqdiff{\Sigma}{N}\left(\mu,\Sigma;\left(z_i\right)_{i=1}^N\right)-\nabla_\Sigma\data(\mu,\Sigma)\right\|^2_F\le \frac{1}{N}\left((\mathbf{C}_3+\mathbf{C}_4)d\kappa(\Sigma)^2+2\mathbf{C}_4 \right)\Lip^2.\end{gathered}\]
\end{enumerate}
The constants \(\left(\mathbf{C}_i\right)_{i=1}^5\) depend on \(\base\) and are given in Table~\ref{tab:detail_Lip}. \(\mathbf{C}_1\) and \(\mathbf{C}_2\) are of order \(\Omega(d)\), and \(\mathbf{C}_3\), \(\mathbf{C}_4\) and \(\mathbf{C}_5\) are of order \(\Omega\left(d^2\right)\).
\end{theorem}

\begin{table}[H]
\caption{Constants of Theorem~\ref{thm:bounds_Lip_light}. The first two rows hold for the first statement with \((i,j,k)=(1,2,2)\) for \((a_\mu,a_\Sigma,a_*)\) and \((i,j,k)=(3,4,5)\) for \((b_\mu,b_\Sigma,b_*)\). The last row bounds the variance of the \(N\)-samples leave-one-out estimate.}\label{tab:constant_values_Lip}\label{tab:constant_values_mu}\label{tab:constant_values_Sigma}
    \centering
    \renewcommand{\arraystretch}{1.6}
    \begin{tabular}{|l|c|c|c|}
        \hline
        \textbf{Estimate \(\geng\)} & \(a_\mu\) / \(b_\mu\) & \(a_\Sigma\) / \(b_\Sigma\) & \(a_*\) / \(b_*\) \\
        \hline
        \(\gnaive{}\); \(\gmirror{\Sigma}\) & \(2\mathbf{C}_i\frac{\Lip^4}{\beta^2}\) & \(2\mathbf{C}_j\frac{\Lip^4}{\beta^2}\) & \(2\mathbf{C}_i\frac{\Lip^2}{\beta^2}f( x^*)^2+4\mathbf{C}_k\Lip^2\) \\
        \(\gdiff{}\), \(\gmirrorfd{}\); \(\gmirror{\mu}\)  & \(0\) & \(\mathbf{C}_j\frac{\Lip^4}{\beta^2}\) & \(2\mathbf{C}_k\Lip^2\) \\
        \hline
        \(\gqdiff{}{N}\) (variance) & \(0\) & \(\frac{1}{N}(\mathbf{C}_i+\mathbf{C}_j)\frac{\Lip^4}{\beta^2}\) & \(\frac{2}{N}\mathbf{C}_k\Lip^2\) \\
        \hline
    \end{tabular}
\end{table}

\begin{remark}[Role of the baseline]\label{rmk:base_lip}
    Theorem \ref{thm:bounds_Lip} provides a clear view on the role of baselines. Indeed, comparing the estimates including a baseline (\(\left\{\gdiff{},\gmirrorfd{},\gqdiff{}{N}\right\}\)) with the others (\(\left\{\gnaive{},\gmirror{}\right\}\) show the benefit of it. The corresponding estimates have indeed reduced constants, the term of order \(\|\mu-x^*\|^2\) is canceled and, as opposed to \(\gnaive{}\) and \(\gmirror{}\), no \(f(x^*)^2\) appears.
\end{remark}
\begin{remark}[\(\gdiff{}\) versus \(\gmirrorfd{}\)]\label{rmk:fd_vs_mfd}
    In the Lipschitz case, choosing \(\gmirrorfd{}\) over \(\gdiff{}\) does not offer any theoretical advantage, ensuring the same second moment bounds for a larger oracle complexity (\(2N+1\) against \(N+1\) in the \(N\)-samples case). 
\end{remark}
\begin{remark}[Recovering known bounds]
    By expressing the second moment bounds according to \(\kappa(\Sigma)\) in Theorem \ref{thm:bounds_Lip_light}, it is straightforward to recover bounds on the mean parameter \(\mu\) for a fixed smoothing, i.e. \(\Sigma=\sigma I\). By applying Table \ref{tab:detail_Lip}, we get that for a gaussian base distribution \(\base\),
    \[\E_{z\sim\search}\left\|\geng_{\mu}(\mu,\sigma I;z)\right\|^2\le d(d+2)\Lip^2.\]
    We therefore recover and tighten the \((d+4)^2\Lip^2\) bound given in \cite{nesterov2017random} for the same estimate. Note that the Laplace distribution allows to slightly improve this bound, obtaining \(d(d+1)\Lip^2\) (see Table \ref{tab:detail_Lip}).
\end{remark}
\begin{remark}[On the variance of the leave-one-out estimate]\label{rmk:gap_loo_fd}
    For Lipschitz functions, the above upper bounds favour \(\gdiff{\mu,\Sigma}\) and \(\gmirrorfd{\mu,\Sigma}\) over \(\gqdiff{\mu,\Sigma}{N}\). Indeed, the leading constants of the \(d\kappa(\Sigma)^2\) terms in the third claim of Theorem~\ref{thm:bounds_Lip_light} are \(\mathbf{C}_1+\mathbf{C}_2\) and \(\mathbf{C}_3+\mathbf{C}_4\) for the mean and scaling parameters, against \(\mathbf{C}_2\) and \(\mathbf{C}_4\) for \(\gdiff{\mu,\Sigma}\) and \(\gmirrorfd{\mu,\Sigma}\) (second claim of Theorem~\ref{thm:bounds_Lip_light}). According to Table~\ref{tab:detail_Lip}, this approximately doubles the constants for Gaussian and Laplace distributions, which the saved evaluation of \(f(\mu)\) cannot compensate, except for very small batches.

    These are, however, worst-case bounds, over both the function and the search distribution, and they are not equally sharp. The bound for \(\gdiff{}\) is attained, up to the final step involving \(\kappa(\Sigma)\), by \(f=\Lip\|\cdot-\mu\|\). In contrast, the analysis of \(\gqdiff{}{N}\) in Appendix~\ref{app:proof_qd} discards negative terms of the exact variance and bounds \((f_i-f_j)^2\) pointwise, which ignores the fact that the leave-one-out baseline removes the smoothing bias \(\E_i[f_i]-f(\mu)\). Appendix~\ref{app:comp_fd_loo} gives an exact comparison at equal cost, together with an example where \(\gqdiff{}{N+1}\) has a smaller variance than \(\gdiff{}\) with \(N\) samples for every \(N\).
\end{remark}

\subsubsection{Smooth case}

We suppose now that \(f\) is \(\Smo\)-smooth, i.e. that for any \((x,y)\in\R^d\times \R^d\), \[\left\|\nabla f(x)-\nabla f(y)\right\|\le\Smo\|x-y\|.\]
Theorem \ref{thm:bounds_Smo_light} provides second moment and variance bounds in this case, the smoothness assumption involving higher order terms. Note, in particular, that the constants depend on the conditioning of \(\Sigma\).

The proofs are given in Appendix \ref{sec:proof_bounds_Smo} and Appendix \ref{sec:proof_qfd_smo}.

\begin{theorem}[Second moment bounds for smooth functions]\label{thm:bounds_Smo_light}\label{thm:bounds_Smo_qfd}
Let \(f:\R^d\to\R\) be a twice continuously differentiable function and the search distribution \(\search\) be defined by \eqref{eq:loc-sca} and standardized. If \(f\) is \(\Smo\)-smooth, then for any \(\left(\mu,\Sigma\right)\in\hat\Theta_{\Smo,\beta}\),
\begin{equation}\label{eq:bg_smo}
\begin{aligned}
    \E_{z\sim\search}\left\|\geng_{\mu}(\mu,\Sigma;z)\right\|^2&\le a_{\mu,4}\left\|\mu- x^*\right\|^4+a_{\mu,2}\left\|\mu- x^*\right\|^2+a_{\Sigma,2}\|\Sigma\|^2_F+a_*,\\
    \E_{z\sim\search}\left\|\geng_{\Sigma}(\mu,\Sigma;z)\right\|_F^2&\le b_{\mu,4}\left\|\mu- x^*\right\|^4+b_{\mu,2}\left\|\mu- x^*\right\|^2+b_{\Sigma,2}\|\Sigma\|^2_F+b_*,
\end{aligned}
\end{equation}
with the constants of Table~\ref{tab:constant_values_Smo}. In addition, for \(N>1\), the variances of \(\gqdiff{\mu}{N}\) and \(\gqdiff{\Sigma}{N}\) satisfy \eqref{eq:bg_smo} with the constants of the last row of Table~\ref{tab:constant_values_Smo}. The constants \(\left(\hat{\mathbf{C}}_i\right)_{i=1}^8\) depend on \(\base\) and are given in Table~\ref{tab:detail_Smo_csts}. \(\hat{\mathbf{C}}_1\), \(\hat{\mathbf{C}}_2\) and \(\hat{\mathbf{C}}_3\) are of order \(\Omega(d)\), \(\hat{\mathbf{C}}_4\), \(\hat{\mathbf{C}}_5\), \(\hat{\mathbf{C}}_6\) and \(\hat{\mathbf{C}}_7\) are of order \(\Omega(d^2)\), and \(\hat{\mathbf{C}}_8\) is of order \(\Omega(d^3)\).
\end{theorem}

\begin{table}[H]
    \caption{Constants of Theorem~\ref{thm:bounds_Smo_light}, with \((i,j,k,l)=(1,2,3,7)\) for the \(a\) constants and \((i,j,k,l)=(4,5,6,8)\) for the \(b\) constants. The last row bounds the variance of the \(N\)-samples leave-one-out estimate.}\label{tab:constant_values_Smo}
    \centering
    \resizebox{\textwidth}{!}{
    \renewcommand{\arraystretch}{1.6}
    \begin{tabular}{|l|c|c|c|c|}
        \hline
        \textbf{Estimate \(\geng\)} & \(a_{\mu,4}\) / \(b_{\mu,4}\) & \(a_{\mu,2}\) / \(b_{\mu,2}\) & \(a_{\Sigma,2}\) / \(b_{\Sigma,2}\) & \(a_*\) / \(b_*\) \\
        \hline
        \(\gnaive{}\); \(\gmirror{\Sigma}\) & \(2\hat{\mathbf{C}}_i\frac{\Smo^3}{\beta}\) & \(4\hat{\mathbf{C}}_j(d\kappa(\Sigma)^2+2)\Smo^2\) & \(2\hat{\mathbf{C}}_k(d\kappa(\Sigma)^2+4)\Smo^2\) & \(2\hat{\mathbf{C}}_i\frac{\Smo}{\beta}f( x^*)^2\) \\
        \(\gdiff{}\); \(\gmirror{\mu}\), \(\gmirrorfd{\mu}\) & \(0\) & \(2\hat{\mathbf{C}}_j(\kappa(\Sigma)^2+\frac{2}{d})\Smo^2\) & \(\frac{1}{2}\hat{\mathbf{C}}_k(d\kappa(\Sigma)^2+4)\Smo^2\) & \(0\) \\
        \(\gmirrorfd{\Sigma}\) & \(0\) & \(0\) & \(\frac{1}{4}\hat{\mathbf{C}}_6(d\kappa(\Sigma)^2+4)\Smo^2\) & \(0\) \\
        \hline
        \(\gqdiff{}{N}\) (variance) & \(0\) & \(\frac{2}{N}\left((\hat{\mathbf{C}}_i+\hat{\mathbf{C}}_j)\kappa(\Sigma)^2+\frac{2}{d}\hat{\mathbf{C}}_j\right)\Smo^2\) & \begin{tabular}{@{}c@{}}\(\frac{1}{2N}\big(\hat{\mathbf{C}}_k(d\kappa(\Sigma)^2+4)+2\hat{\mathbf{C}}_j(d\kappa(\Sigma)^2+2)\)\\ \(+\hat{\mathbf{C}}_l\kappa(\Sigma)^2\big)\Smo^2\)\end{tabular} & \(0\) \\
        \hline
    \end{tabular}
    }
\end{table}

The observations of Remark \ref{rmk:base_lip} are still valid in the smooth case: incorporating a baseline helps canceling problematic terms such as the quartic term \(\|\mu-x^*\|^4\) and the squared minimal value \(f(x^*)^2\). Moreover, the bounds derived for the leave-one-out estimate are larger than that of \(\gdiff{}\) and \(\gmirrorfd{}\) (for \(N\) samples) which is partly due to the proof strategy (see Remark \ref{rmk:gap_loo_fd}).

In this setting, we can see a clear theoretical advantage considering \(\gmirrorfd{}\) instead of \(\gdiff{}\). Indeed, the second moment bound on the scaling parameter \(\Sigma\) cancels the term involving \(\|\mu-x^*\|^2\) for \(\gmirrorfd{}\). The intuition behind this phenomenon is that the updates on \(\Sigma\) exploit implicitly second-order information of \(f\) (see, e.g., Remark \ref{rmk:stein}), and \(\gmirrorfd{\Sigma}\) can be written involving a finite difference estimate of the second order derivative of \(f\) (see \eqref{eq:mfd_hessian}). Contrary to the Lipschitz setting, the smoothness of \(f\) allows to refine the bounds. However, as shown in the next section, this gain is partly absorbed by the extra cost of computing \(2N+1\) function evaluations against \(N+1\).

\section{Application: Convergence guarantees for ES}\label{sec:convergence}

In this section, we provide convergence guarantees for \eqref{eq:MPSGDVI} for Lipschitz and smooth functions in the convex case. These results, based on more general statements (see Appendix \ref{app:app_cvg} and \cite{domke2023provable,labarriere2026sgd}), allow to give explicit bounds and to compare the guarantees obtained with each gradient estimate. Since the second moment and variance bounds given in the previous sections do not rely on any convexity assumption, further nonconvex results could be derived, as discussed in Section \ref{sec:discussion_nonconvex}.

\subsection{Algorithm}

Given an unbiased estimate \(\geng\) of \(\nabla_{\mu,\Sigma}\data\), we denote by \(\geng^N\) its minibatch version \eqref{eq:MC} with \(N\) samples (and \(\geng^N=\gqdiff{}{N}\) for the leave-one-out estimate), and by \(\bar\geng^N\) the corresponding estimate of \(\nabla_{\mu,\Sigma}\mathcal{L}\) defined in \eqref{eq:full_grad}. We also denote by \(n_\geng(N)\) the number of function evaluations required to compute \(\geng^N\) (see Table \ref{tab:oracle_complexity}). Given step sizes \(\left(\gamma_k\right)_{k\in\bbN}\), batch sizes \(\left(N_k\right)_{k\in\bbN}\) and a nonempty closed convex set \(\mathcal{K}\subset\mathcal{S}^d_{++}\), we consider the iterates
\begin{equation}\label{eq:MPSGDVI}\tag{ES}
    \forall k\in\mathbb{N},\quad\left\{\begin{aligned}
        \mu^{k+1}&=\mu^k-\gamma_k\bar\geng^{N_k}_\mu\left(\mu^k,\Sigma^k\right)\\
        \Sigma^{k+1}&=\mathcal{P}_\mathcal{K}\left(\Sigma^k-\frac{\gamma_k}{d}\bar\geng^{N_k}_\Sigma\left(\mu^k,\Sigma^k\right)\right)
    \end{aligned}\right.,
\end{equation}
where \(\mathcal{P}_\mathcal{K}\) is the projection onto \(\mathcal{K}\) w.r.t. the Frobenius norm and the samples are drawn independently at each iteration. We denote \(\theta^k=\left(\mu^k,\Sigma^k\right)\) and \(\Lambda=\operatorname{diag}\left(I_d,d^{-1}I_{d^2}\right)\). In particular, for any \(\theta=(\mu,\Sigma)\),
\[\|\theta\|^2_{\Lambda^{-1}}=\|\mu\|^2+d\|\Sigma\|^2_F.\]
The constraint sets we consider are \(\Theta_{\Lip,\beta}=\R^d\times\mathcal{K}_{\Lip,\beta}\) (see Section \ref{sec:struct}) and, given \(\bar\kappa\ge1\), \(\tilde\Theta_{\Smo,\beta,\bar\kappa}=\R^d\times\tilde{\mathcal{K}}_{\Smo,\beta,\bar\kappa}\), where
\[\mathcal{K}_{\Lip,\beta}:=\left\{\Sigma\in\mathcal{S}^d_{++},~\sigma_{\min}(\Sigma)\ge\frac{\beta}{\Lip}\right\},\qquad \tilde{\mathcal{K}}_{\Smo,\beta,\bar\kappa}:=\left\{\Sigma\in\mathcal{S}^d_{++},~\sigma_{\min}(\Sigma)\ge\sqrt{\frac{\beta}{\Smo}},~\kappa(\Sigma)\le\bar\kappa\right\}.\]
Both projections can be computed from an eigendecomposition of \(\Sigma\) (see Appendix \ref{app:projections}). The following proposition shows that \eqref{eq:MPSGDVI} is an instance of \eqref{eq:MPSGD}, which allows us to apply the results of Appendix \ref{app:cvg_gen}.

\begin{proposition}\label{prop:es_psgd}
    Let \(\mathcal{K}\subset\mathcal{S}^d_{++}\) be a nonempty closed convex set and \(\Theta=\R^d\times\mathcal{K}\).
    \begin{enumerate}
        \item \(\Theta\) and \(\Lambda\) satisfy Assumption \ref{ass:block_separable_metric} with \(\mathcal{X}_1=\R^d\), \(\mathcal{X}_2=\R^{d\times d}\), \(\lambda_1=1\) and \(\lambda_2=\frac{1}{d}\). Moreover, \eqref{eq:MPSGDVI} coincides with \eqref{eq:MPSGD} for \(F=\mathcal{L}\) and \(\estg_k=\bar\geng^{N_k}_{\mu,\Sigma}\left(\mu^k,\Sigma^k\right)\).
        \item \(\mathcal{K}_{\Lip,\beta}\) and \(\tilde{\mathcal{K}}_{\Smo,\beta,\bar\kappa}\) are nonempty closed convex subsets of \(\mathcal{S}^d_{++}\).
        \item If \(f\) is \(\Smo\)-smooth and \(\search\) is standardized, then \(\mathcal{L}\) is \(2\Smo\)-smooth w.r.t. \(\Lambda^{-1}\) on \(\hat\Theta_{\Smo,\beta}\), i.e. for any \(\theta,\theta'\in\hat\Theta_{\Smo,\beta}\),
        \[\mathcal{L}(\theta')\le\mathcal{L}(\theta)+\langle\nabla\mathcal{L}(\theta),\theta'-\theta\rangle+\Smo\left\|\theta'-\theta\right\|^2_{\Lambda^{-1}}.\]
    \end{enumerate}
\end{proposition}
The proof is given in Appendix \ref{app:proof_es_psgd}.

\subsection{Blum-Gladyshev bounds}\label{sec:bg_for_es}

We introduce below two alternative versions of Blum-Gladyshev assumption, involving a scaling matrix \(\Lambda\).

\begin{definition}
    A gradient estimate \(\estg\) satisfies \eqref{eq:bgLambda} with parameters \((\abg,\bbg,\theta^*)\) if for any \(\theta\in\Theta\), \(\E\left[\estg(\theta)\right]=\nabla F(\theta)\) and
    \begin{equation}\tag{BG$_\Lambda$}\label{eq:bgLambda}
        \E\left\|\estg(\theta)\right\|_{\Lambda}^2\le \abg\|\theta-\theta^*\|^2_{\Lambda^{-1}}+\bbg.
    \end{equation}
    A gradient estimate \(\estg\) satisfies \eqref{eq:bgLambdaVar} with parameters \((\abg,\bbg,\theta^*)\) if for any \(\theta\in\Theta\), \(\E\left[\estg(\theta)\right]=\nabla F(\theta)\) and
    \begin{equation}\tag{BG\(_\Lambda\)-Var}\label{eq:bgLambdaVar}
        \E\left\|\estg(\theta)-\nabla F(\theta)\right\|_{\Lambda}^2\le \abg\|\theta-\theta^*\|^2_{\Lambda^{-1}}+\bbg.
    \end{equation}
\end{definition}

In the two following theorems, we apply the second moment and variance bounds from Section \ref{sec:second_moment}, to derive BG bounds for the scaling matrix \(\Lambda=\operatorname{diag}\left(I_d,d^{-1}I_{d^2}\right)\).

\begin{theorem}[Lipschitz case]\label{thm:bg_final_Lip}
    Let \(f:\R^d\to\R\) be a continuous \(\Lip\)-Lipschitz function, the search distribution \(\search\) be defined by \eqref{eq:loc-sca} and standardized, and \(\theta^*=\left(\mu^*,\Sigma^*\right)=\arg\min_{\Theta_{\Lip,\beta}}\mathcal{L}\).
    \begin{enumerate}
        \item Let \(\geng\in\left\{\gnaive{},\gdiff{},\gmirror{},\gmirrorfd{}\right\}\). Then, the gradient estimate \(\bar\geng_{\mu,\Sigma}\) of \(\nabla_{\mu,\Sigma} \mathcal{L}\) defined in \eqref{eq:full_grad} satisfies \eqref{eq:bgLambda} on \(\Theta_{\Lip,\beta}\) for some \(\left(\abg,\bbg,\theta^*\right)\), and \(\bar\geng^N_{\mu,\Sigma}\) satisfies \eqref{eq:bgLambda} for \(\left(\frac{\abg}{N},\frac{\bbg}{N}+4\Lip^2,\theta^*\right)\).
        \item Let \(\geng\in\left\{\gdiff{},\gmirrorfd{}\right\}\). Then, \(\bar{\geng}_{\mu,\Sigma}\) and \(\bar{\geng}_{\mu,\Sigma}^N\) satisfy \eqref{eq:bgLambda} on \(\Theta_{\Lip,\beta}\) with parameters \(\left(\abg,\bbg+3\Lip^2,\theta^*\right)\) and \(\left(\frac{\abg}{N},\frac{\bbg}{N}+4\Lip^2,\theta^*\right)\) respectively, where \((\abg,\bbg)\) is given in Table \ref{tab:detail_abg1}.
        \item Let \(N>1\) and \(\geng=\gqdiff{}{N}\). Then, \(\bar{\geng}_{\mu,\Sigma}\) satisfies \eqref{eq:bgLambda} on \(\Theta_{\Lip,\beta}\) with parameters \(\left(\frac{\abg}{N},\frac{\bbg}{N}+4\Lip^2,\theta^* \right)\), where \((\abg,\bbg)\) is given in Table \ref{tab:detail_abg1}.
    \end{enumerate}
\end{theorem}

\begin{table}[H]
    \caption{Values of \((\abg,\bbg)\) in Theorem \ref{thm:bg_final_Lip}, for the lower bound over base distributions, and for Gaussian and Laplace distributions.}\label{tab:detail_abg1}\label{tab:detail_abg_Lip_qfd}
    \centering
    \renewcommand{\arraystretch}{1.5}
    \resizebox{\textwidth}{!}{
    \begin{tabular}{|c|c|c|c|c|}
        \hline
        & & \textbf{Lower bound} & \textbf{Gaussian} & \textbf{Laplace} \\
        \hline
        \multirow{2}{*}{\(\gdiff{}\), \(\gmirrorfd{}\)} & \(\abg\) & \(\left(4+\frac{2}{d}-\frac{4}{d+2}\right)\frac{\Lip^4}{\beta^2}\) & \(\left(4+\frac{6}{d}\right)\frac{\Lip^4}{\beta^2}\) & \(\left(4+\frac{4}{d}-\frac{2}{d+2}\right)\frac{\Lip^4}{\beta^2}\) \\
        & \(\bbg\) & \(4\left(d-\frac{d}{d+2}\right)\Lip^2+\abg d\left\|\Sigma^*\right\|^2_F\) & \(4\left(d+1\right)\Lip^2+\abg d\left\|\Sigma^*\right\|^2_F\) & \(4\left(d+\frac{1}{d+2}\right)\Lip^2+\abg d\left\|\Sigma^*\right\|^2_F\) \\
        \hline
        \multirow{2}{*}{\(\gqdiff{}{N}\)} & \(\abg\) & \(\left(8-\frac{4}{d+2}\right)\frac{\Lip^4}{\beta^2}\) & \(\left(8+\frac{8}{d}\right)\frac{\Lip^4}{\beta^2}\) & \(\left(8+\frac{6}{d}-\frac{2}{d+2}\right)\frac{\Lip^4}{\beta^2}\) \\
        & \(\bbg\) & \(4\left(d-\frac{d}{d+2}\right)\Lip^2+\abg d\left\|\Sigma^*\right\|^2_F\) & \(4\left(d+1\right)\Lip^2+\abg d\left\|\Sigma^*\right\|^2_F\) & \(4\left(d+\frac{1}{d+2}\right)\Lip^2+\abg d\left\|\Sigma^*\right\|^2_F\) \\
        \hline
    \end{tabular}
    }
\end{table}
This theorem is a direct consequence of Theorem \ref{thm:bounds_Lip_light}, Proposition \ref{prop:app_bgL} and the moment estimates from Appendix \ref{app:proof_constants_expl}.

\begin{theorem}[Smooth case]\label{thm:bg_final_smooth}
    Let \(f:\R^d\to\R\) be a twice continuously differentiable \(\Smo\)-smooth function, the search distribution \(\search\) be defined by \eqref{eq:loc-sca} and standardized, \(\bar\kappa\ge1\) and \(\theta^*\in\arg\min_{\tilde\Theta_{\Smo,\beta,\bar{\kappa}}}\mathcal{L}\). Let \(\geng\in\left\{\gdiff{},\gmirrorfd{}\right\}\) or \(\geng^N=\gqdiff{}{N}\) (where \(N>1\)). Then, there exist \(\abg\) and \(\bbg\) of order \(\Theta\left(d\bar{\kappa}^2\Smo^2\right)\) such that the gradient estimate \(\bar\geng^N_{\mu,\Sigma}\) of \(\nabla_{\mu,\Sigma}\mathcal{L}\) satisfies \eqref{eq:bgLambdaVar} on \(\tilde\Theta_{\Smo,\beta,\bar{\kappa}}\) with parameters \(\left(\frac{\abg}{N},\frac{\bbg}{N},\theta^*\right)\). Explicit computations of \(\abg\) and \(\bbg\) can be found in Appendix \ref{app:expl_bg} (Proposition \ref{prop:bgS_diff_mfd} and Proposition \ref{prop:bgS_qfd}).
\end{theorem}

\subsection{Convergence rates}\label{sec:cvg_statements}

Throughout this section, we denote \(R_0^2:=\left\|\theta^0-\theta^*\right\|^2_{\Lambda^{-1}}=\left\|\mu^0-\mu^*\right\|^2+d\left\|\Sigma^0-\Sigma^*\right\|^2_F\).

\subsubsection{Lipschitz functions}

\begin{theorem}[Convergence of \eqref{eq:MPSGDVI} for Lipschitz convex functions]\label{thm:es_lip}
    Let \(f:\R^d\to\R\) be a convex \(\Lip\)-Lipschitz function admitting a minimizer \(x^*\), and let \(\search\) be standardized. Assume that \(\mathcal{L}\) admits a minimizer \(\theta^*=\left(\mu^*,\Sigma^*\right)\) on \(\Theta_{\Lip,\beta}\). Consider the iterates \eqref{eq:MPSGDVI} with \(\mathcal{K}=\mathcal{K}_{\Lip,\beta}\) and \(\theta^0\in\Theta_{\Lip,\beta}\). They are built from \(\geng\in\left\{\gnaive{},\gdiff{},\gmirror{},\gmirrorfd{}\right\}\) with \(N_k\ge1\), or from \(\geng^{N_k}=\gqdiff{}{N_k}\) with \(N_k>1\), and \(\left(\abg,\bbg\right)\) denote the associated constants given in Theorem \ref{thm:bg_final_Lip}.
    \begin{enumerate}
        \item If \(\gamma_k=\gamma\) and \(N_k=N\) for any \(k\in\bbN\), then for any \(K\in\bbN\),
        \[\E\left[\mathcal{L}\left(\hat\theta^K\right)\right]-\mathcal{L}(\theta^*)\le\frac{R_0^2}{2\gamma(K+1)}+\frac{\gamma}{2}\left(\frac{\abg R_0^2+\bbg}{N}+4\Lip^2\right),\]
        where \(\tau_k=\left(1+\gamma^2\frac{\abg}{N}\right)^{-k}\) and \(\hat\theta^K=\frac{\sum_{k=0}^K\tau_{k+1}\theta^k}{\sum_{k=0}^K\tau_{k+1}}\).\\
        In particular, choosing \(\gamma=\frac{R_0}{\sqrt{(K+1)\left(\frac{\abg R_0^2+\bbg}{N}+4\Lip^2\right)}}\) yields
        \[\E\left[\mathcal{L}\left(\hat\theta^K\right)\right]-\mathcal{L}(\theta^*)\le R_0\sqrt{\frac{\frac{\abg R_0^2+\bbg}{N}+4\Lip^2}{K+1}}.\]
        \item If \(\sum_k\gamma_k^2<\infty\), then \(\sum_k\gamma_k\left(\mathcal{L}(\theta^k)-\mathcal{L}(\theta^*)\right)<\infty\) almost surely. If in addition \(\sum_k\gamma_k=\infty\), then \(\liminf_k\mathcal{L}(\theta^k)=\mathcal{L}(\theta^*)\) almost surely.
    \end{enumerate}
\end{theorem}
The proof can be found in Appendix \ref{app:proof_es_lip}.

Theorem \ref{thm:existence} gives sufficient conditions on \(f\) and \(\search\) to ensure the existence of a global minimizer of \(\mathcal{L}\), which belongs to \(\Theta_{\Lip,\beta}\) according to Proposition \ref{prop:lipschitz}. The existence assumption in Theorem \ref{thm:es_lip} is therefore satisfied as long as \(f\) and \(\search\) verify the assumptions of Theorem \ref{thm:existence}.

Since the Lipschitzness of \(f\) implies that of \(\mathcal{L}\), increasing the minibatch size \(N\) and the number of iterations \(K\) is not sufficient, for a constant step size, to ensure that the expected suboptimality gap goes to \(0\): it is necessary that \(\gamma_k\to0\). Explicit bounds can also be derived for varying step sizes and minibatch sizes, applying the first statement of Theorem \ref{thm:cvg_psgd_gen}.

Theorem \ref{thm:es_lip} also covers \(\gnaive{}\) and \(\gmirror{}\). Their constants however involve \(f(x^*)^2\) (see Theorem \ref{thm:bounds_Lip_light}), so they are not invariant to adding a constant to \(f\), unlike those of \(\gdiff{}\), \(\gmirrorfd{}\) and \(\gqdiff{}{N}\). This illustrates the role of the baseline discussed in Remark \ref{rmk:base_lip}.

Since the estimates have different oracle complexities, we compare them below for a given budget \(T\) of function evaluations. The proof is given in Appendix \ref{app:proof_lip_budget}.

\begin{corollary}[Oracle complexity for Lipschitz functions]\label{cor:es_lip_budget}
    Suppose that the assumptions of Theorem \ref{thm:es_lip} hold. Let \(T\) be a budget of function evaluations. Set \(N\) as in the table below and \(K+1=\frac{T}{n_\geng(N)}\) (assuming that it is an integer), and choose \(\gamma\) as in Theorem \ref{thm:es_lip}(i). Then,
    \[\E\left[\mathcal{L}\left(\hat\theta^K\right)\right]-\mathcal{L}(\theta^*)\le R_0\sqrt{\frac{C_\geng}{T}},\]
    with the following values, where \(\mathcal{A}:=\abg R_0^2+\bbg\) with the constants of Theorem \ref{thm:bg_final_Lip}(ii) for \(\gdiff{}\) and \(\gmirrorfd{}\), and \(\tilde{\mathcal{A}}:=\abg R_0^2+\bbg\) with those of Theorem \ref{thm:bg_final_Lip}(iii) for \(\gqdiff{}{N}\).
    \begin{table}[H]
        \centering
        \renewcommand{\arraystretch}{1.6}
        \begin{tabular}{|c|c|c|c|}
            \hline
            \textbf{Estimate \(\geng\)} & \(\gdiff{}\) & \(\gmirrorfd{}\) & \(\gqdiff{}{N}\) \\
            \hline
            \(N\) & \(\frac{\sqrt{\mathcal{A}}}{2\Lip}\) & \(\frac{\sqrt{\mathcal{A}}}{2\sqrt{2}\Lip}\) & \(2\) \\
            \(C_\geng\) & \(\left(\sqrt{\mathcal{A}}+2\Lip\right)^2\) & \(\left(\sqrt{2\mathcal{A}}+2\Lip\right)^2\) & \(\tilde{\mathcal{A}}+8\Lip^2\) \\
            \hline
        \end{tabular}
    \end{table}
\end{corollary}

In the Gaussian case, Theorem \ref{thm:bg_final_Lip} gives
\[\mathcal{A}=\left(4+\frac{6}{d}\right)\frac{\Lip^4}{\beta^2}\left(R_0^2+d\|\Sigma^*\|^2_F\right)+4(d+1)\Lip^2,\quad \tilde{\mathcal{A}}=\left(8+\frac{8}{d}\right)\frac{\Lip^4}{\beta^2}\left(R_0^2+d\|\Sigma^*\|^2_F\right)+4(d+1)\Lip^2.\]
As \(d\) grows or for large \(R_0^2+d\|\Sigma^*\|^2_F\), \(\mathcal{A}\gg4\Lip^2\), so that \(C_{\gdiff{}}\approx\mathcal{A}\), \(C_{\gmirrorfd{}}\approx2\mathcal{A}\) and \(C_{g^{\mathbf{LOO}}}\approx\tilde{\mathcal{A}}\le 2\mathcal{A}\). Reaching an accuracy \(\varepsilon\) therefore requires \(T\approx\frac{R_0^2\mathcal{A}}{\varepsilon^2}\) function evaluations with \(\gdiff{}\), \(T\approx\frac{2R_0^2\mathcal{A}}{\varepsilon^2}\) with \(\gmirrorfd{}\) and \(T\approx\frac{R_0^2\tilde{\mathcal{A}}}{\varepsilon^2}\) with \(\gqdiff{}{}\).

In the Lipschitz case, \(\gdiff{}\) therefore yields the best guarantee, by a factor up to \(\sqrt{2}\) on the rate. As noted in Remark \ref{rmk:fd_vs_mfd}, mirrored sampling does not improve the bounds of Theorem \ref{thm:bounds_Lip_light} under the sole assumption that \(f\) is Lipschitz, while requiring \(N\) additional function evaluations. The leave-one-out estimate saves the computation of \(f(\mu)\) at the cost of a larger second moment bound (see Remark \ref{rmk:gap_loo_fd}), and this saving only has an impact for a small batch size \(N\).

The constants of the lower bound, Gaussian and Laplace distributions only differ in \(\mathcal{O}(1/d)\) terms, with the Laplace distribution lying in between. The choice of the distribution is therefore secondary in high dimension. It matters in small dimension: for \(d=2\), the leading constant in \(\abg\) equals \(4\) (lower bound), \(5.5\) (Laplace) and \(7\) (Gaussian).

\subsubsection{Smooth functions}

\begin{theorem}[Convergence of \eqref{eq:MPSGDVI} for smooth convex functions]\label{thm:es_smooth}
    Let \(f:\R^d\to\R\) be a convex, twice continuously differentiable and \(\Smo\)-smooth function admitting a minimizer \(x^*\), let \(\search\) be standardized and \(\bar\kappa\ge1\). Assume that \(\mathcal{L}\) admits a minimizer \(\theta^*=\left(\mu^*,\Sigma^*\right)\) on \(\tilde\Theta_{\Smo,\beta,\bar\kappa}\). Consider the iterates \eqref{eq:MPSGDVI} with \(\mathcal{K}=\tilde{\mathcal{K}}_{\Smo,\beta,\bar\kappa}\) and \(\theta^0\in\tilde\Theta_{\Smo,\beta,\bar\kappa}\). The iterates are built from \(\geng\in\left\{\gdiff{},\gmirrorfd{}\right\}\) with \(N_k\ge1\), or from \(\geng^{N_k}=\gqdiff{}{N_k}\) with \(N_k>1\), and \(\left(\abg,\bbg\right)\) denote the associated constants given in Proposition \ref{prop:bgS_diff_mfd} and Proposition \ref{prop:bgS_qfd}.
    \begin{enumerate}
        \item If \(\gamma_k=\gamma\le\frac{1}{2\Smo}\) and \(N_k=N\) for any \(k\in\bbN\), then for any \(K\in\bbN\),
        \[\E\left[\mathcal{L}\left(\hat\theta^K\right)\right]-\mathcal{L}(\theta^*)\le\frac{R_0^2}{2\gamma(K+1)}+\frac{\gamma}{N}\left(\abg R_0^2+\bbg\right),\]
        where \(\tau_k=\left(1+2\gamma^2\frac{\abg}{N}\right)^{-k}\) and \(\hat\theta^K=\frac{\sum_{k=0}^K\tau_{k+1}\theta^{k+1}}{\sum_{k=0}^K\tau_{k+1}}\).\\
        In particular, choosing \(\gamma=\min\left\{\frac{1}{2\Smo},R_0\sqrt{\frac{N}{2(K+1)\left(\abg R_0^2+\bbg\right)}}\right\}\) yields
        \[\E\left[\mathcal{L}\left(\hat\theta^K\right)\right]-\mathcal{L}(\theta^*)\le\left\{\begin{aligned}\frac{2\Smo R_0^2}{K+1}\qquad\quad&\text{if}~\gamma=\frac{1}{2\Smo},\\
        R_0\sqrt{\frac{2\left(\abg R_0^2+\bbg\right)}{N(K+1)}}\quad&\text{else.}\end{aligned}\right.\]
        \item If \(\gamma_k\le\frac{1}{2\Smo}\) for any \(k\in\bbN\) and \(\sum_k\frac{\gamma_k^2}{N_k}<\infty\), then \[\sum_k\gamma_k\left(\mathcal{L}(\theta^{k+1})-\mathcal{L}(\theta^*)\right)<\infty\quad a.s.\]
        In particular, if \(\gamma_k\in\left[\gamma_{\min},\frac{1}{2\Smo}\right)\) for any \(k\) with \(\gamma_{\min}>0\), and \(\sum_kN_k^{-1}<\infty\), then \[\mathcal{L}(\theta^k)\to\mathcal{L}(\theta^*)\quad a.s.\]
    \end{enumerate}
\end{theorem}
The proof is given in Appendix \ref{app:proof_es_smooth}.

As in the Lipschitz case, the existence of a global minimizer of \(\mathcal{L}\) is guaranteed under the assumptions of Theorem \ref{thm:existence}, and Proposition \ref{prop:properties} ensures that such minimizers belong to the set \(\hat{\Theta}_{\Smo,\beta}\) defined in \eqref{eq:Theta_L}. These assumptions are therefore sufficient to get the existence of a minimizer of \(\mathcal{L}\) on \(\tilde{\Theta}_{\Smo,\beta,\bar\kappa}\) since \(\tilde{\Theta}_{\Smo,\beta,\bar\kappa}\subseteq\hat{\Theta}_{\Smo,\beta}\) for any \(\bar\kappa\ge1\). However, if \(\kappa(\Sigma^*)>\bar\kappa\) for any \((\mu^*,\Sigma^*)\in\arg\min_{\hat{\Theta}_{\Smo,\beta}}\mathcal{L}\), the minimizers of \(\mathcal{L}\) on \(\tilde{\Theta}_{\Smo,\beta,\bar\kappa}\) do not coincide with those on \(\hat{\Theta}_{\Smo,\beta}\): taking \(\bar\kappa\) too small modifies the underlying problem by making the additional constraint active. Since \(\abg\) and \(\bbg\) grow as \(\bar\kappa^2\), the choice of \(\bar\kappa\) trades off the speed of convergence against the size of the feasible set.

We give below oracle complexity results specialized to the gradient estimates considered before. The proof is given in Appendix \ref{app:proof_smooth_budget}.

\begin{corollary}[Oracle complexity for smooth functions]\label{cor:es_smooth_budget}
    Under the assumptions of Theorem \ref{thm:es_smooth}, denote \(\mathcal{A}_\geng:=\abg R_0^2+\bbg\), where \(\left(\abg,\bbg\right)\) are the constants associated to \(\geng\). We write the number of function evaluations required to compute \(\geng^N\) as \(n_\geng(N)=c_\geng N+e_\geng\), where
    \[\left(c_{\gdiff{}},e_{\gdiff{}}\right)=(1,1),\qquad\left(c_{\gmirrorfd{}},e_{\gmirrorfd{}}\right)=(2,1),\qquad\left(c_{g^{\mathbf{LOO}}},e_{g^{\mathbf{LOO}}}\right)=(1,0).\]
    Let \(\varepsilon>0\) and set
    \[K+1=\frac{2\Smo R_0^2}{\varepsilon},\qquad N=\frac{\mathcal{A}_\geng}{\Smo\varepsilon},\qquad\gamma=\frac{1}{2\Smo},\]
    assuming that \(K+1\) and \(N\) are integers (and \(N>1\) for \(\gqdiff{}{N}\)). Then, \(\E\left[\mathcal{L}\left(\hat\theta^K\right)\right]-\mathcal{L}(\theta^*)\le\varepsilon\), and the total number of function evaluations is
    \[T_\varepsilon(\geng)=(K+1)\,n_\geng(N)=\frac{2c_\geng\mathcal{A}_\geng R_0^2}{\varepsilon^2}+\frac{2e_\geng\Smo R_0^2}{\varepsilon}.\]
    Equivalently, for a budget of \(T\) function evaluations allocated in this way,
    \[\E\left[\mathcal{L}\left(\hat\theta^K\right)\right]-\mathcal{L}(\theta^*)\le R_0\sqrt{\frac{2c_\geng\mathcal{A}_\geng}{T}}+\frac{2e_\geng\Smo R_0^2}{T}.\]
\end{corollary}

The gradient estimates therefore only differ through the batch size they require, governed by \(\mathcal{A}_\geng\), and the cost of each sample, governed by \(c_\geng\) and \(e_\geng\). Following Proposition \ref{prop:bgS_diff_mfd} and Proposition \ref{prop:bgS_qfd}, we get that \(\mathcal{A}_\geng\le\abg\left(R_0^2+\|\mu^*-x^*\|^2+d\|\Sigma^*\|^2_F\right)\), so that the leading term of \(T_\varepsilon(\geng)\) is driven by \(c_\geng\abg\), whose leading order in \(d\) is given below.
\begin{table}[H]
    \centering
    \renewcommand{\arraystretch}{1.5}
    \begin{tabular}{|c|c|c|c|}
        \hline
        \textbf{Estimate \(\geng\)} & \(\gdiff{}\) & \(\gmirrorfd{}\) & \(\gqdiff{}{N}\) \\
        \hline
        \(\abg\) & \(8d\bar\kappa^2\Smo^2\) & \(4d\bar\kappa^2\Smo^2\) & \(16d\bar\kappa^2\Smo^2\) \\
        \(c_\geng\abg\) & \(8d\bar\kappa^2\Smo^2\) & \(8d\bar\kappa^2\Smo^2\) & \(16d\bar\kappa^2\Smo^2\) \\
        \hline
    \end{tabular}
\end{table}
Hence, \(\gdiff{}\) and \(\gmirrorfd{}\) have the same complexity at leading order: for a small accuracy \(\varepsilon\) (and consequently large batches), the benefit of \(\gmirrorfd{}\) halving the variance is compensated by the doubled number of function evaluations. As in the Lipschitz case, \(\gqdiff{}{N}\) avoids computing \(f(\mu)\) (i.e. \(e_{g^{\mathbf{LOO}}}=0\)) but doubles the value of \(c_\geng\abg\) at leading order, the saved function evaluation mattering only for small batch sizes and consequently low accuracies.

\subsection{Guarantees on the initial objective}\label{sec:guarantees_f}

Proposition \ref{prop:L_to_f} allows translating the above results into guarantees on \(f\). Since \(a\mapsto\left(\sqrt{a}+\sqrt{\beta d}\right)^2\) is concave on \(\R_+\), Jensen's inequality and \eqref{eq:bridge_error} give, denoting \(\hat\theta^K=\left(\hat\mu^K,\hat\Sigma^K\right)\),
\[\E\left[f\left(\hat\mu^K\right)\right]-f(x^*)\le\left(\sqrt{\E\left[\mathcal{L}\left(\hat\theta^K\right)\right]-\mathcal{L}(\theta^*)}+\sqrt{\beta d}\right)^2,\]
as long as \(\theta^*\) is a global minimizer of \(\mathcal{L}\). This holds in the Lipschitz case (Proposition \ref{prop:lipschitz}), and in the smooth case as long as \(\bar\kappa\ge\kappa(\Sigma^*)\) for some global minimizer \(\left(\mu^*,\Sigma^*\right)\) (see the discussion on the conditioning constraint). Given a target precision \(\varepsilon>0\), choosing \(\beta=\frac{\varepsilon}{4d}\) and applying Corollary \ref{cor:es_lip_budget} or Corollary \ref{cor:es_smooth_budget} with accuracy \(\frac{\varepsilon}{4}\) therefore ensures that \(\E\left[f\left(\hat\mu^K\right)\right]-f(x^*)\le\varepsilon\).

Since \(\abg\) scales as \(\frac{\Lip^4}{\beta^2}\) in the Lipschitz case (Theorem \ref{thm:bg_final_Lip}), this yields oracle complexities of order
\[\mathcal{O}\left(\frac{d^2\Lip^4R_0^2\left(R_0^2+d\|\Sigma^*\|^2_F\right)}{\varepsilon^4}\right)\quad\text{and}\quad\mathcal{O}\left(\frac{d\bar\kappa^2\Smo^2R_0^2\left(R_0^2+\|\mu^*-x^*\|^2+d\|\Sigma^*\|^2_F\right)}{\varepsilon^2}\right)\]
in the Lipschitz and smooth cases respectively, where \(R_0\), \(\mu^*\) and \(\Sigma^*\) implicitly depend on \(\beta\). These complexities are less competitive than those of zeroth-order methods relying on a fixed smoothing \cite{nesterov2017random} (see Section \ref{sec:conclusion}). This is not surprising since we compute worst-case bounds and adaptive smoothing might not be advantageous for some functions (especially convex), while enforcing larger variance bounds.

\section{Conclusion and discussion}\label{sec:conclusion}

In this paper, we proposed an analysis of Evolution Strategies through the lens of adaptive smoothing and stochastic optimization tools. We studied the lifted objective function \(\mathcal{L}\) involving an entropy regularization \(\reg\), and provided several structural properties of this object, relating it to the original objective \(f\). We gave several second moment and variance bounds on various derivative-free gradient estimates, relying on mirrored sampling or baselines, the latter allowing to cancel problematic terms such as \(f(x^*)^2\) or \(\|\mu-x^*\|^4\). As a result, we obtained noise bounds of Blum-Gladyshev type, growing at most quadratically with the distance to a minimizer when a baseline is used. Building on these bounds, we derived convergence guarantees for ES seen as a projected stochastic gradient method on \(\mathcal{L}\), in the convex case.

\paragraph{Limitations.} The convergence rates of Section \ref{sec:convergence} rely on the convexity of \(\mathcal{L}\), which follows from that of \(f\). Moreover, the resulting oracle complexities in terms of \(f\) (Section \ref{sec:guarantees_f}) are slower than those of zeroth-order methods relying on a fixed smoothing \cite{nesterov2017random}. This is not unexpected: \eqref{eq:MPSGDVI} is not designed to compete with such methods, and a worst-case analysis over convex functions does not capture any benefit of adapting \(\Sigma\).

The constraint sets used in \eqref{eq:MPSGDVI} require the knowledge of \(\Lip\) or \(\Smo\) and, in the smooth case, the choice of \(\bar\kappa\), which may modify the underlying problem. In addition, guarantees on \(f\) require a small regularization parameter \(\beta=\frac{\varepsilon}{4d}\), which allows \(\sigma_{\min}(\Sigma)\) to be small and increases the constants of Theorem \ref{thm:bg_final_Lip}.

Finally, the comparisons between gradient estimates rely on upper bounds, which are not equally sharp (see Remark \ref{rmk:gap_loo_fd}).

Beyond these limitations, we believe that this work can serve as a starting point for a better understanding of Evolution Strategies, and we detail below several directions that could be followed.

\paragraph{Nonconvex settings.}\label{sec:discussion_nonconvex} The bounds on the second moment and the variance of the gradient estimates derived in Section \ref{sec:second_moment} do not rely on the convexity of \(f\), but only on its Lipschitzness or smoothness. It would therefore be natural to leverage them to treat nonconvex settings, e.g. by applying the nonconvex analysis of \cite{wu2026ordinary} for SGD under Blum-Gladyshev conditions. Recent works also study stochastic gradient methods under the (BG-\(0\)) condition, obtained from \eqref{eq:BG_4} by replacing the reference point \(\theta^*\) with the initial point \(\theta^0\). More specifically, \cite{fazla2026lower,fazla2026does} provide convergence bounds in the nonconvex case under this condition with dynamic batching, while \cite{upadhyay2026beyond} tackle this noise model using gradient normalization and momentum. Since our bounds can be rewritten in terms of \(\theta^0\), these techniques are worth studying in our setting. This would however require handling the constraints on \(\sigma_{\min}(\Sigma)\) and/or \(\kappa(\Sigma)\) enforced through the projection in \eqref{eq:MPSGDVI}. In addition, the interpretation of stationary points of \(\mathcal{L}\) is nontrivial since they are not directly related to those of \(f\) without additional assumptions. Note that similar methods such as LOREN \cite{seung2026low} or HiZOO \cite{zhao2025second} have been studied in the nonconvex case under a bounded variance assumption, which is not satisfied here without additional constraints (see Remark \ref{rmk:bounded_var} and Example \ref{ex:unbounded}).

\paragraph{Restricted covariance structures.} ES often restrict \(\Sigma\) to isotropic (i.e. \(\Sigma=\sigma I_d\)) or diagonal matrices (i.e. \(\Sigma=\operatorname{diag}\left(\left(\sigma_i\right)_{i=1}^d\right)\)) \cite{ros2008simple,schaul2011high}. By doing so, the ability of such methods to adapt to the geometry of \(f\) is reduced in exchange for being computationally less expensive. The score moment estimates (Proposition \ref{prop:score_values}) and the corresponding second moment bounds (Section \ref{sec:second_moment}) could be specialized to such parameterizations, which would allow studying the convergence of these algorithms. More specifically, the isotropic smoothing ensures that \(\kappa(\Sigma)=1\) by construction, leading to tighter worst-case guarantees. Note that, under such restrictions, Proposition \ref{prop:L_to_f} would need to be adapted.

\paragraph{Natural gradient methods.} Several ES, such as NES \cite{wierstra2014natural}, precondition the gradient by the inverse Fisher information matrix, in connection with Information-Geometric Optimization \cite{ollivier2017information}. Extending our analysis to such methods would require deriving second moment bounds in the corresponding metric, which depends on \(\Sigma\), and adapting the convergence analysis (see, e.g., \cite{guilmeau2026convergence}).

\paragraph{Fitness shaping.} Several ES rely on pseudo-gradient steps in which the function values are replaced by utility weights, e.g. rank-based in CMA-ES \cite{hansen2001completely,hansen2016cma} or softmin weights in the zeroth-order proximal method of \cite{naldi2026convergence}. Since such utilities are bounded, the second moment of the resulting estimates remains bounded for any function \(f\), as long as \(\sigma_{\min}(\Sigma)\) is bounded away from \(0\) (see Appendix \ref{app:fitness}). On the other hand, these estimates are not approximating \(\nabla\data\), so that the underlying minimization problem is altered and their analysis requires different tools, such as IGO \cite{ollivier2017information,guilmeau2024divergence} or approaches tailored to the method \cite{ye2025explicit,naldi2026convergence}.

\section*{Acknowledgments}
H. L. and L. R. acknowledge the financial support of the Ministry of Education, University and Research (FARE grant ML4IP R205T7J2KP). L. R. acknowledges the financial support of the European Research Council (grant SLING 819789), the European Commission (Horizon Europe grant ELIAS 101120237), the US Air Force Office of Scientific Research (FA9550-18-1-7009), and the Center for Brains, Minds and Machines (CBMM), funded by NSF STC award CCF-1231216. S. V. and L. R. acknowledge the support of the US Air Force Office of Scientific Research (FA8655-22-1-7034). The research by C. M. and S. V. has been supported by the MUR Excellence Department Project awarded to Dipartimento di Matematica, Universit\`a di Genova, CUP D33C23001110001. C. M. and S. V. are members of the Gruppo Nazionale per l'Analisi Matematica, la Probabilit\`a e le loro Applicazioni (GNAMPA) of the Istituto Nazionale di Alta Matematica (INdAM). This work represents only the view of the authors. The European Commission and the other organizations are not responsible for any use that may be made of the information it contains. AI tools have been used to perform the literature review, aid with several proofs and polish the writing. The authors assume responsibility for all content.

\bibliographystyle{abbrv}
\bibliography{ref.bib}

\appendix

\section{Proofs of the structural properties of the lifted problem}\label{app:proofs_struct}

This section is dedicated to the proofs on the structure of the lifted objective \(\mathcal{L}\). We give below a small comment on the nonsmooth case, allowing to further extend our proofs.

\begin{remark}\label{rmk:nonsmooth}
If \(f\) is \(\Lip\)-Lipschitz, it is differentiable Lebesgue-a.e. by Rademacher's theorem, with \(\|\nabla f\|\le\Lip\).
Since \(\search_{\mu,\Sigma}\) has a density, \(\nabla f(\mu+\Sigma z)\) is defined for a.e. \(z\), and dominated convergence (with \(\E_{z\sim\search}\|z\|<\infty\)) gives
\(\nabla_\mu\data=\E_{z\sim\search}[\nabla f(\mu+\Sigma z)]\) and \(\nabla_\Sigma\data=\E_{z\sim\search}[\nabla f(\mu+\Sigma z)z^T]\).
If moreover \(f\) is convex, the convexity inequality \(f(y)\ge f(x)+\langle\nabla f(x),y-x\rangle\) holds at every point of differentiability, so the proofs of Lemma~\ref{lem:opt_pts}, Proposition~\ref{prop:L_to_f} and Proposition~\ref{prop:properties} apply verbatim.
\end{remark}

\subsection{Proof of Proposition \ref{prop:properties} (Lipschitz continuity)}\label{sec:proof_lipschitz}

Let \(f\) be \(\Lip\)-Lipschitz  and \(\search\) be standardized.\\
Let \((\mu_1,\Sigma_1)\in\R^d\times\mathcal{S}^d_{++}\) and \((\mu_2,\Sigma_2)\in\R^d\times\mathcal{S}^d_{++}\). We have that
\[\begin{aligned}\left|\data(\mu_1,\Sigma_1)-\data(\mu_2,\Sigma_2)\right|&=\left|\E_{x\sim\search_{\mu_1,\Sigma_1}}[f(x)]-\E_{x\sim\search_{\mu_2,\Sigma_2}}[f(x)]\right|\\
&=\left|\E_{z\sim\search}\left[f\left(\mu_1+\Sigma_1z\right)-f\left(\mu_2+\Sigma_2z\right)\right]\right|\\
&\le\E_{z\sim\search}\left|f\left(\mu_1+\Sigma_1z\right)-f\left(\mu_2+\Sigma_2z\right)\right|.\end{aligned}\]
Since \(f\) is \(\Lip\)-Lipschitz,
\[\left|\data(\mu_1,\Sigma_1)-\data(\mu_2,\Sigma_2)\right|\le \Lip\E_{z\sim\search}\left\|\mu_1-\mu_2+\left(\Sigma_1-\Sigma_2\right)z\right\|,\]
and by applying Jensen's inequality,
\[\begin{aligned}\left|\data(\mu_1,\Sigma_1)-\data(\mu_2,\Sigma_2)\right|&\le \Lip\sqrt{\E_{z\sim\search}\left\|\mu_1-\mu_2+\left(\Sigma_1-\Sigma_2\right)z\right\|^2}\\
&= \Lip\sqrt{\left\|\mu_1-\mu_2\right\|^2+\E_{z\sim\search}\left\|(\Sigma_1-\Sigma_2)z\right\|^2}\\
&=\Lip\sqrt{\left\|\mu_1-\mu_2\right\|^2+\left\|\Sigma_1-\Sigma_2\right\|^2_F},\end{aligned}\]
where \(\E_{z\sim\search}\langle\mu_1-\mu_2,\left(\Sigma_1-\Sigma_2\right)z\rangle=0\) by symmetry of \(\search\). This implies directly that \(\data\) is \(\Lip\)-Lipschitz.\\
Suppose that \(\left(\mu^*,\Sigma^*\right)\in\R^d\times\mathcal{S}^d_{++}\) is a global minimizer of \(\mathcal{L}\). By writing the optimality condition, we get that
\[\nabla_\Sigma\data\left(\mu^*,\Sigma^*\right)+\nabla_\Sigma\reg\left(\Sigma^*\right)=0.\]
Since \(\nabla_\Sigma\reg\left(\Sigma^*\right)=-\beta\left(\Sigma^*\right)^{-1}\), taking the operator norm gives
\[\left\|\nabla_\Sigma\data\left(\mu^*,\Sigma^*\right)\right\|_{op}=\beta\left\|\left(\Sigma^*\right)^{-1}\right\|_{op}.\]
On one hand, \[\left\|\left(\Sigma^*\right)^{-1}\right\|_{op}=\frac{1}{\sigma_{\min}\left(\Sigma^*\right)}.\]
On the other hand, we can upper bound the operator norm of \(\nabla_\Sigma\data\left(\mu^*,\Sigma^*\right)\) by writing it as the supremum of \(\left|v_1^T\nabla_\Sigma\data\left(\mu^*,\Sigma^*\right)v_2\right|\) over all vectors such that \(\|v_1\|=\|v_2\|=1\). Since \[\nabla_\Sigma\data\left(\mu^*,\Sigma^*\right)=\E_{z\sim\search}\left[\nabla f\left(\mu^*+\Sigma^*z\right)z^T\right],\]
we have that
\[\left|v_1^T\nabla_\Sigma\data\left(\mu^*,\Sigma^*\right)v_2\right|\le \E_{z\sim\search}\left|v_1^T\nabla f\left(\mu^*+\Sigma^*z\right)z^Tv_2\right|. \]
Since \(f\) is \(\Lip\)-Lipschitz, it follows that for any \(v_1\in\R^d\) and \(z\in\R^d\) such that \(\|v_1\|=1\), \(\left|v_1^T\nabla f\left(\mu^*+\Sigma^*z\right)\right|\le \Lip\). Moreover, by construction of \(\search\) as a spherical density,
\[\E_{z\sim\search}\left|z^Tv_2\right|=\E_{z\sim\search}|z_1|\le\sqrt{\E_{z\sim\search}|z_1|^2}=1,\]
since \(\search\) is standardized. It follows that
\[\left\|\nabla_\Sigma\data\left(\mu^*,\Sigma^*\right)\right\|_{op}\le \Lip,\]
thus by rewriting the above equations,
\[\sigma_{\min}\left(\Sigma^*\right)\ge\frac{\beta}{\Lip}.\]
As stated above, we have that \(\nabla_\Sigma\reg(\Sigma)=-\beta\Sigma^{-1}\). As a consequence, for any couple \(\left(\mu,\Sigma\right)\in\Theta_{\Lip,\beta}\),
\[\left\|\nabla_\Sigma\reg\left(\mu,\Sigma\right)\right\|_F\le\sqrt{d}\left\|\nabla_\Sigma\reg\left(\mu,\Sigma\right)\right\|_{op}=\frac{\beta\sqrt{d}}{\sigma_{\min}\left(\Sigma\right)}\le\sqrt{d}\Lip.\]
We can deduce that \(\reg\) is \(\sqrt{d}\Lip\)-Lipschitz and consequently that \(\mathcal{L}\) is \(2\Lip\)-Lipschitz w.r.t. the metric \(\Pi=\operatorname{diag}(I_d,dI_{d^2})\).

\subsection{Characterization of the critical points of \(\mathcal{L}\)}\label{app:characterization}

We first state a lemma that will be used in later computations:

\begin{lemma}\label{lem:opt_pts}
    Let \(f:\R^d\to\R\) be a convex and either continuously differentiable or \(\Lip\)-Lipschitz function that admits a global minimizer \(x^*\in\R^d\). Supposing that \(\mathcal{L}\) defined in \eqref{eq:final_objective} admits a critical point \(\left(\mu^*,\Sigma^*\right)\in\R^d\times\mathcal{S}^d_{++}\), we have that
    \[\E_{x\sim\search_{\mu^*,\Sigma^*}}[f(x)] - f(x^*) \le\beta d.\]
\end{lemma}
\begin{proof}
    Let \((\mu^*, \Sigma^*)\) be a critical point of $\mathcal{L}$. By the first-order necessary conditions, we have
\begin{equation}\label{eq:stat_mu_gamma}
    \nabla_\mu \mathcal{L}(\mu^*, \Sigma^*) = \E_{z \sim \search}[\nabla f(\mu^* + \Sigma^* z)] = 0,
\end{equation}
and, since \(\nabla_\Sigma\data(\mu,\Sigma)=\E_{z \sim \search}[\nabla f(\mu^* + \Sigma^* z)z^T]\) and \(\nabla_\Sigma\reg(\Sigma)=-\beta\Sigma^{-1}\),
\begin{equation}\label{eq:stat_sigma_gamma}
    \E_{z \sim \search}\left[\langle\nabla f(\mu^* + \Sigma^* z),\Sigma^* z\rangle\right] - \beta d = 0.
\end{equation}
Let $x = \mu^* + \Sigma^* z$. Using the convexity of $f$, we have that \[f(x^*) \ge f(x) + \langle \nabla f(x), x^* - x\rangle.\] It follows that
\begin{equation}\label{eq:bound_loss_gamma}
\begin{aligned}
    \E_{x\sim\search_{\mu^*,\Sigma^*}}[f(x)] - f(x^*) &\le \E_{x\sim\search_{\mu^*,\Sigma^*}}\langle \nabla f(x), x-x^*\rangle\\&=\E_{z\sim\search}\langle\nabla f(\mu^*+\Sigma^*z),\Sigma^*z+\mu^*-x^*\rangle\\
    &=\beta d,
\end{aligned}
\end{equation}
where the last identity comes from \eqref{eq:stat_mu_gamma} and \eqref{eq:stat_sigma_gamma}.
\end{proof}

\subsubsection{Proof of Proposition \ref{prop:L_to_f}}\label{app:proof_L_to_f}

Given the definition of \(\mathcal{L}\) in \eqref{eq:final_objective}, we can write that for any \(\theta=(\mu,\Sigma)\in\R^d\times\mathcal{S}^d_{++}\),
\[
\begin{aligned}
    \mathcal{L}(\theta)-\mathcal{L}(\theta^*)=\data(\theta)-\data(\theta^*)+\reg(\Sigma)-\reg(\Sigma^*),
\end{aligned}
\]
where \(\theta^*=\left(\mu^*,\Sigma^*\right)\) denotes the global minimizer of \(\mathcal{L}\).

We can write that
\[\data(\theta)-\data(\theta^*)=\E_{x\sim\search_{\mu,\Sigma}}\left[f(x)-f(x^*)\right]-\E_{x\sim\search_{\mu^*,\Sigma^*}}\left[f(x)-f(x^*)\right]\ge f(\mu)-f(x^*)-\beta d,
\]
following Jensen's inequality applied to the first term (since \(f\) is convex) and Lemma \ref{lem:opt_pts}.

It therefore holds that
\[f(\mu)-f(x^*)\le\mathcal{L}(\theta)-\mathcal{L}(\theta^*)+\beta d-\left(\reg(\Sigma)-\reg(\Sigma^*)\right).\]
In order to get a bound on the last term, we note that \[\reg(\Sigma)-\reg(\Sigma^*)=-\beta\log\frac{|\Sigma|}{|\Sigma^*|}\]
and a simple rewriting gives:
\[
\mathcal{L}(\theta)-\mathcal{L}(\theta^*)=\underbrace{\data(\theta)-\data(\theta^*)-\langle\theta-\theta^*,\nabla\data(\theta^*)\rangle}_{\ge\,0}+\underbrace{\reg(\Sigma)-\reg(\Sigma^*)-\langle\Sigma-\Sigma^*, \nabla\reg(\Sigma^*)\rangle}_{=D_\reg(\Sigma,\Sigma^*)}+\langle\theta-\theta^*,\underbrace{\nabla\mathcal{L}(\theta^*)}_{=0}\rangle,
\]
where the first inequality comes from the convexity of \(\data\) (applying Proposition \ref{prop:properties} and the convexity of \(f\)), the second term is exactly the Bregman divergence associated to \(\reg\) and the last equality is due to the optimality of \(\theta^*\). We get directly that \(D_\reg(\Sigma,\Sigma^*)\le\mathcal{L}(\theta)-\mathcal{L}(\theta^*)\) and by developing,
\[D_\reg(\Sigma,\Sigma^*)=-\beta\log\frac{|\Sigma|}{|\Sigma^*|}+\beta\langle\Sigma-\Sigma^*,\left(\Sigma^*\right)^{-1}\rangle=-\beta\log\frac{|\Sigma|}{|\Sigma^*|}+\beta\Tr\left(\Sigma\left(\Sigma^*\right)^{-1}\right)-\beta d.\]

We can observe that, denoting \(M:=\left(\Sigma^*\right)^{-\frac{1}{2}}\Sigma\left(\Sigma^*\right)^{-\frac{1}{2}}\) which belongs to \(\mathcal{S}^d_{++}\) given \(\Sigma\) and \(\Sigma^*\) in \(\mathcal{S}^d_{++}\), one can write that
\[D_\reg(\Sigma,\Sigma^*)=\beta(\Tr(M)-d-\log|M|).\]
Writing \(\left(\lambda_i\right)_{i=1}^d\) the eigenvalues of \(M\), we have that
\[D_\reg(\Sigma,\Sigma^*)=\beta\sum_{i=1}^d(\lambda_i-1-\log\lambda_i).\]
From this point, bounding the desired term \(\reg(\Sigma)-\reg(\Sigma^*)\) consists in upper bounding \(\sum_{i=1}^d\log\lambda_i\) knowing that
\[\beta\sum_{i=1}^d(\lambda_i-1-\log\lambda_i)\le\mathcal{L}(\theta)-\mathcal{L}(\theta^*).\]
For any index \(i\), it holds that if \(\lambda_i\le1\), \(\log\lambda_i\le0\). Otherwise, using the fact that for any \(u\ge0\), \(\exp(u)-1-u\ge\frac{u^2}{2}\), we obtain that
\[\log\lambda_i\le\sqrt{2\left(\lambda_i-1-\log\lambda_i\right)}.\]
Hence, summing the indices and since \(\log\lambda_i\le0\le\sqrt{2\left(\lambda_i-1-\log\lambda_i\right)}\) when \(\lambda_i\le1\),
\[\sum_{i=1}^d\log\lambda_i\le\sum_{i=1}^d\sqrt{2\left(\lambda_i-1-\log\lambda_i\right)}\le\sqrt{2d\sum_{i=1}^d \left(\lambda_i-1-\log\lambda_i\right)}\le\sqrt{\frac{2d\left(\mathcal{L}(\theta)-\mathcal{L}(\theta^*)\right)}{\beta}}.\]
It follows that
\[\reg(\Sigma)-\reg(\Sigma^*)\ge-\sqrt{2d\beta\left(\mathcal{L}(\theta)-\mathcal{L}(\theta^*)\right)},\]
and coming back to the first inequalities,
\[\begin{aligned}
f(\mu)-f(x^*)&\le\mathcal{L}(\theta)-\mathcal{L}(\theta^*)+\sqrt{2d\beta\left(\mathcal{L}(\theta)-\mathcal{L}(\theta^*)\right)}+\beta d\\
&\le \left(\sqrt{\mathcal{L}(\theta)-\mathcal{L}(\theta^*)}+\sqrt{\beta d}\right)^2.\end{aligned}
\]

\subsubsection{Proof of Proposition \ref{prop:bound_sigma_gamma}}\label{app:proof_charac1}

Given a critical point \((\mu^*, \Sigma^*)\) of $\mathcal{L}$, Lemma \ref{lem:opt_pts} ensures that
\begin{equation*}
    \E_{x\sim\search_{\mu^*,\Sigma^*}}[f(x)] - f(x^*) \le\beta d.
\end{equation*}
By applying the growth condition on \(f\), we directly get that
\begin{equation}\label{eq:moment_bound_gamma}
    \E_{z\sim\search}\left[\|\mu^* + \Sigma^* z - x^*\|^\growth\right] \le \frac{\beta d}{\Cr}.
\end{equation}
Since $\growth \ge 1$, the function $y \mapsto \|y\|^\growth$ is convex. Applying Jensen's inequality and noting that $\E_{z\sim\search}[z]=0$, we can bound the distance between \(\mu^*\) and \(x^*\):
\begin{equation*}
    \|\mu^* - x^*\|^\growth = \left\| \E_{z\sim\search}[\mu^* + \Sigma^* z - x^*] \right\|^\growth \le \E_{z\sim\search}\left[\|\mu^* + \Sigma^* z - x^*\|^\growth\right] \le \frac{\beta d}{\Cr},
\end{equation*}
which yields the first inequality $\|\mu^* - x^*\| \le \left(\frac{\beta d}{\Cr}\right)^{1/\growth}$.

Moreover, by applying the triangle inequality and $(a+b)^\growth \le 2^{\growth-1}(a^\growth + b^\growth)$ which holds for any \(a\ge0\), \(b\ge0\) and \(\growth\ge1\), we can write that
\begin{equation*}
    \|\Sigma^* z\|^\growth \le 2^{\growth-1} \left( \|\mu^* + \Sigma^* z - x^*\|^\growth + \|\mu^* - x^*\|^\growth \right).
\end{equation*}
Taking the expectation over $z \sim \search$ and using \eqref{eq:moment_bound_gamma} and the bound on $\|\mu^* - x^*\|^\growth$, we get
\begin{equation}\label{eq:sigma_z_bound}
    \E_{z\sim\search}\left[\|\Sigma^* z\|^\growth\right] \le 2^{\growth-1} \left( \frac{\beta d}{\Cr} + \frac{\beta d}{\Cr} \right) = 2^\growth \frac{\beta d}{\Cr}.
\end{equation}
Let $v \in \R^d$ be a unit eigenvector associated with the largest eigenvalue $\|\Sigma^*\|_2$ of the positive definite matrix $\Sigma^*$. We can lower bound the norm by its projection:
\begin{equation*}
    \|\Sigma^* z\| \ge |v^\top \Sigma^* z| = \|\Sigma^*\|_2 |v^\top z|.
\end{equation*}
Raising to the power $\growth$ and taking the expectation gives
\begin{equation*}
    \E_{z\sim\search}\left[\|\Sigma^* z\|^\growth\right] \ge \|\Sigma^*\|_2^\growth \E_{z\sim\search}\left[|v^\top z|^\growth\right].
\end{equation*}
By spherical symmetry of \(\search\), the marginal moment along any unit vector is identical, hence $\E_{z\sim\search}[|v^\top z|^\growth] = \E_{z\sim\search}[|z_1|^\growth] = m_\growth$. Combining this with \eqref{eq:sigma_z_bound} yields
\begin{equation*}
    m_\growth \|\Sigma^*\|_2^\growth \le 2^\growth \frac{\beta d}{\Cr}.
\end{equation*}
Dividing by $m_\growth$, taking the $\growth$-th root and applying the inequality \(\left\|\Sigma^*\right\|_F\le \sqrt{d}\|\Sigma^*\|_2\) concludes the proof.

\subsubsection{Proof of Proposition \ref{prop:nonconvex_sigma_bound}}\label{app:proof_charac2}

We suppose that there exist \(c_1>0\) and \(c_2\ge0\) such that the function \(f\) has the following property:
\begin{equation}\label{eq:growth_nc}
    \forall x\in\R^d,\quad f(x)-f(x^*)\ge c_1\|x-x^*\|^2-c_2,
\end{equation}
for a given minimizer \(x^*\in\R^d\) of \(f\). 

Given the above assumption and that \(\search\) is standardized and symmetric, it holds that for all \(\left(\mu,\Sigma\right)\in\R^d\times \mathcal{S}^d_{++}\),
\[\begin{aligned}\mathcal{L}(\mu,\Sigma)&=\E_{x\sim\search_{\mu,\Sigma}}\left[f(x)\right]-\beta\log|\Sigma|\\
&\ge\E_{x\sim\search_{\mu,\Sigma}}\left[c_1\|x-x^*\|^2-c_2+f(x^*)\right]-\beta\log|\Sigma|\\
&=c_1\|\mu-x^*\|^2+c_1\|\Sigma\|^2_F-c_2+f(x^*)-\beta\log|\Sigma|.\end{aligned}\]
By applying the AM-GM inequality, we know that
\[\left|\Sigma\Sigma^T\right|\le\left(\frac{\|\Sigma\|^2_F}{d}\right)^d,\]
and therefore
\[\log|\Sigma|=\frac{1}{2}\log\left|\Sigma\Sigma^T\right|\le\frac{d}{2}\log\frac{\|\Sigma\|^2_F}{d}.\]
We can then use the standard inequality \(\log u\le u-1\) for \(u=\frac{c_1}{d\beta}\|\Sigma\|^2_F\) to obtain
\[-\frac{\beta d}{2}\log\frac{\|\Sigma\|^2_F}{d}\ge-\frac{c_1}{2}\|\Sigma\|^2_F+\frac{\beta d}{2}\left(1+\log\frac{c_1}{\beta}\right).\]
Combining the above inequalities, it then follows that
\begin{equation}\label{eq:lb_Sigma}\mathcal{L}(\mu,\Sigma)\ge c_1\|\mu-x^*\|^2+\frac{c_1}{2}\|\Sigma\|^2_F+\frac{\beta d}{2}\left(1+\log\frac{c_1}{\beta}\right)-c_2+f(x^*).\end{equation}

Since \(\left(\mu^*,\Sigma^*\right)\) is a global minimizer of \(\mathcal{L}\), it holds that for any \(\left(\mu,\Sigma\right)\in\R^d\times\mathcal{S}^d_{++}\), and in particular for the couple \(\left(\mu,\Sigma\right)=\left(x^*,\sigma I_d\right)\) with \(\sigma>0\), \(\mathcal{L}(\mu,\Sigma)\ge\mathcal{L}(\mu^*,\Sigma^*)\). Moreover, since \(f\) is \(L\)-smooth it holds that for any \(z\in\R^d\),
\[f(x^*+\sigma z)\le f(x^*)+\frac{L\sigma^2}{2}\|z\|^2.\]
It therefore holds that
\[\begin{aligned}\mathcal{L}(x^*,\sigma I_d)&=\E_{z\sim\search}\left[f(x^*+\sigma z)\right]-\beta d\log\sigma\\
&\le f(x^*)+\frac{Ld\sigma^2}{2}-\beta d\log\sigma.\end{aligned}\]
By applying this inequality together with \eqref{eq:lb_Sigma}, we get the following upper bound:
\[c_1\|\mu^*-x^*\|^2+\frac{c_1}{2}\|\Sigma^*\|^2_F+\frac{\beta d}{2}\left(1+\log\frac{c_1}{\beta}\right)-c_2\le \frac{Ld\sigma^2}{2}-\beta d\log\sigma.\]
The tightest bound is obtained for \(\sigma=\sqrt{\frac{\beta}{L}}\), and by rearranging terms we have that
\[\|\mu^*-x^*\|^2+\frac{1}{2}\|\Sigma^*\|^2_F\le\frac{1}{c_1}\left(c_2+\frac{\beta d}{2}\log \frac{L}{c_1}\right).\]

\section{Proofs of the second moment and variance bounds}\label{app:proofs_var}

\subsection{Computing the moments of the score function }\label{app:proof_score_values}

\begin{proposition}\label{prop:score_values}
    For any \(\mu\in\R^d\) and \(\Sigma\in S^d_{++}\), we have that:
    \begin{enumerate}
        \item \begin{equation}
        \E_{z\sim\search}\left[\|\score{\mu}(\mu+\Sigma z)\|^2\right]=\frac{\mi(\base)}{d}\left\|\Sigma^{-1}\right\|_F^2,
    \end{equation}
        where \(\mi(\base)=\frac{\int_0^\infty r^{d-1}\frac{\base'(r)^2}{\base(r)}dr}{\int_0^\infty r^{d-1}\base(r)dr}\),
        \item for any symmetric \(\Gamma\in\R^{d\times d}\), \begin{equation}
        \E_{z\sim\search}\left[z^T\Gamma z\,\|\score{\mu}(\mu+\Sigma z)\|^2\right]=\frac{\mii(\base)}{d(d+2)}\left(2\Tr(\Gamma \Sigma^{-2})+\Tr(\Gamma)\left\|\Sigma^{-1}\right\|_F^2\right),
    \end{equation}
    where \(\mii(\base)=\frac{\int_0^\infty r^{d+1}\frac{\base'(r)^2}{\base(r)}dr}{\int_0^\infty r^{d-1}\base(r)dr}\),
    \item \begin{equation}\begin{aligned}\E_{z\sim\search}\left[\|\Sigma z\|^4\|\score{\mu}(\mu+\Sigma z)\|^2\right]=\frac{\mv(\base)}{d(d+2)(d+4)}\left(\|\Sigma\|^4_F\left\|\Sigma^{-1}\right\|^2_F+4(d+2)\|\Sigma\|^2_F+2\left\|\Sigma^2\right\|^2_F\left\|\Sigma^{-1}\right\|^2_F\right),\end{aligned}\end{equation}
    where \(\mv(\base)=\frac{\int_0^\infty r^{d+3}\frac{\base'(r)^2}{\base(r)}dr}{\int_0^\infty r^{d-1}\base(r)dr}\).
    \item \begin{equation}
        \E_{z\sim\search}\left[\|\score{\Sigma}(\mu+\Sigma z)\|_F^2\right]=\left(\frac{\mii(\base)}{d}-1\right)\left\|\Sigma^{-1}\right\|_F^2,
    \end{equation}
    \item for any symmetric \(\Gamma\in\R^{d\times d}\), \begin{equation}\begin{aligned}
        \E_{z\sim\search}\left[z^T\Gamma z\,\|\score{\Sigma}(\mu+\Sigma z)\|_F^2\right]=&~\frac{1}{d(d+2)}\left(\mv(\base)+\miii(\base)\right)\Tr(\Gamma)\left\|\Sigma^{-1}\right\|_F^2\\&+\frac{2}{d(d+2)}(\mv(\base)+2\miii(\base))\Tr(\Gamma\Sigma^{-2}),
    \end{aligned}\end{equation}
    where \(\miii(\base)=\frac{\int_0^\infty r^{d+2}\base'(r)dr}{\int_0^\infty r^{d-1}\base(r)dr}\),

    \item \begin{equation}\begin{aligned}
\E_{z\sim\search}\left[
\|\Sigma z\|^4
\|\score{\Sigma}(\mu+\Sigma z)\|_F^2
\right]
&=
\frac{\mvi(\base)+\mvii(\base)}{d(d+2)(d+4)}
\left(\left\|\Sigma\right\|_F^4\left\|\Sigma^{-1}\right\|_F^2+2\left\|\Sigma^2\right\|^2_F\left\|\Sigma^{-1}\right\|_F^2\right)\\
&\quad+\frac{4}{d(d+4)}\left(2\mvi(\base)+\mvii(\base)\right)\left\|\Sigma\right\|^2_F,
\end{aligned}\end{equation}
where \(\mvi(\base)=\frac{\int_0^\infty r^{d+4}\base'(r)dr}{\int_0^\infty r^{d-1}\base(r)dr}\) and \(\mvii(\base)=\frac{\int_0^\infty r^{d+5}\frac{\base'(r)^2}{\base(r)}dr}
{\int_0^\infty r^{d-1}\base(r)dr}\).
    \end{enumerate}
    
\end{proposition}

\noindent 1. Given equation \eqref{eq:score}, we know that
\[\|\score{\mu}(\mu+\Sigma z)\|^2=z^T\Sigma^{-2}z\frac{\psi(\|z\|)^2}{\|z\|^2},\]
where \(\psi:r\mapsto\frac{\base'(r)}{\base(r)}\).
Consequently,
\[\E_{z\sim\search}\left[\|\score{\mu}(\mu+\Sigma z)\|^2\right]=\int_{\R^d}z^T\Sigma^{-2}z\frac{\psi(\|z\|)^2}{\|z\|^2}\search(z)dz,\]
where \(\search:x\mapsto \normC\base(\|x\|)\) for the normalization constant \(C=\left(\VolS\int_0^{\infty}r^{d-1}\base(r)dr\right)^{-1}\). Using polar coordinates, we get that
\[\E_{z\sim\search}\left[\|\score{\mu}(\mu+\Sigma z)\|^2\right]=\normC\int_{\Sd}\int_0^\infty\theta^T\Sigma^{-2}\theta r^{d-1}\psi(r)^2\base(r)drd\theta,\]
and since \(\int_{\Sd}\theta\theta^Td\theta=\frac{\text{Vol}\left(\mathbb S^{d-1}\right)}{d}I_d\), we can conclude that
\[\E_{z\sim\search}\left[\|\score{\mu}(\mu+\Sigma z)\|^2\right]=\frac{1}{d}\frac{\int_0^\infty r^{d-1}\frac{\base'(r)^2}{\base(r)}dr}{\int_0^\infty r^{d-1}\base(r)dr}\left\|\Sigma^{-1}\right\|^2_F.\]
\noindent 2. We can write that
\[z^T\Gamma z\,\|\score{\mu}(\mu+\Sigma z)\|^2=z^T\Gamma zz^T\Sigma^{-2}z\frac{\psi(\|z\|)^2}{\|z\|^2}.\]
Hence,
\[\E_{z\sim\search}\left[z^T\Gamma z\,\|\score{\mu}(\mu+\Sigma z)\|^2\right]=\normC\int_{\R^d}z^T\Gamma zz^T\Sigma^{-2}z\frac{\psi(\|z\|)^2}{\|z\|^2}\base(\|z\|)dz,\]
and in polar coordinates,
\[\E_{z\sim\search}\left[z^T\Gamma z\,\|\score{\mu}(\mu+\Sigma z)\|^2\right]=\normC\int_{\Sd}\int_0^\infty \theta^T\Gamma \theta\theta^T\Sigma^{-2}\theta r^{d+1}\frac{\base'(r)^2}{\base(r)}drd\theta.\]
Since it is known that for any symmetric \(A\in\R^{d\times d}\) and \(B\in \R^{d\times d}\), 
\begin{equation}\label{eq:isserlis2}\int_{\Sd}\theta^TA\theta\theta^TB\theta d\theta=\frac{\VolS}{d(d+2)}\left(\Tr(A)\Tr(B)+2\Tr(AB)\right),\end{equation}
we get the final estimate:
\[\E_{z\sim\search}\left[z^T\Gamma z\,\|\score{\mu}(\mu+\Sigma z)\|^2\right]=\frac{1}{d(d+2)}\frac{\int_0^\infty r^{d+1}\frac{\base'(r)^2}{\base(r)}dr}{\int_0^\infty r^{d-1}\base(r)dr}\left(\Tr(\Gamma)\left\|\Sigma^{-1}\right\|^2_F+2\Tr\left(\Gamma\Sigma^{-2}\right)\right).\]

\noindent 3. Following the second point, it is straightforward to write that
\[\E_{z\sim\search}\left[\|\Sigma z\|^4\|\score{\mu}(\mu+\Sigma z)\|^2\right]=\normC\int_{\Sd}\int_0^\infty \theta^T\Sigma^2\theta\theta^T\Sigma^2\theta\theta^T\Sigma^{-2}\theta r^{d+3}\frac{\base'(r)^2}{\base(r)}drd\theta.\]
Then, applying Isserlis' Theorem we have that for any \(\left(A,B,C\right)\in\left(\mathcal{S}^d_{++}\right)^3\),
\begin{equation}\label{eq:isserlis3}\begin{aligned}
    \int_\Sd\theta^TA\theta\theta^TB\theta\theta^TC\theta d\theta&=\frac{\VolS}{d(d+2)(d+4)}(\Tr(A)\Tr(B)\Tr(C)+2\Tr(A)\Tr(BC)\\&\qquad+2\Tr(B)\Tr(AC)+2\Tr(C)\Tr(AB)+8\Tr(ABC)),\end{aligned}
\end{equation}
which implies that
\begin{equation}\label{eq:isserlis_applied}
\int_\Sd\theta^T\Sigma^2\theta\theta^T\Sigma^2\theta\theta^T\Sigma^{-2}\theta d\theta=\frac{\VolS}{d(d+2)(d+4)}\left(\|\Sigma\|^4_F\left\|\Sigma^{-1}\right\|^2_F+4(d+2)\|\Sigma\|^2_F+2\left\|\Sigma^2\right\|^2_F\left\|\Sigma^{-1}\right\|^2_F\right).
\end{equation}
Injecting the expression of \(\normC\), it follows that
\[\begin{aligned}\E_{z\sim\search}\left[\|\Sigma z\|^4\|\score{\mu}(\mu+\Sigma z)\|^2\right]=\frac{\mv(\base)}{d(d+2)(d+4)}\left(\|\Sigma\|^4_F\left\|\Sigma^{-1}\right\|^2_F+4(d+2)\|\Sigma\|^2_F+2\left\|\Sigma^2\right\|^2_F\left\|\Sigma^{-1}\right\|^2_F\right),\end{aligned}\]
where \(\mv(\base)=\frac{\int_0^\infty r^{d+3}\frac{\base'(r)^2}{\base(r)}dr}{\int_0^\infty r^{d-1}\base(r)dr}\).

\noindent 4. We know following equation \eqref{eq:score} that for a full scaling matrix \(\Sigma\in S^d_{++}\),
\begin{align*}
\|\score{\Sigma}(\mu+\Sigma z)\|_F^2
&=\left\|\Sigma^{-1}\left(I_d+\frac{zz^T}{\|z\|}\psi(\|z\|)\right)\right\|_F^2\\
&=\left\|\Sigma^{-1}\right\|_F^2
+2\,\Tr\!\left(\Sigma^{-2}zz^T\right)\frac{\psi(\|z\|)}{\|z\|}
+\Tr\!\left(\Sigma^{-2}zz^Tzz^T\right)\frac{\psi(\|z\|)^2}{\|z\|^2}.
\end{align*}
Consequently,
\begin{equation}\label{eq:decomp_grad_Sigma}
\|\score{\Sigma}(\mu+\Sigma z)\|_F^2
=\left\|\Sigma^{-1}\right\|_F^2
+2\,\Tr\!\left(\Sigma^{-2}zz^T\right)\frac{\psi(\|z\|)}{\|z\|}
+\Tr\!\left(\Sigma^{-2}zz^Tzz^T\right)\frac{\psi(\|z\|)^2}{\|z\|^2}.
\end{equation}

Computing the desired estimate therefore consists in calculating the expectation of the three terms above with respect to \(\search\).
First, trivially,
\[
\E_{z\sim\search}\!\left[\left\|\Sigma^{-1}\right\|_F^2\right]
=\left\|\Sigma^{-1}\right\|_F^2.
\]

For the second term,
\begin{align*}
\E_{z\sim\search}\!\left[
\Tr\!\left(\Sigma^{-2}zz^T\right)\frac{\psi(\|z\|)}{\|z\|}
\right]
&=\Tr\!\left(
\Sigma^{-2}\int_{\R^d}zz^T\frac{\psi(\|z\|)}{\|z\|}\search(z)\,dz
\right)\\
&=\Tr\!\left(
\Sigma^{-2}\normC\int_{\Sd}\int_0^\infty
\theta\theta^T r^d\base'(r)\,dr\,d\theta
\right).
\end{align*}
Since \(\int_{\Sd}\theta\theta^T\,d\theta=\frac{\VolS}{d}I_d\), we obtain
\[
\E_{z\sim\search}\!\left[
\Tr\!\left(\Sigma^{-2}zz^T\right)\frac{\psi(\|z\|)}{\|z\|}
\right]
=\frac{1}{d}
\frac{\int_0^\infty r^d\base'(r)\,dr}
{\int_0^\infty r^{d-1}\base(r)\,dr}
\Tr(\Sigma^{-2})
=-\left\|\Sigma^{-1}\right\|_F^2,
\]
where the last equality follows from integration by parts.

For the third term, note that
\[
\Tr\!\left(\Sigma^{-2}zz^Tzz^T\right)
=(z^T\Sigma^{-2}z)\,\|z\|^2,
\]
and hence
\[
\Tr\!\left(\Sigma^{-2}zz^Tzz^T\right)\frac{\psi(\|z\|)^2}{\|z\|^2}
=z^T\Sigma^{-2}z\,\psi(\|z\|)^2.
\]
Therefore,
\begin{align*}
\E_{z\sim\search}\!\left[
\Tr\!\left(\Sigma^{-2}zz^Tzz^T\right)\frac{\psi(\|z\|)^2}{\|z\|^2}
\right]
&=
\normC\int_{\Sd}\int_0^\infty
\theta^T\Sigma^{-2}\theta\,
r^{d+1}\frac{\base'(r)^2}{\base(r)}\,dr\,d\theta\\
&=
\frac{1}{d}
\frac{\int_0^\infty r^{d+1}\frac{\base'(r)^2}{\base(r)}\,dr}
{\int_0^\infty r^{d-1}\base(r)\,dr}
\left\|\Sigma^{-1}\right\|_F^2.
\end{align*}

Summing the three contributions yields
\[
\E_{z\sim\search}\!\left[
\|\score{\Sigma}(\mu+\Sigma z)\|_F^2
\right]
=\left(\frac{\mii(\base)}{d}-1\right)\left\|\Sigma^{-1}\right\|_F^2,
\]
where
\[
\mii(\base)
=\frac{\int_0^\infty r^{d+1}\frac{\base'(r)^2}{\base(r)}\,dr}
{\int_0^\infty r^{d-1}\base(r)\,dr}.
\]
\noindent 5. Following the decomposition \eqref{eq:decomp_grad_Sigma}, we compute
\[
\E_{z\sim\search}\!\left[
z^T\Gamma z\,
\|\score{\Sigma}(\mu+\Sigma z)\|_F^2
\right].
\]
The first term satisfies
\[
\E_{z\sim\search}\!\left[
z^T\Gamma z\,\left\|\Sigma^{-1}\right\|_F^2
\right]
=
\frac{1}{d}
\frac{\int_0^\infty r^{d+1}\base(r)\,dr}
{\int_0^\infty r^{d-1}\base(r)\,dr}
\Tr(\Gamma)\left\|\Sigma^{-1}\right\|_F^2.
\]

For the second term,
\begin{align*}
\E_{z\sim\search}\!\left[
z^T\Gamma z\,
\Tr\!\left(\Sigma^{-2}zz^T\right)
\frac{\psi(\|z\|)}{\|z\|}
\right]
&=
\normC\int_{\Sd}\int_0^\infty
\theta^T\Gamma\theta\theta^T\Sigma^{-2}\theta
 r^{d+2}\base'(r)drd\theta\\
&=
\frac{\miii(\base)}{d(d+2)}
\left(
\Tr(\Gamma)\left\|\Sigma^{-1}\right\|_F^2
+2\Tr\left(\Gamma\Sigma^{-2}\right)
\right),
\end{align*}
where \(\miii(\base)=\frac{\int_0^\infty r^{d+2}\base'(r)dr}
{\int_0^\infty r^{d-1}\base(r)dr}\).

Finally,
\begin{align*}
\E_{z\sim\search}\!\left[
z^T\Gamma z\,
\Tr\!\left(\Sigma^{-2}zz^Tzz^T\right)
\frac{\psi(\|z\|)^2}{\|z\|^2}
\right]
&=
\normC\int_{\Sd}\int_0^\infty
(\theta^T\Gamma\theta)(\theta^T\Sigma^{-2}\theta)
\,r^{d+3}\frac{\base'(r)^2}{\base(r)}\,dr\,d\theta\\
&=
\frac{\mv(\base)}{d(d+2)}
\left(
\Tr(\Gamma)\left\|\Sigma^{-1}\right\|_F^2
+2\Tr\left(\Gamma\Sigma^{-2}\right)
\right),
\end{align*}
where we recall that \(\mv(\base)=\frac{\int_0^\infty r^{d+3}\frac{\base'(r)^2}{\base(r)}dr}
{\int_0^\infty r^{d-1}\base(r)dr}\).

Collecting the three terms and noticing that \(-(d+2)\int_0^\infty r^{d+1}\base(r)dr=\int_0^\infty r^{d+2}\base'(r)dr\), we obtain
\begin{align*}
\E_{z\sim\search}\!\left[
z^T\Gamma z\,
\|\score{\Sigma}(\mu+\Sigma z)\|_F^2
\right]
&=
\frac{1}{d(d+2)}
\bigl(\mv(\base)+\miii(\base)\bigr)
\Tr(\Gamma)\left\|\Sigma^{-1}\right\|_F^2\\
&\quad+\frac{2}{d(d+2)}\bigl(\mv(\base)+2\miii(\base)\bigr)\Tr\left(\Gamma\Sigma^{-2}\right).
\end{align*}

\noindent 6. We compute the quantity below by applying the same strategy as in the previous point
\[
\E_{z\sim\search}\!\left[
\|\Sigma z\|^4
\|\score{\Sigma}(\mu+\Sigma z)\|_F^2
\right].
\]
First, we have that
\[
\E_{z\sim\search}\!\left[
\|\Sigma z\|^4\left\|\Sigma^{-1}\right\|_F^2
\right]
=
\normC\left\|\Sigma^{-1}\right\|^2_F\int_\Sd\int_0^\infty\theta^T\Sigma^2\theta\theta^T\Sigma^{2}\theta r^{d+3}\base(r)drd\theta,
\]
and given \eqref{eq:isserlis2}, we have that
\[\E_{z\sim\search}\!\left[
\|\Sigma z\|^4\left\|\Sigma^{-1}\right\|_F^2
\right]=\frac{1}{d(d+2)}\frac{\int_0^\infty r^{d+3}\base(r)dr}{\int_0^\infty r^{d-1}\base(r)dr}\left(\left\|\Sigma\right\|^4_F\left\|\Sigma^{-1}\right\|_F^2+2\left\|\Sigma^2\right\|^2_F\left\|\Sigma^{-1}\right\|_F^2\right).\]
In addition,
\[
\E_{z\sim\search}\!\left[
\|\Sigma z\|^4
\Tr\!\left(\Sigma^{-2}zz^T\right)
\frac{\psi(\|z\|)}{\|z\|}
\right]
=
\normC\int_{\Sd}\int_0^\infty
\theta^T\Sigma^2\theta\theta^T\Sigma^2\theta\theta^T\Sigma^{-2}\theta r^{d+4}\base'(r)drd\theta,\]
and given equality \eqref{eq:isserlis_applied},
\[
\E_{z\sim\search}\!\left[
\|\Sigma z\|^4
\Tr\!\left(\Sigma^{-2}zz^T\right)
\frac{\psi(\|z\|)}{\|z\|}
\right]
=\frac{\mvi(\base)}{d(d+2)(d+4)}\left(\|\Sigma\|^4_F\left\|\Sigma^{-1}\right\|^2_F+4(d+2)\|\Sigma\|^2_F+2\left\|\Sigma^2\right\|^2_F\left\|\Sigma^{-1}\right\|^2_F\right),\]
where \(\mvi(\base)=\frac{\int_0^\infty r^{d+4}\base'(r)dr}{\int_0^\infty r^{d-1}\base(r)dr}\). Since by integration by parts \(\int_0^\infty r^{d+4}\base'(r)dr=-(d+4)\int_0^\infty r^{d+3}\base(r)dr\), it follows that
\[\begin{aligned}\E_{z\sim\search}\!\left[
\|\Sigma z\|^4\left\|\Sigma^{-1}\right\|_F^2+2\|\Sigma z\|^4
\Tr\left(\Sigma^{-2}zz^T\right)
\frac{\psi(\|z\|)}{\|z\|}
\right]&=\frac{\mvi(\base)}{d(d+2)(d+4)}\left(\|\Sigma\|^4_F\left\|\Sigma^{-1}\right\|^2_F+2\left\|\Sigma^2\right\|^2_F\left\|\Sigma^{-1}\right\|^2_F\right)\\&\quad+~\frac{8\mvi(\base)}{d(d+4)}\|\Sigma\|^2_F\end{aligned}\]

Finally,
\begin{align*}
\E_{z\sim\search}\!\left[
\|\Sigma z\|^4
\Tr\!\left(\Sigma^{-2}zz^Tzz^T\right)
\frac{\psi(\|z\|)^2}{\|z\|^2}
\right]
&=
\normC\int_{\Sd}\int_0^\infty
\theta^T\Sigma^2\theta\theta^T\Sigma^2\theta\theta^T\Sigma^{-2}\theta
r^{d+5}\frac{\base'(r)^2}{\base(r)}drd\theta\\
&=
\frac{\mvii(\base)}{d(d+2)(d+4)}
\left(\|\Sigma\|^4_F\left\|\Sigma^{-1}\right\|^2_F+4(d+2)\|\Sigma\|^2_F+2\left\|\Sigma^2\right\|^2_F\left\|\Sigma^{-1}\right\|^2_F\right),
\end{align*}
where \(\mvii(\base)=\frac{\int_0^\infty r^{d+5}\frac{\base'(r)^2}{\base(r)}dr}
{\int_0^\infty r^{d-1}\base(r)dr}\).

Collecting the three terms, we obtain 
\begin{align*}
\E_{z\sim\search}\left[
\|\Sigma z\|^4
\|\score{\Sigma}(\mu+\Sigma z)\|_F^2
\right]
&=
\frac{\mvi(\base)+\mvii(\base)}{d(d+2)(d+4)}
\left(\left\|\Sigma\right\|_F^4\left\|\Sigma^{-1}\right\|_F^2+2\left\|\Sigma^2\right\|^2_F\left\|\Sigma^{-1}\right\|_F^2\right)\\
&\quad+\frac{4}{d(d+4)}\left(2\mvi(\base)+\mvii(\base)\right)\left\|\Sigma\right\|^2_F.
\end{align*}

\subsection{Proof of the first two claims of Theorem \ref{thm:bounds_Lip_light}}\label{sec:proof_bounds_Lip}

We first prove the following theorem bounding the second moment according to the moments \(\left(m_i(\base)\right)_{i=1}^4\) defined in Appendix \ref{app:proof_constants_expl}.

\begin{theorem}\label{thm:bounds_Lip}
Let \(f:\R^d\to\R\) be a continuous function and the search distribution \(\search\) be defined by \eqref{eq:loc-sca}. If \(f\) is \(\Lip\)-Lipschitz, then for any \(\left(\mu,\Sigma\right)\in\Theta_{\Lip,\beta}\),
\begin{equation}\E_{z\sim\search}\left\|\geng_{\mu}(\mu,\Sigma;z)\right\|^2\le a_\mu\left\|\mu- x^*\right\|^2+a_\Sigma\|\Sigma\|^2_F\
+a_*,\end{equation}
where \( x^*\in\arg\min_{x\in\R^d}f(x)\)
and with the following constants.
\begin{table}[H]
\caption{Value of the constants in the Lipschitz case}
    \centering
    \begin{tabular}{|c|c|c|c|}
        \hline
        \textbf{Estimate \(\geng\)} & \(a_\mu\) & \(a_\Sigma\) & \(a_*\) \\
        \hline
        \(\gnaive{}\) & \(2\frac{\Lip^4}{\beta^2}\mi(\base)\) & \(\frac{2}{d+2}\frac{\Lip^4}{\beta^2}\mii(\base)\) & \(2\frac{\Lip^2}{\beta^2}\mi(\base)f( x^*)^2+4\frac{\Lip^2}{d+2}\mii(\base)\) \\

        \(\gdiff{}\) & \(0\) & \(\frac{1}{d+2}\frac{\Lip^4}{\beta^2}\mii(\base)\) & \(2\frac{\Lip^2}{d+2}\mii(\base)\)  \\
        \(\gmirror{}\) & \(0\) & \(\frac{1}{d+2}\frac{\Lip^4}{\beta^2}\mii(\base)\) & \(2\frac{\Lip^2}{d+2}\mii(\base)\)  \\
        \(\gmirrorfd{}\) & \(0\) & \(\frac{1}{d+2}\frac{\Lip^4}{\beta^2}\mii(\base)\) & \(2\frac{\Lip^2}{d+2}\mii(\base)\)  \\
        \hline
    \end{tabular}
\end{table}
In addition,
\begin{equation}\E_{z\sim\search}\left\|\geng_{\Sigma}(\mu,\Sigma;z)\right\|_F^2\le b_\mu\left\|\mu- x^*\right\|^2+b_\Sigma\|\Sigma\|^2_F\
    +b_*,\end{equation}
with the following constants.
\begin{table}[H]
\caption{Value of the constants in the Lipschitz case}
    \centering
    \begin{tabular}{|c|c|c|c|}
        \hline
        \textbf{Estimate \(\geng\)} & \(b_\mu\) & \(b_\Sigma\) & \(b_*\) \\
        \hline
        \(\gnaive{}\) & \(2\frac{\Lip^4}{\beta^2}(\mii(\base)-d)\) & \(\frac{2}{d+2}\frac{\Lip^4}{\beta^2}(\mv(\base)+\miii(\base))\) & \(2\frac{\Lip^2}{\beta^2}(\mii(\base)-d)f( x^*)^2+\frac{4\Lip^2}{d+2}(\mv(\base)+2\miii(\base))\) \\

        \(\gdiff{}\) & \(0\) & \(\frac{1}{d+2}\frac{\Lip^4}{\beta^2}(\mv(\base)+\miii(\base))\) & \(\frac{2\Lip^2}{d+2}(\mv(\base)+2\miii(\base))\)  \\
        \(\gmirror{}\) & \(2\frac{\Lip^4}{\beta^2}(\mii(\base)-d)\) & \(\frac{2}{d+2}\frac{\Lip^4}{\beta^2}(\mv(\base)+\miii(\base))\) & \(2\frac{\Lip^2}{\beta^2}(\mii(\base)-d)f( x^*)^2+\frac{4\Lip^2}{d+2}(\mv(\base)+2\miii(\base))\) \\
        \(\gmirrorfd{}\) & \(0\) & \(\frac{1}{d+2}\frac{\Lip^4}{\beta^2}(\mv(\base)+\miii(\base))\) & \(\frac{2\Lip^2}{d+2}(\mv(\base)+2\miii(\base))\) \\ 
        \hline
    \end{tabular}
\end{table}
    The above bounds depend on density-dependent constants \(m_i(\base)\) that are defined in Appendix \ref{app:proof_constants_expl}.
\end{theorem}

\begin{proof}
The second moment bounds given in Theorem \ref{thm:bounds_Lip} rely on the computation of the moments of the score function given in Proposition \ref{prop:score_values}. We give below the computations for finding \(\left(a_\mu,a_\Sigma,a_*,b_\mu,b_\Sigma,b_*\right)\) such that for any \(\left(\mu,\Sigma\right)\in\Theta_{\Lip,\beta}\)
\[\E_{z\sim\search}\left\|\geng_{\mu}(\mu,\Sigma;z)\right\|^2\le a_\mu\left\|\mu- x^*\right\|^2+a_\Sigma\|\Sigma\|^2_F\
+a_*,\\
\E_{z\sim\search}\left\|\geng_{\Sigma}(\mu,\Sigma;z)\right\|_F^2\le b_\mu\left\|\mu- x^*\right\|^2+b_\Sigma\|\Sigma\|^2_F\
+b_*\]
where \( x^*\in\arg\min_{x\in\R^d}f(x)\).

\paragraph{Naive estimator \(\gnaive{\mu,\Sigma}\)} Recall the definition of \(\gnaive{\mu,\Sigma}\) for a given sample \(z\sim\search\):
\begin{equation*}
    \gnaive{\mu,\Sigma}(\mu,\Sigma;z)=f(\mu+\Sigma z)\score{\mu,\Sigma}(\mu+\Sigma z),
\end{equation*}
Since \(f\) is \(\Lip\)-Lipschitz, it holds that for any \(\mu\in\R^d\), \(\bar\mu\in\R^d\) and \(\Sigma\in S^d_{++}\),
\[\begin{aligned}\forall z\in\R^d,\quad f(\mu+\Sigma z)^2&\leq2f(\bar\mu)^2+2\Lip^2\left\|\mu+\Sigma z-\bar\mu\right\|^2 \\&= 2f(\bar\mu)^2+2\Lip^2\left\|\mu-\bar\mu\right\|^2+ 2\Lip^2 \left\|\Sigma z\right\|^2 +4\Lip^2\langle \Sigma z,\mu-\bar\mu\rangle.\end{aligned} \]
Note that \(z\mapsto \langle \Sigma z,\mu-\bar\mu\rangle\) is an odd function and it is trivial to show that \(\left\|\score{\mu}(\mu+\Sigma z)\right\|^2\search(z)\) and \(\left\|\score{\Sigma}(\mu+\Sigma z)\right\|^2_F\search(z)\) are even. Integrating the product of these terms on \(\R^d\), which is a symmetric set, gives us that
\[\E_{z\sim\search}\left[\langle \Sigma z,\mu-\bar\mu\rangle\left\|\score{\mu}(\mu+\Sigma z)\right\|^2\right]=\E_{z\sim\search}\left[\langle \Sigma z,\mu-\bar\mu\rangle\left\|\score{\Sigma}(\mu+\Sigma z)\right\|_F^2\right]=0.\]
By setting \(\bar\mu=x^*\), it holds therefore that:
\[\begin{aligned}\E_{z\sim\search}\left\|\gnaive{\mu}(z)\right\|^2&\leq2\Lip^2 \left\|\mu- x^*\right\|^2\E_{z\sim\search}\left[\left\|\score{\mu}(\mu+\Sigma z)\right\|^2\right]+2\Lip^2\E_{z\sim\search}\left[\left\|\Sigma z\right\|^2\left\|\score{\mu}(\mu+\Sigma z)\right\|^2\right]\\&\quad+~2f( x^*)^2\E_{z\sim\search}\left[\left\|\score{\mu}(\mu+\Sigma z)\right\|^2\right],\end{aligned}\]
and similarly for \(\gnaive{\Sigma}\). Proposition \ref{prop:score_values} states that
\[\E_{z\sim\search}\left[\|\score{\mu}(\mu+\Sigma z)\|^2\right]=\frac{\mi(\base)}{d}\left\|\Sigma^{-1}\right\|_F^2,\quad\mi(\base)=\frac{\int_0^\infty r^{d-1}\frac{\base'(r)^2}{\base(r)}dr}{\int_0^\infty r^{d-1}\base(r)dr},\]
and
\[\E_{z\sim\search}\left[\|\Sigma z\|^2\|\score{\mu}(\mu+\Sigma z)\|^2\right]=\frac{\mii(\base)}{d(d+2)}\left(2d+\left\|\Sigma\right\|_F^2\left\|\Sigma^{-1}\right\|_F^2\right),\quad
\mii(\base)=\frac{\int_0^\infty r^{d+1}\frac{\base'(r)^2}{\base(r)}dr}{\int_0^\infty r^{d-1}\base(r)dr}.\]
As a consequence, we can write that
\[\begin{aligned}\E_{z\sim\search}\left\|\gnaive{\mu}(\mu,\Sigma;z)\right\|^2&\leq2\Lip^2\frac{\mi(\base)}{d}\left\|\Sigma^{-1}\right\|_F^2 \left\|\mu- x^*\right\|^2+2\frac{\mii(\base)}{d(d+2)}\Lip^2\left\|\Sigma^{-1}\right\|_F^2\left\|\Sigma\right\|_F^2\\&\quad+~4\frac{\mii(\base)}{d+2}\Lip^2+2\frac{\mi(\base)}{d}\left\|\Sigma^{-1}\right\|_F^2f( x^*)^2.\end{aligned}\]
In addition, for any \(\left(\mu,\Sigma\right)\in\Theta_{\Lip,\beta}\), we have that \(\sigma_{\min}(\Sigma)\ge\frac{\beta}{\Lip}\) and consequently,
\begin{equation}\label{eq:bound_SigmaM}\left\|\Sigma^{-1}\right\|^2_F\le d\frac{\Lip^2}{\beta^2}.\end{equation}
By injecting this inequality (and since \(\mi(\base)\) and \(\mii(\base)\) are positive), we finally get that
\[a_\mu=2\frac{\Lip^4}{\beta^2}\mi(\base),\quad a_\Sigma=\frac{2}{d+2}\frac{\Lip^4}{\beta^2}\mii(\base),\quad a_*=2\frac{\Lip^2}{\beta^2}\mi(\base)f( x^*)^2+4\frac{\Lip^2}{d+2}\mii(\base).\]
Following the same strategy, Proposition \ref{prop:score_values} ensures that
\[\E_{z\sim\search}\left[\|\score{\Sigma}(\mu+\Sigma z)\|_F^2\right]=\left(\frac{\mii(\base)}{d}-1\right)\left\|\Sigma^{-1}\right\|_F^2,\]
and
\[\begin{aligned}
        \E_{z\sim\search}\left[\|\Sigma z\|^2\|\score{\Sigma}(\mu+\Sigma z)\|_F^2\right]=&~\frac{1}{d(d+2)}\left(\mv(\base)+\miii(\base)\right)\left\|\Sigma\right\|_F^2\left\|\Sigma^{-1}\right\|_F^2\\&+\frac{2}{d+2}(\mv(\base)+2\miii(\base)),
    \end{aligned}\]
where \(\mv(\base)=\frac{\int_0^\infty r^{d+3}\frac{\base'(r)^2}{\base(r)}dr}{\int_0^\infty r^{d-1}\base(r)dr}\) and \(\miii(\base)=\frac{\int_0^\infty r^{d+2}\base'(r)dr}{\int_0^\infty r^{d-1}\base(r)dr}\). By applying these equalities and \eqref{eq:bound_SigmaM}, we get that
\[\begin{gathered}b_\mu=2\frac{\Lip^4}{\beta^2}(\mii(\base)-d),\quad b_\Sigma=\frac{2}{d+2}\frac{\Lip^4}{\beta^2}\left(\mv(\base)+\miii(\base)\right),\\ b_*=2\frac{\Lip^2}{\beta^2}(\mii(\base)-d)f( x^*)^2+\frac{4}{d+2}\Lip^2\left(\mv(\base)+2\miii(\base)\right).\end{gathered}\]

\paragraph{Finite difference estimate \(\gdiff{\mu,\Sigma}\)} For a given sample \(z\sim\search\), this estimate is defined as
\[\gdiff{\mu,\Sigma}(\mu,\Sigma;z)=\left(f(\mu+\Sigma z)-f(\mu)\right)\score{\mu,\Sigma}(\mu+\Sigma z).\]
Since \(f\) is supposed to be \(\Lip\)-Lipschitz, we directly have that
\[\left(f(\mu+\Sigma z)-f(\mu)\right)^2\le\Lip^2\left\|\Sigma z\right\|^2,\]
and as a consequence
\[\begin{gathered}\E_{z\sim\search}\left\|\gdiff{\mu}(\mu,\Sigma;z)\right\|^2\le\Lip^2\E_{z\sim\search}\left[\left\|\Sigma z\right\|^2\left\|\score{\mu}(\mu+\Sigma z)\right\|^2\right],\\\E_{z\sim\search}\left\|\gdiff{\Sigma}(\mu,\Sigma;z)\right\|_F^2\le\Lip^2\E_{z\sim\search}\left[\left\|\Sigma z\right\|^2\left\|\score{\Sigma}(\mu+\Sigma z)\right\|_F^2\right].\end{gathered}\]
Then, by applying Proposition \ref{prop:score_values} and inequality \eqref{eq:bound_SigmaM} which is valid since \(\left(\mu,\Sigma\right)\in\Theta_{\Lip,\beta}\), it is straightforward that
\[\begin{gathered}a_\mu=b_\mu=0,\quad a_\Sigma=\frac{1}{d+2}\frac{\Lip^4}{\beta^2}\mii(\base),\quad a_*=\frac{2}{d+2}\Lip^2\mii(\base),\\
b_\Sigma=\frac{1}{d+2}\frac{\Lip^4}{\beta^2}(\mv(\base)+\miii(\base)),\quad b_*=\frac{2}{d+2}\Lip^2(\mv(\base)+2\miii(\base)).\end{gathered}\]

\paragraph{Mirror estimate \(\gmirror{\mu,\Sigma}\)} The mirror estimate is defined by
\[\gmirror{\mu,\Sigma}(\mu,\Sigma;z)=\frac{1}{2}\left(\gnaive{\mu,\Sigma}(\mu,\Sigma;z)+\gnaive{\mu,\Sigma}(\mu,\Sigma;-z)\right),\]
for a given sample \(z\sim\search\). 

We recall that the score function for elliptic location-scale distributions is explicit and following \eqref{eq:score}, we have that for all \(z\in\R^d\),
\[\score{\mu}(\mu+\Sigma z)=-\Sigma^{-1}\frac{z}{\|z\|}\frac{\base'(\|z\|)}{\base(\|z\|)},\]
and 
\[\score{\Sigma}(\mu+\Sigma z)=-\Sigma^{-1}\left(I_d+\frac{zz^T}{\|z\|}\frac{\base'(\|z\|)}{\base(\|z\|)}\right).\]
It is therefore straightforward that \(z\mapsto\score{\mu}(\mu+\Sigma z)\) is an odd function and \(z\mapsto\score{\Sigma}(\mu+\Sigma z)\) is even. It follows that
\[\gmirror{\mu}(\mu,\Sigma;z)=\frac{1}{2}\bigl(f(\mu+\Sigma z)-f(\mu-\Sigma z)\bigr)\score{\mu}\left(\mu+\Sigma z\right),\]
and 
\[\gmirror{\Sigma}(\mu,\Sigma;z)=\frac{1}{2}\bigl(f(\mu+\Sigma z)+f(\mu-\Sigma z)\bigr)\score{\Sigma}\left(\mu+\Sigma z\right).\]
From the Lipschitzness of \(f\), we get that
\[\left(f(\mu+\Sigma z)-f(\mu-\Sigma z)\right)^2\le4\Lip^2\left\|\Sigma z\right\|^2,\]
and consequently
\[\E_{z\sim\search}\left\|\gmirror{\mu}(\mu,\Sigma;z)\right\|^2\le\Lip^2\E_{z\sim\search}\left[\left\|\Sigma z\right\|^2\left\|\score{\mu}(\mu+\Sigma z)\right\|^2\right],\]
which is exactly the same bound as that on \(\E_{z\sim\search}\left\|\gdiff{\mu}(\mu,\Sigma;z)\right\|^2\). The corresponding values of \(a_\mu\), \(a_\Sigma\) and \(a_*\) are consequently valid for this estimator.\\
In addition, 
\[\begin{aligned}\E_{z\sim\search}\left\|\gmirror{\Sigma}(\mu,\Sigma;z)\right\|^2_F&=\frac{1}{4}\E_{z\sim\search}\left[\left(f(\mu+\Sigma z)+f(\mu-\Sigma z)\right)^2\left\|\score{\Sigma}\left(\mu+\Sigma z\right)\right\|^2_F\right]\\
&\le\frac{1}{2}\E_{z\sim\search}\left[\left(f(\mu+\Sigma z)^2+f(\mu-\Sigma z)^2\right)\left\|\score{\Sigma}\left(\mu+\Sigma z\right)\right\|^2_F\right]\\
&\le\E_{z\sim\search}\left[f(\mu+\Sigma z)^2\left\|\score{\Sigma}\left(\mu+\Sigma z\right)\right\|^2_F\right]=\E_{z\sim\search}\left\|\gnaive{\Sigma}(\mu,\Sigma;z)\right\|^2_F,\end{aligned}\]
where the last inequality holds since \(z\mapsto \left\|\score{\Sigma}\left(\mu+\Sigma z\right)\right\|^2_F\) is even and \(\search\) is symmetric. As a consequence, the constant \(b_\mu\), \(b_\Sigma\) and \(b_*\) given for \(\gnaive{\Sigma}\) are valid for \(\gmirror{\Sigma}\).

\paragraph{Mirror finite differences estimate \(\gmirrorfd{\mu,\Sigma}\)} Given \(z\sim\search\), we have that
\[\gmirrorfd{\mu,\Sigma}(\mu,\Sigma;z)=\frac{1}{2}\left(\gdiff{\mu,\Sigma}(\mu,\Sigma;z)+\gdiff{\mu,\Sigma}(\mu,\Sigma;-z)\right).\]
As discussed above, \(z\mapsto\score{\mu}(\mu+\Sigma z)\) is an odd function and \(z\mapsto\score{\Sigma}(\mu+\Sigma z)\) is even. Therefore, we get that
\[\gmirrorfd{\mu}(\mu,\Sigma;z)=\frac{1}{2}\bigl(f(\mu+\Sigma z)-f(\mu-\Sigma z)\bigr)\score{\mu}\left(\mu+\Sigma z\right)=\gmirror{\mu}\left(\mu,\Sigma;z\right),\]
leading to the same upper bound. Furthermore,
\[\gmirrorfd{\Sigma}(\mu,\Sigma;z)=\frac{1}{2}\bigl(f(\mu+\Sigma z)-2f(\mu)+f(\mu-\Sigma z)\bigr)\score{\Sigma}\left(\mu+\Sigma z\right),\]
and following elementary computations, we get that
\[\begin{aligned}\E_{z\sim\search}\left\|\gmirrorfd{\Sigma}(\mu,\Sigma;z)\right\|^2_F&=\frac{1}{4}\E_{z\sim\search}\left[\left(f(\mu+\Sigma z)-2f(\mu)+f(\mu-\Sigma z)\right)^2\left\|\score{\Sigma}\left(\mu+\Sigma z\right)\right\|^2_F\right]\\
&\le\frac{1}{2}\E_{z\sim\search}\left[\left(\left(f(\mu+\Sigma z)-f(\mu)\right)^2+\left(f(\mu-\Sigma z)-f(\mu)\right)^2\right)\left\|\score{\Sigma}\left(\mu+\Sigma z\right)\right\|^2_F\right]\\
&\le\E_{z\sim\search}\left[\left(f(\mu+\Sigma z)-f(\mu)\right)^2\left\|\score{\Sigma}\left(\mu+\Sigma z\right)\right\|^2_F\right]=\E_{z\sim\search}\left\|\gdiff{\Sigma}(\mu,\Sigma;z)\right\|^2_F.\end{aligned}\]
Hence, the value of \(b_\mu\), \(b_\Sigma\) and \(b_*\) derived for \(\gdiff{\Sigma}\) are valid for \(\gmirrorfd{\Sigma}\).\end{proof}

The first claim of Theorem \ref{thm:bounds_Lip_light} can be deduced by applying Theorem \ref{thm:bounds_Lip} and getting an estimate of the order of \(\left(\mathbf{C}_i\right)_{i=1}^5\). We provide below such a table, based on the computations of Appendix \ref{app:proof_constants_expl}.

\begin{table}[H]
    \caption{Value of \(\left(\mathbf{C}_i\right)_{i=1}^5\) for selected standardized search distributions \(\search\). The second column corresponds to a lower bound for the considered class of distributions.}\label{tab:detail_Lip}
    \centering
    \begin{tabular}{|c|c|c|c|}
        \hline
         & \textbf{Lower bound} & \textbf{Gaussian} & \textbf{Laplace} \\
        \hline
        \(\mathbf{C}_1=\mi(\base)\) & \(d\) & \(d\) & \(d+1\) \\
        \(\mathbf{C}_2=\frac{\mii(\base)}{d+2}\) & \(\frac{d^2}{d+2}\) & \(d\) & \(\frac{d(d+1)}{d+2}\) \\
        \(\mathbf{C}_3=\mii(\base)-d\) & \(d(d-1)\) & \(d(d+1)\) & \(d^2\)\\
        \(\mathbf{C}_4=\frac{\mv(\base)+\miii(\base)}{d+2}\) & \(d(d+1)\) & \( d(d+3)\) & \(d(d+2)\)\\
        \(\mathbf{C}_5=\frac{\mv(\base)+2\miii(\base)}{d+2}\) & \(d^2\) & \(d(d+2)\) & \(d(d+1)\)\\
        \hline
    \end{tabular}
\end{table}
The second claim of Theorem \ref{thm:bounded_Lip} follows from the fact that for \(\geng\in\left\{\gdiff{},\gmirrorfd{}\right\}\), as showed in the proof of Theorem \ref{thm:bounds_Lip},
\[\begin{gathered}
    \E_{z\sim\search}\left\|\geng_{\mu}(\mu,\Sigma;z)\right\|^2\le\frac{\mii(\base)}{d(d+2)}\Lip^2\|\Sigma\|^2_F\left\|\Sigma^{-1}\right\|^2_F+2\frac{\mii(\base)}{d+2}\Lip^2,\\
    \E_{z\sim\search}\left\|\geng_{\Sigma}(\mu,\Sigma;z)\right\|^2_F\le\frac{\mv(\base)+\miii(\base)}{d(d+2)}\Lip^2\|\Sigma\|^2_F\left\|\Sigma^{-1}\right\|^2_F+2\frac{\mv(\base)+2\miii(\base)}{d+2}\Lip^2.    
\end{gathered}\]
Denoting \(\kappa(\Sigma)=\frac{\sigma_{\max}(\Sigma)}{\sigma_{\min}(\Sigma)}\), it holds that \[\|\Sigma\|^2_F\left\|\Sigma^{-1}\right\|^2_F\le d^2\kappa(\Sigma)^2.\]
By applying this inequality and noticing that \(\miii(\base)\le0\) (see Table \ref{tab:constant_val_0}), we get the desired conclusion:
\[\begin{gathered}
    \E_{z\sim\search}\left\|\geng_{\mu}(\mu,\Sigma;z)\right\|^2\le\left(d\kappa(\Sigma)^2+2\right)\frac{\mii(\base)}{d+2}\Lip^2,\\
    \E_{z\sim\search}\left\|\geng_{\Sigma}(\mu,\Sigma;z)\right\|^2_F\le(d\kappa(\Sigma)^2+2)\frac{\mv(\base)+\miii(\base)}{d+2}\Lip^2.    
\end{gathered}\]

\subsection{Proof of Theorem \ref{thm:bounds_Smo_light} (without the leave-one-out estimate)}\label{sec:proof_bounds_Smo}

We first prove the following theorem which makes \(\left(\hat{\mathbf{C}}_i\right)_{i=1}^6\) explicit, depending on the score moments \(\left(m_i(\base)\right)_{i=1}^6\) defined in Appendix \ref{app:proof_constants_expl}.

\begin{theorem}\label{thm:bounds_Smo}
Let \(f:\R^d\to\R\) be a twice continuously differentiable function and the search distribution \(\search\) be defined by \eqref{eq:loc-sca}. If \(f\) is \(\Smo\)-smooth, then for any \(\left(\mu,\Sigma\right)\in\R^d\times\mathcal{S}^d_{++}\),
\begin{equation}\begin{aligned}
    \E_{z\sim\search}\left\|\geng_{\mu}(\mu,\Sigma;z)\right\|^2&\le a_{\mu,4}\left\|\mu- x^*\right\|^4\|\Sigma^{-1}\|^2_F+a_{\Sigma,4}\left(\|\Sigma\|^4_F+2\left\|\Sigma^2\right\|^2_F\right)\|\Sigma^{-1}\|^2_F\\&~~~~~~~~~+a_{\mu,\Sigma}\left\|\mu- x^*\right\|^2\nu_\mu(\Sigma)^2\|\Sigma^{-1}\|^2_F+a_{\mu,2}\left\|\mu- x^*\right\|^2\\
    &~~~~~~~~~+a_{\Sigma,2}\|\Sigma\|^2_F+a_*,\end{aligned}
\end{equation}
where \( x^*\in\arg\min_{x\in\R^d}f(x)\), \(\nu_\mu(\Sigma)=\|\Sigma\|_F\) if \(\geng=\gnaive{}\) and \(\nu_\mu(\Sigma)=\sigma_{\max}(\Sigma)\) otherwise,
and with the following constants.
\begin{table}[H]
    \caption{Value of the constants for the mean parameters in the smooth case}
    \centering
    \resizebox{\textwidth}{!}{
    \renewcommand{\arraystretch}{1.5}
    \begin{tabular}{|c|c|c|c|c|c|c|}
        \hline
        \textbf{Estimate \(\geng\)} & \(a_{\mu,4}\) & \(a_{\Sigma,4}\) & \(a_{\mu,\Sigma}\) & \(a_{\mu,2}\) & \(a_{\Sigma,2}\) & \(a_*\) \\
        \hline
        \(\gnaive{}\) & \(2\frac{\mi(\base)}{d}\Smo^2\) & \(2\frac{\mv(\base)}{d(d+2)(d+4)}\Smo^2\) & \(4\frac{\mii(\base)}{d(d+2)}\Smo^2\)& \(8\frac{\mii(\base)}{d+2}\Smo^2\) & \(8\frac{\mv(\base)}{d(d+4)}\Smo^2\)& \(2\frac{\mi(\base)}{d}f( x^*)^2\|\Sigma^{-1}\|^2_F\) \\
        \(\gdiff{}\) & \(0\) & \(\frac{1}{2}\frac{\mv(\base)}{d(d+2)(d+4)}\Smo^2\) & \(2\frac{\mii(\base)}{d(d+2)}\Smo^2\) & \(4\frac{\mii(\base)}{d(d+2)}\Smo^2\) & \(2\frac{\mv(\base)}{d(d+4)}\Smo^2\) & \(0\) \\
        \(\gmirror{}\) & \(0\) & \(\frac{1}{2}\frac{\mv(\base)}{d(d+2)(d+4)}\Smo^2\) & \(2\frac{\mii(\base)}{d(d+2)}\Smo^2\) & \(4\frac{\mii(\base)}{d(d+2)}\Smo^2\) & \(2\frac{\mv(\base)}{d(d+4)}\Smo^2\) & \(0\) \\
        \(\gmirrorfd{}\) & \(0\) & \(\frac{1}{2}\frac{\mv(\base)}{d(d+2)(d+4)}\Smo^2\) & \(2\frac{\mii(\base)}{d(d+2)}\Smo^2\) & \(4\frac{\mii(\base)}{d(d+2)}\Smo^2\) & \(2\frac{\mv(\base)}{d(d+4)}\Smo^2\) & \(0\) \\
        \hline
    \end{tabular}
    }
\end{table}
In addition,
\begin{equation}\begin{aligned}
    \E_{z\sim\search}\left\|\geng_{\Sigma}(\mu,\Sigma;z)\right\|_F^2&\le b_{\mu,4}\left\|\mu- x^*\right\|^4\|\Sigma^{-1}\|^2_F+b_{\Sigma,4}\left(\|\Sigma\|^4_F+2\left\|\Sigma^2\right\|^2_F\right)\|\Sigma^{-1}\|^2_F\\&~~~~~~~~~+b_{\mu,\Sigma}\left\|\mu- x^*\right\|^2\nu_\Sigma(\Sigma)^2\|\Sigma^{-1}\|^2_F+b_{\mu,2}\left\|\mu- x^*\right\|^2\\
    &~~~~~~~~~+b_{\Sigma,2}\|\Sigma\|^2_F+b_*,\end{aligned}
\end{equation}
where \(\nu_\Sigma(\Sigma)=\|\Sigma\|_F\) if \(\geng\in\left\{\gnaive{},\gmirror{}\right\}\) and \(\nu_\Sigma(\Sigma)=\sigma_{\max}(\Sigma)\) else, and with the following constants.
\begin{table}[H]
    \caption{Value of the constants for the covariance parameters in the smooth case}
    \centering
    \resizebox{\textwidth}{!}{
    \renewcommand{\arraystretch}{1.5}
    \begin{tabular}{|c|c|c|c|c|c|c|}
        \hline
        \textbf{Estimate \(\geng\)} & \(b_{\mu,4}\) & \(b_{\Sigma,4}\) & \(b_{\mu,\Sigma}\) & \(b_{\mu,2}\) & \(b_{\Sigma,2}\) & \(b_*\) \\
        \hline
        \(\gnaive{}\) & \(2\left(\frac{\mii(\base)}{d}-1\right)\Smo^2\)& \(2\frac{\mvi(\base)+\mvii(\base)}{d(d+2)(d+4)}\Smo^2\) & \(4\frac{\mv(\base)+\miii(\base)}{d(d+2)}\Smo^2\) & \(8\frac{\mv(\base)+2\miii(\base)}{d+2}\Smo^2\)& \(8\frac{2\mvi(\base)+\mvii(\base)}{d(d+4)}\Smo^2\) & \(2\left(\frac{\mii(\base)}{d}-1\right)f( x^*)^2\|\Sigma^{-1}\|^2_F\) \\
        \(\gdiff{}\) & \(0\) & \(\frac{1}{2}\frac{\mvi(\base)+\mvii(\base)}{d(d+2)(d+4)}\Smo^2\) & \(2\frac{\mv(\base)+\miii(\base)}{d(d+2)}\Smo^2\) & \(4\frac{\mv(\base)+2\miii(\base)}{d(d+2)}\Smo^2\) & \(2\frac{2\mvi(\base)+\mvii(\base)}{d(d+4)}\Smo^2\) & \(0\) \\
        \(\gmirror{}\) & \(2\left(\frac{\mii(\base)}{d}-1\right)\Smo^2\)& \(2\frac{\mvi(\base)+\mvii(\base)}{d(d+2)(d+4)}\Smo^2\) & \(4\frac{\mv(\base)+\miii(\base)}{d(d+2)}\Smo^2\) & \(8\frac{\mv(\base)+2\miii(\base)}{d+2}\Smo^2\)& \(8\frac{2\mvi(\base)+\mvii(\base)}{d(d+4)}\Smo^2\) & \(2\left(\frac{\mii(\base)}{d}-1\right)f( x^*)^2\|\Sigma^{-1}\|^2_F\) \\
        \(\gmirrorfd{}\) & \(0\) & \(\frac{1}{4}\frac{\mvi(\base)+\mvii(\base)}{d(d+2)(d+4)}\Smo^2\) & \(0\) & \(0\) & \(\frac{2\mvi(\base)+\mvii(\base)}{d(d+4)}\Smo^2\) & \(0\) \\
        \hline
    \end{tabular}
    }
\end{table}
The above bounds depend on density-dependent constants \(m_i(\base)\) that are defined in Appendix \ref{app:proof_constants_expl}.
\end{theorem}

\begin{proof} 
As in the proof of Theorem \ref{thm:bounds_Lip_light}, the second moment bounds given in Theorem \ref{thm:bounds_Smo} rely on the computation of the moments of the score function given in Proposition \ref{prop:score_values}. 

\paragraph{Naive estimator \(\gnaive{\mu,\Sigma}\)} Recall the definition of \(\gnaive{\mu,\Sigma}\) for a given sample \(z\sim\search\):
\begin{equation*}
    \gnaive{\mu,\Sigma}(\mu,\Sigma;z)=f(\mu+\Sigma z)\score{\mu,\Sigma}(\mu+\Sigma z),
\end{equation*}
Since \(f\) is \(\Smo\)-smooth, it holds that for any \(\mu\in\R^d\), \( x^*\in\arg\min_{x\in\R^d}f(x)\) and \(\Sigma\in S^d_{++}\),
\[\forall z\in\R^d,\quad \bigl|f(\mu+\Sigma z)- f( x^*)-\langle\mu+\Sigma z- x^*,\underbrace{\nabla f( x^*)}_{=0}\rangle\bigr|\le\frac{\Smo}{2}\left\|\mu+\Sigma z- x^*\right\|^2.\]
By applying Young's inequality and Cauchy-Schwarz inequality, it follows that
\[\begin{aligned}\forall z\in\R^d,\quad f(\mu+\Sigma z)^2&\leq2f( x^*)^2+\frac{\Smo^2}{2}\left\|\mu+\Sigma z- x^*\right\|^4 \\&\le 2f( x^*)^2+\frac{\Smo^2}{2}\left(2\left\|\mu- x^*\right\|^2+2\left\|\Sigma z\right\|^2\right)^2 \\&\le 2f( x^*)^2+2\Smo^2\left\|\mu- x^*\right\|^4+4\Smo^2\|\mu- x^*\|^2\|\Sigma z\|^2+2\Smo^2 \left\|\Sigma z\right\|^4.\end{aligned}\]
It holds therefore that:
\[\begin{aligned}\E_{z\sim\search}\left\|\gnaive{\mu}(z)\right\|^2&\leq2\Smo^2 \left\|\mu- x^*\right\|^4\E_{z\sim\search}\left[\left\|\score{\mu}(\mu+\Sigma z)\right\|^2\right]+2\Smo^2\E_{z\sim\search}\left[\left\|\Sigma z\right\|^4\left\|\score{\mu}(\mu+\Sigma z)\right\|^2\right]\\&\quad+~4\Smo^2\left\|\mu- x^*\right\|^2\E_{z\sim\search}\left[\left\|\Sigma z\right\|^2\left\|\score{\mu}(\mu+\Sigma z)\right\|^2\right]+2f( x^*)^2\E_{z\sim\search}\left[\left\|\score{\mu}(\mu+\Sigma z)\right\|^2\right],\end{aligned}\]
and similarly for \(\gnaive{\Sigma}\). Proposition \ref{prop:score_values} states that
\[\E_{z\sim\search}\left[\|\score{\mu}(\mu+\Sigma z)\|^2\right]=\frac{\mi(\base)}{d}\left\|\Sigma^{-1}\right\|_F^2,\quad\mi(\base)=\frac{\int_0^\infty r^{d-1}\frac{\base'(r)^2}{\base(r)}dr}{\int_0^\infty r^{d-1}\base(r)dr},\]
\begin{equation*}
    \E_{z\sim\search}\left[\|\Sigma z\|^2\|\score{\mu}(\mu+\Sigma z)\|^2\right]=\frac{\mii(\base)}{d(d+2)}\left(2d+\left\|\Sigma\right\|_F^2\left\|\Sigma^{-1}\right\|_F^2\right),\quad \mii(\base)=\frac{\int_0^\infty r^{d+1}\frac{\base'(r)^2}{\base(r)}dr}{\int_0^\infty r^{d-1}\base(r)dr},
\end{equation*}
and
\begin{equation*}\begin{aligned}\E_{z\sim\search}\left[\|\Sigma z\|^4\|\score{\mu}(\mu+\Sigma z)\|^2\right]=\frac{\mv(\base)}{d(d+2)(d+4)}\left(\|\Sigma\|^4_F\left\|\Sigma^{-1}\right\|^2_F+4(d+2)\|\Sigma\|^2_F+2\left\|\Sigma^2\right\|^2_F\left\|\Sigma^{-1}\right\|^2_F\right),\end{aligned}\end{equation*}
where \(\mv(\base)=\frac{\int_0^\infty r^{d+3}\frac{\base'(r)^2}{\base(r)}dr}{\int_0^\infty r^{d-1}\base(r)dr}\).
As a consequence, we can write that
\[\small\begin{aligned}\E_{z\sim\search}\left\|\gnaive{\mu}(\mu,\Sigma;z)\right\|^2&\leq2\Smo^2\frac{\mi(\base)}{d}\left\|\Sigma^{-1}\right\|_F^2 \left\|\mu- x^*\right\|^4+2\frac{\mv(\base)}{d(d+2)(d+4)}\Smo^2\left\|\Sigma^{-1}\right\|_F^2\left(\left\|\Sigma\right\|_F^4+2\left\|\Sigma^2\right\|_F^2\right)\\&\quad+~4\frac{\mii(\base)}{d(d+2)}\Smo^2\left\|\Sigma^{-1}\right\|^2_F\|\Sigma\|^2_F\left\|\mu- x^*\right\|^2+8\frac{\mii(\base)}{d+2}\Smo^2\|\mu- x^*\|^2\\&\quad+~8\frac{\mv(\base)}{d(d+4)}\Smo^2\|\Sigma\|^2_F+2\frac{\mi(\base)}{d}\left\|\Sigma^{-1}\right\|_F^2f( x^*)^2.\end{aligned}\]
Following the same strategy, Proposition \ref{prop:score_values} ensures that
\[\E_{z\sim\search}\left[\|\score{\Sigma}(\mu+\Sigma z)\|_F^2\right]=\left(\frac{\mii(\base)}{d}-1\right)\left\|\Sigma^{-1}\right\|_F^2,\]
\begin{equation*}\begin{aligned}
        \E_{z\sim\search}\left[\|\Sigma z\|^2\|\score{\Sigma}(\mu+\Sigma z)\|_F^2\right]=&~\frac{1}{d(d+2)}\left(\mv(\base)+\miii(\base)\right)\left\|\Sigma\right\|_F^2\left\|\Sigma^{-1}\right\|_F^2\\&+\frac{2}{d+2}(\mv(\base)+2\miii(\base)),
    \end{aligned}\end{equation*}
    where \(\miii(\base)=\frac{\int_0^\infty r^{d+2}\base'(r)dr}{\int_0^\infty r^{d-1}\base(r)dr}\), and
\begin{equation*}\begin{aligned}
\E_{z\sim\search}\left[
\|\Sigma z\|^4
\|\score{\Sigma}(\mu+\Sigma z)\|_F^2
\right]
&=
\frac{\mvi(\base)+\mvii(\base)}{d(d+2)(d+4)}
\left(\left\|\Sigma\right\|_F^4\left\|\Sigma^{-1}\right\|_F^2+2\left\|\Sigma^2\right\|^2_F\left\|\Sigma^{-1}\right\|_F^2\right)\\
&\quad+\frac{4}{d(d+4)}\left(2\mvi(\base)+\mvii(\base)\right)\left\|\Sigma\right\|^2_F,
\end{aligned}\end{equation*}
where \(\mvi(\base)=\frac{\int_0^\infty r^{d+4}\base'(r)dr}{\int_0^\infty r^{d-1}\base(r)dr}\) and \(\mvii(\base)=\frac{\int_0^\infty r^{d+5}\frac{\base'(r)^2}{\base(r)}dr}
{\int_0^\infty r^{d-1}\base(r)dr}\). By applying these equalities, we get that
\[\small
\begin{aligned}
    \E_{z\sim\search}\left\|\gnaive{\Sigma}(\mu,\Sigma;z)\right\|^2&\leq2\left(\frac{\mii(\base)}{d}-1\right)\Smo^2\left\|\mu- x^*\right\|^4\|\Sigma^{-1}\|^2_F+2\frac{\mvi(\base)+\mvii(\base)}{d(d+2)(d+4)}\Smo^2\left(\left\|\Sigma\right\|_F^4+2\left\|\Sigma^2\right\|^2_F\right) \|\Sigma^{-1}\|^2_F\\&\quad+~4\frac{\mv(\base)+\miii(\base)}{d(d+2)}\Smo^2\|\Sigma\|^2_F\|\Sigma^{-1}\|^2_F\left\|\mu- x^*\right\|^2+8\frac{\mv(\base)+2\miii(\base)}{d+2}\Smo^2\left\|\mu- x^*\right\|^2
    \\&\quad+~8\frac{2\mvi(\base)+\mvii(\base)}{d(d+4)}\Smo^2\|\Sigma\|^2_F+2\left(\frac{\mii(\base)}{d}-1\right)f( x^*)^2\|\Sigma^{-1}\|^2_F.
\end{aligned}
\]

\paragraph{Finite difference estimate \(\gdiff{\mu,\Sigma}\)} For a given sample \(z\sim\search\), this estimate is defined as
\[\gdiff{\mu,\Sigma}(\mu,\Sigma;z)=\left(f(\mu+\Sigma z)-f(\mu)\right)\score{\mu,\Sigma}(\mu+\Sigma z).\]
Since \(f\) is supposed to be \(\Smo\)-smooth, we directly have that

\[\begin{aligned}\bigl|f(\mu+\Sigma z)&- f(\mu)-\langle \Sigma z,\nabla f(\mu)\rangle\bigr|\le\frac{\Smo}{2}\|\Sigma z\|^2.
\end{aligned}\]
Hence,
\[\left(f(\mu+\Sigma z)-f(\mu)\right)^2\le2\langle\Sigma z,\nabla f(\mu)\rangle^2+\frac{\Smo^2}{2}\|\Sigma z\|^4.\]
One can observe that \(\langle\Sigma z,\nabla f(\mu)\rangle^2=z^T\Gamma z\) where \(\Gamma=\Sigma\nabla f(\mu)\nabla f(\mu)^T\Sigma\).
and as a consequence
\[\begin{gathered}\E_{z\sim\search}\left\|\gdiff{\mu}(\mu,\Sigma;z)\right\|^2\le\frac{\Smo^2}{2}\E_{z\sim\search}\left[\left\|\Sigma z\right\|^4\left\|\score{\mu}(\mu+\Sigma z)\right\|^2\right]+2\E_{z\sim\search}\left[z^T\Gamma z\,\left\|\score{\mu}(\mu+\Sigma z)\right\|^2\right],\\\E_{z\sim\search}\left\|\gdiff{\Sigma}(\mu,\Sigma;z)\right\|^2_F\le\frac{\Smo^2}{2}\E_{z\sim\search}\left[\left\|\Sigma z\right\|^4\left\|\score{\Sigma}(\mu+\Sigma z)\right\|^2_F\right]+2\E_{z\sim\search}\left[z^T\Gamma z\,\left\|\score{\Sigma}(\mu+\Sigma z)\right\|^2_F\right].\end{gathered}\]
We can then apply Proposition \ref{prop:score_values} in order to conclude. In particular, since for \(\Gamma\) defined above, we have that
\[\Tr(\Gamma)=\Tr(\Sigma\nabla f(\mu)\nabla f(\mu)^T\Sigma)\le \sigma_{\max}(\Sigma)^2\|\nabla f(\mu)\|^2\le\Smo^2\sigma_{\max}(\Sigma)^2\|\mu-x^*\|^2,\]
and \(\Tr(\Gamma\Sigma^{-2})=\|\nabla f(\mu)\|^2\le\Smo^2\|\mu-x^*\|^2\). Applying Proposition \ref{prop:score_values}, we get that

\[\begin{aligned}\E_{z\sim\search}\left\|\gdiff{\mu}(\mu,\Sigma;z)\right\|^2&\leq\frac{1}{2}\frac{\mv(\base)}{d(d+2)(d+4)}\Smo^2\left(\left\|\Sigma\right\|_F^4+2\left\|\Sigma^2\right\|^2_F\right)\left\|\Sigma^{-1}\right\|^2_F+2\frac{\mv(\base)}{d(d+4)}\Smo^2\|\Sigma\|^2_F\\
\quad &+2\frac{\mii(\base)}{d(d+2)}\Smo^2\sigma_{\max}(\Sigma)^2\|\mu- x^*\|^2\left\|\Sigma^{-1}\right\|^2_F+4\frac{\mii(\base)}{d(d+2)}\Smo^2\left\|\mu- x^*\right\|^2,\end{aligned}\]
and
\[\small\begin{aligned}\E_{z\sim\search}\left\|\gdiff{\Sigma}(\mu,\Sigma;z)\right\|^2_F&\leq\frac{1}{2}\frac{\mvi(\base)+\mvii(\base)}{d(d+2)(d+4)}\Smo^2\left(\left\|\Sigma\right\|_F^4+2\left\|\Sigma^2\right\|^2_F\right)\left\|\Sigma^{-1}\right\|^2_F+2\frac{2\mvi(\base)+\mvii(\base)}{d(d+4)}\Smo^2\|\Sigma\|^2_F\\
\quad &+2\frac{\mv(\base)+\miii(\base)}{d(d+2)}\Smo^2\sigma_{\max}(\Sigma)^2\|\mu- x^*\|^2\left\|\Sigma^{-1}\right\|^2_F+4\frac{\mv(\base)+2\miii(\base)}{d(d+2)}\Smo^2\left\|\mu- x^*\right\|^2.\end{aligned}\]

\paragraph{Mirror estimate \(\gmirror{\mu,\Sigma}\)} As shown in Appendix \ref{sec:proof_bounds_Lip},  we can write that
\[\gmirror{\mu}(\mu,\Sigma;z)=\frac{1}{2}\bigl(f(\mu+\Sigma z)-f(\mu-\Sigma z)\bigr)\score{\mu}\left(\mu+\Sigma z\right),\]
and 
\[\gmirror{\Sigma}(\mu,\Sigma;z)=\frac{1}{2}\bigl(f(\mu+\Sigma z)+f(\mu-\Sigma z)\bigr)\score{\Sigma}\left(\mu+\Sigma z\right).\]
From the smoothness of \(f\), we get that
\[\begin{aligned}\bigl|f(\mu+\Sigma z)-f(\mu-\Sigma z)&- 2\langle\Sigma z,\nabla f(\mu)\rangle\bigr|\le\Smo\|\Sigma z\|^2,\end{aligned}\]
and it follows that
\[\left(f(\mu+\Sigma z)-f(\mu-\Sigma z)\right)^2\le8\langle\Sigma z,\nabla f(\mu)\rangle^2+2\Smo^2\|\Sigma z\|^4,\]
and consequently, denoting \(\Gamma=\Sigma\nabla f(\mu)\nabla f(\mu)^T\Sigma\),
\[\E_{z\sim\search}\left\|\gmirror{\mu}(\mu,\Sigma;z)\right\|^2\le\frac{\Smo^2}{2}\E_{z\sim\search}\left[\left\|\Sigma z\right\|^4\left\|\score{\mu}(\mu+\Sigma z)\right\|^2\right]+2\E_{z\sim\search}\left[z^T\Gamma z\,\left\|\score{\mu}(\mu+\Sigma z)\right\|^2\right],\]
which is exactly the same bound as that on \(\E_{z\sim\search}\left\|\gdiff{\mu}(\mu,\Sigma;z)\right\|^2\). 
In addition, 
\[\begin{aligned}\E_{z\sim\search}\left\|\gmirror{\Sigma}(\mu,\Sigma;z)\right\|^2_F&=\frac{1}{4}\E_{z\sim\search}\left[\left(f(\mu+\Sigma z)+f(\mu-\Sigma z)\right)^2\left\|\score{\Sigma}\left(\mu+\Sigma z\right)\right\|^2_F\right]\\
&\le\frac{1}{2}\E_{z\sim\search}\left[\left(f(\mu+\Sigma z)^2+f(\mu-\Sigma z)^2\right)\left\|\score{\Sigma}\left(\mu+\Sigma z\right)\right\|^2_F\right]\\
&\le\E_{z\sim\search}\left[f(\mu+\Sigma z)^2\left\|\score{\Sigma}\left(\mu+\Sigma z\right)\right\|^2_F\right]=\E_{z\sim\search}\left\|\gnaive{\Sigma}(\mu,\Sigma;z)\right\|^2_F,\end{aligned}\]
where the last inequality holds since \(z\mapsto \left\|\score{\Sigma}\left(\mu+\Sigma z\right)\right\|^2_F\) is even and \(\search\) is symmetric. As a consequence, the bound given for \(\gnaive{\Sigma}\) is valid for \(\gmirror{\Sigma}\).

\paragraph{Mirror finite differences estimate \(\gmirrorfd{\mu,\Sigma}\)} Given \(z\sim\search\), we have that
\[\gmirrorfd{\mu,\Sigma}(\mu,\Sigma;z)=\frac{1}{2}\left(\gdiff{\mu,\Sigma}(\mu,\Sigma;z)+\gdiff{\mu,\Sigma}(\mu,\Sigma;-z)\right).\]
As discussed above, \(z\mapsto\score{\mu}(\mu+\Sigma z)\) is an odd function and \(z\mapsto\score{\Sigma}(\mu+\Sigma z)\) is even. Therefore, we get that
\[\gmirrorfd{\mu}(\mu,\Sigma;z)=\frac{1}{2}\bigl(f(\mu+\Sigma z)-f(\mu-\Sigma z)\bigr)\score{\mu}\left(\mu+\Sigma z\right)=\gmirror{\mu}\left(\mu,\Sigma;z\right),\]
leading to the same upper bound. Furthermore,
\[\gmirrorfd{\Sigma}(\mu,\Sigma;z)=\frac{1}{2}\bigl(f(\mu+\Sigma z)-2f(\mu)+f(\mu-\Sigma z)\bigr)\score{\Sigma}\left(\mu+\Sigma z\right).\]
Supposing that \(f\) is twice continuously differentiable, a Taylor expansion gives us that for any \(h\in\R^d\),
\[f(\mu+h)=f(\mu)+\langle\nabla f(\mu),h\rangle+\int_0^1(1-t)\langle h,\nabla^2f(\mu+th)h\rangle\,dt.\]
Since \(f\) is assumed to be \(\Smo\)-smooth, we have that \[-\frac{\Smo}{2}\|h\|^2\le\int_0^1(1-t)\langle h,\nabla^2f(\mu+th)h\rangle\,dt\le \frac{\Smo}{2}\|h\|^2,\]
using that \(\int_0^1(1-t)\|h\|^2dt=\frac{1}{2}\|h\|^2\).
By applying the above equations for \(h=\Sigma z\) and \(h=-\Sigma z\) and summing both inequalities, we obtain that
\[\bigl|f(\mu+\Sigma z)-2f(\mu)+f(\mu-\Sigma z)\bigr|\le\Smo\|\Sigma z\|^2.\]
It follows that
\[\begin{aligned}\E_{z\sim\search}\left\|\gmirrorfd{\Sigma}(\mu,\Sigma;z)\right\|^2_F&=\frac{1}{4}\E_{z\sim\search}\left[\left(f(\mu+\Sigma z)-2f(\mu)+f(\mu-\Sigma z)\right)^2\left\|\score{\Sigma}\left(\mu+\Sigma z\right)\right\|^2_F\right]\\
&\le\frac{\Smo^2}{4}\E_{z\sim\search}\left[\left\|\Sigma z\right\|^4\left\|\score{\Sigma}\left(\mu+\Sigma z\right)\right\|^2_F\right].\end{aligned}\]
It is then straightforward to apply Proposition \ref{prop:score_values} to get that
\[\E_{z\sim\search}\left\|\gmirrorfd{\Sigma}(\mu,\Sigma;z)\right\|^2_F\le \frac{1}{4}\frac{\mvi(\base)+\mvii(\base)}{d(d+2)(d+4)}\Smo^2\left(\|\Sigma\|^4_F+2\left\|\Sigma^2\right\|^2_F\right)\|\Sigma^{-1}\|^2_F+\frac{2\mvi(\base)+\mvii(\base)}{d(d+4)}\Smo^2\|\Sigma\|^2_F.\]\end{proof}

To further develop the results of Theorem \ref{thm:bounds_Smo}, we give below a standard lemma that follows from elementary computations.

\begin{lemma}\label{lem:upper_bounds_Sigma}
    Let \(\Sigma\in\mathcal{S}^d_{++}\). Denoting \(\kappa(\Sigma)=\frac{\sigma_{\max}(\Sigma)}{\sigma_{\min}(\Sigma)}\), it holds that
    \begin{enumerate}
        \item \(\|\Sigma\|^2_F\|\Sigma^{-1}\|^2_F\le d^2\kappa(\Sigma)^2\),
        \item \(\left\|\Sigma^2\right\|^2_F\left\|\Sigma^{-1}\right\|^2_F\le d\kappa(\Sigma)^2\|\Sigma\|^2_F\),
        \item \(\sigma_{\max}(\Sigma)^2\left\|\Sigma^{-1}\right\|^2_F\le d\kappa(\Sigma)^2\).
    \end{enumerate}
\end{lemma}

We can then obtain the following corollary by applying the inequalities of Lemma \ref{lem:upper_bounds_Sigma} and the fact that for any \((\mu,\Sigma)\in\hat\Theta_{\Smo,\beta}\),
\[\left\|\Sigma^{-1}\right\|^2_F\le d\frac{\Smo}{\beta}.\]
Note that we also use the fact that \(\miii(\base)\) and \(\mvi(\base)\) are negative (see Appendix \ref{app:proof_constants_expl}).

\begin{corollary}\label{cor:bounds_Smo}
Let \(f:\R^d\to\R\) be a twice continuously differentiable function and the search distribution \(\search\) be defined by \eqref{eq:loc-sca}. If \(f\) is \(\Smo\)-smooth, then for any \(\left(\mu,\Sigma\right)\in\hat\Theta_{\Smo,\beta}\) and denoting \(\kappa(\Sigma)=\frac{\sigma_{\max}(\Sigma)}{\sigma_{\min}(\Sigma)}\),
\begin{equation}\begin{aligned}
    \E_{z\sim\search}\left\|\geng_{\mu}(\mu,\Sigma;z)\right\|^2&\le a_{\mu,4}\left\|\mu- x^*\right\|^4+a_{\mu,2}\left\|\mu- x^*\right\|^2+a_{\Sigma,2}\|\Sigma\|^2_F+a_*,\end{aligned}
\end{equation}
where \( x^*\in\arg\min_{x\in\R^d}f(x)\),
and with the following coefficients.
\begin{table}[H]
    \caption{Value of the constants for the mean parameters in the smooth case}
    \centering
    \resizebox{\textwidth}{!}{
    \renewcommand{\arraystretch}{1.5}
    \begin{tabular}{|c|c|c|c|c|}
        \hline
        \textbf{Estimate \(\geng\)} & \(a_{\mu,4}\) & \(a_{\mu,2}\) & \(a_{\Sigma,2}\) & \(a_*\) \\
        \hline
        \(\gnaive{}\) & \(2\mi(\base)\frac{\Smo^3}{\beta}\) & \(4\frac{\mii(\base)}{d+2}(d\kappa(\Sigma)^2+2)\Smo^2\) & \(2\frac{\mv(\base)}{d(d+4)}(d\kappa(\Sigma)^2+4)\Smo^2\)& \(2\mi(\base)\frac{\Smo}{\beta}f( x^*)^2\) \\
        \(\gdiff{}\) & \(0\) & \(2\frac{\mii(\base)}{d(d+2)}(d\kappa(\Sigma)^2+2)\Smo^2\) & \(\frac{1}{2}\frac{\mv(\base)}{d(d+4)}(d\kappa(\Sigma)^2+4)\Smo^2\) & \(0\) \\
        \(\gmirror{}\) & \(0\) & \(2\frac{\mii(\base)}{d(d+2)}(d\kappa(\Sigma)^2+2)\Smo^2\) & \(\frac{1}{2}\frac{\mv(\base)}{d(d+4)}(d\kappa(\Sigma)^2+4)\Smo^2\) & \(0\)\\
        \(\gmirrorfd{}\) & \(0\) & \(2\frac{\mii(\base)}{d(d+2)}(d\kappa(\Sigma)^2+2)\Smo^2\) & \(\frac{1}{2}\frac{\mv(\base)}{d(d+4)}(d\kappa(\Sigma)^2+4)\Smo^2\) & \(0\) \\
        \hline
    \end{tabular}
    }
\end{table}
In addition,
\begin{equation}\begin{aligned}
    \E_{z\sim\search}\left\|\geng_{\Sigma}(\mu,\Sigma;z)\right\|_F^2&\le b_{\mu,4}\left\|\mu- x^*\right\|^4+b_{\mu,2}\left\|\mu- x^*\right\|^2+b_{\Sigma,2}\|\Sigma\|^2_F+b_*,\end{aligned}
\end{equation}
with the following coefficients.
\begin{table}[H]
    \caption{Value of the constants for the covariance parameters in the smooth case}
    \centering
    \resizebox{\textwidth}{!}{
    \renewcommand{\arraystretch}{1.5}
    \begin{tabular}{|c|c|c|c|c|}
        \hline
        \textbf{Estimate \(\geng\)} & \(b_{\mu,4}\) & \(b_{\mu,2}\) & \(b_{\Sigma,2}\) & \(b_*\) \\
        \hline
        \(\gnaive{}\) & \(2\left(\mii(\base)-d\right)\frac{\Smo^3}{\beta}\)&\(4\frac{\mv(\base)+\miii(\base)}{d+2}(d\kappa(\Sigma)^2+2)\Smo^2\) & \(2\frac{\mvi(\base)+\mvii(\base)}{d(d+4)}(d\kappa(\Sigma)^2+4)\Smo^2\) &  \(2\left(\mii(\base)-d\right)\frac{\Smo}{\beta}f( x^*)^2\) \\
        \(\gdiff{}\) & \(0\) & \(2\frac{\mv(\base)+\miii(\base)}{d(d+2)}(d\kappa(\Sigma)^2+2)\Smo^2\)& \(\frac{1}{2}\frac{\mvi(\base)+\mvii(\base)}{d(d+4)}(d\kappa(\Sigma)^2+4)\Smo^2\)  & \(0\) \\
        \(\gmirror{}\) & \(2\left(\mii(\base)-d\right)\frac{\Smo^3}{\beta}\)&  \(4\frac{\mv(\base)+\miii(\base)}{d+2}(d\kappa(\Sigma)^2+2)\Smo^2\) &\(2\frac{\mvi(\base)+\mvii(\base)}{d(d+4)}(d\kappa(\Sigma)^2+4)\Smo^2\) & \(2\left(\mii(\base)-d\right)\frac{\Smo}{\beta}f( x^*)^2\) \\
        \(\gmirrorfd{}\) & \(0\) & \(0\) & \(\frac{1}{4}\frac{\mvi(\base)+\mvii(\base)}{d(d+4)}(d\kappa(\Sigma)^2+4)\Smo^2\) &  \(0\)  \\
        \hline
    \end{tabular}
    }
\end{table}
\end{corollary}

As in the Lipschitz case, one can apply the computations from Appendix \ref{app:proof_constants_expl} and Table \ref{tab:constant_val_0} to lower bound the density-dependent constants or compute them for specific densities.

\begin{table}[H]
    \caption{Value of \(\left(\hat{\mathbf{C}}_i\right)_{i=1}^8\) for selected standardized search distributions \(\search\). The second column corresponds to a lower bound for the considered class of distributions.}\label{tab:detail_Smo_csts}
    \centering
    \begin{tabular}{|c|c|c|c|}
        \hline
         & \textbf{Lower bound} & \textbf{Gaussian} & \textbf{Laplace} \\
        \hline
        \(\hat{\mathbf{C}}_1=\mi(\base)\) & \(d\) & \(d\) & \(d+1\) \\
        \(\hat{\mathbf{C}}_2=\frac{\mii(\base)}{d+2}\) & \(\frac{d^2}{d+2}\) & \(d\) & \(\frac{d(d+1)}{d+2}\) \\
        \(\hat{\mathbf{C}}_3=\frac{\mv(\base)}{d(d+4)}\) & \(\frac{(d+2)^2}{d+4}\) & \(d+2\) & \(\frac{(d+2)(d+3)}{d+4}\)\\
        \(\hat{\mathbf{C}}_4=\mii(\base)-d\) & \(d(d-1)\) & \(d(d+1)\) & \(d^2\)\\
        \(\hat{\mathbf{C}}_5=\frac{\mv(\base)+\miii(\base)}{d+2}\) & \(d(d+1)\) & \( d(d+3)\) & \(d(d+2)\)\\
        \(\hat{\mathbf{C}}_6=\frac{\mvi(\base)+\mvii(\base)}{d(d+4)}\) & \(d(d+3)\) & \((d+2)(d+5)\) & \(\frac{(d+2)(d+3)(d+4)}{d+1}\)\\
        \(\hat{\mathbf{C}}_7=-\frac{\mi(\base)\mvi(\base)}{d(d+4)}\) & \(d^2\) &\(d(d+2)\) & \((d+2)(d+3)\)\\
        \(\hat{\mathbf{C}}_8=-\frac{(\mii(\base)-d)\mvi(\base)}{d(d+4)}\) & \(d^2(d-1)\) &\(d(d+1)(d+2)\) & \(\frac{d^2(d+2)(d+3)}{d+1}\)\\
        \hline
    \end{tabular}
\end{table}

\subsection{Bounding the variance of \(\gqdiff{}{N}\)}\label{app:proof_qd}

Recall that we study the gradient estimate given in \eqref{eq:gloo} which can be expressed as
\[\gqdiff{\mu,\Sigma}{N}\left(\mu,\Sigma;\left(z_i\right)_{i=1}^N\right)=\frac{1}{N-1}\sum_{i=1}^N\left(f(\mu+\Sigma z_i)-\frac{1}{N}\sum_{j=1}^Nf(\mu+\Sigma z_j)\right)\score{\mu,\Sigma}(\mu+\Sigma z_i).\]
Before deriving variance bounds on this object, we start by rewriting it more conveniently. First, note that
\[\gqdiff{\mu,\Sigma}{N}\left(\mu,\Sigma;\left(z_i\right)_{i=1}^N\right)=\frac{1}{N(N-1)}\sum_{i=1}^N\sum_{j\ne i}\left(f(\mu+\Sigma z_i)-f(\mu+\Sigma z_j)\right)\score{\mu,\Sigma}(\mu+\Sigma z_i),\]
and by symmetrizing the role of \(i\) and \(j\),
\[\gqdiff{\mu,\Sigma}{N}\left(\mu,\Sigma;\left(z_i\right)_{i=1}^N\right)=\frac{1}{N(N-1)}\sum_{i=1}^N\sum_{j\ne i}\frac{1}{2}\left(f(\mu+\Sigma z_i)-f(\mu+\Sigma z_j)\right)\left(\score{\mu,\Sigma}(\mu+\Sigma z_i)-\score{\mu,\Sigma}(\mu+\Sigma z_j)\right)\]
Then, denoting for any couple \((i,j)\),
\[c_{i,j}=\frac{1}{2}\left(f(\mu+\Sigma z_i)-f(\mu+\Sigma z_j)\right)\left(\score{\mu,\Sigma}(\mu+\Sigma z_i)-\score{\mu,\Sigma}(\mu+\Sigma z_j)\right),\]
and using its symmetry to rewriting the indices, we get that
\[\gqdiff{\mu,\Sigma}{N}\left(\mu,\Sigma;\left(z_i\right)_{i=1}^N\right)=\frac{2}{N(N-1)}\sum_{i=1}^N\sum_{j=i+1}^N c_{i,j}.\]
The estimate \(\gqdiff{\mu,\Sigma}{N}\) is therefore a U-statistic with kernel \(h:(z_i,z_j)\mapsto c_{i,j}\) (see \cite{korolyuk2013theory} for further theory). 

For the rest of this section, we will use the following relaxed notation for the sake of clarity:
\[f_i=f(\mu+\Sigma z_i),\quad s_i=\score{\mu,\Sigma}(\mu+\Sigma z_i), \quad \nabla\data=\nabla_{\mu,\Sigma}\data(\mu,\Sigma),\]
and
\[\E_i[u(z_i)]=\E_{z_i\sim\search}[u(z_i)],\quad \E_{i,j}[v(z_i,z_j)]=\E_{z_i\sim\search,z_j\sim\search}[v(z_i,z_j)],\]
where we only consider independent samples, i.e. \(z_i\bot z_j\) for any \(i\ne j\). Finally, \(\sum_{i<j}\) is a simplified notation of \(\sum_{i=1}^N\sum_{j=i+1}^N\)

Note that importantly, for any \(i\ne j\),
\begin{equation}\label{eq:mean_cij}\E_{i,j}[c_{i,j}]=\frac{1}{2}\E_{i,j}\left[(f_i-f_j)(s_i-s_j)\right]=\E_i\left[f_is_i\right]-\frac{1}{2}\E_i[f_i]\underbrace{\E_j[s_j]}_{=0}-\frac{1}{2}\underbrace{\E_i[s_i]}_{=0}\E_j[f_j]=\nabla\data.\end{equation}

Given the above computations, one can write that
\[\begin{aligned}
    \left\|\gqdiff{\mu,\Sigma}{N}\left(\mu,\Sigma;\left(z_i\right)_{i=1}^N\right)-\nabla\data\right\|^2&=\left\langle\frac{2}{N(N-1)}\sum_{i<j}c_{i,j}-\nabla \data,\frac{2}{N(N-1)}\sum_{k<l}c_{k,l}-\nabla \data\right\rangle\\
    &=\frac{4}{N^2(N-1)^2}\sum_{i<j}\sum_{k<l}\langle c_{i,j}-\nabla\data,c_{k,l}-\nabla\data\rangle,
\end{aligned}\]
where the second equality follows from \[\sum_{i<j}1=\frac{N(N-1)}{2}.\]
As a consequence, computing the variance of \(\gqdiff{\mu,\Sigma}{N}\) requires computing the expectation of \(\langle c_{i,j}-\nabla\data,c_{k,l}-\nabla\data\rangle\) w.r.t. the sampled points \(\left(z_i\right)_{i=1}^N\). We distinguish three cases:
\begin{enumerate}
    \item the indices \(\left(i,j,k,l\right)\) are all distinct. Then, the desired expectation writes
    \[\E_{i,j,k,l}\langle c_{i,j}-\nabla\data,c_{k,l}-\nabla\data\rangle=\left\langle \E_{i,j}[c_{i,j}]-\nabla\data,\E_{k,l}[c_{k,l}]-\nabla\data\right\rangle=0,\]
    by applying equation \ref{eq:mean_cij}.
    \item there is a unique common index between \((i,j)\) and \((k,l)\). Since \(c_{i,j}\) is symmetric, we consider the case \(i=k\) without loss of generality:
    \[\begin{aligned}\E_{i,j,l}\langle c_{i,j}-\nabla\data,c_{i,l}-\nabla\data\rangle&=\E_i\left\langle \E_j[c_{i,j}]-\nabla\data,\E_l[c_{i,l}]-\nabla\data \right\rangle\\
    &=\E_i\left\|\E_j[c_{i,j}]-\nabla\data \right\|^2.\end{aligned}\]
    Then, for a given \(z_i\in\R^d\), we can write that
    \[\begin{aligned}\E_j[c_{i,j}]=\frac{1}{2}\E_j(f_i-f_j)(s_i-s_j)&=\frac{1}{2}\left(f_is_i -f_i\underbrace{\E_j[s_j]}_{=0}-\E_j[f_j]s_i+\underbrace{\E_j[f_js_j]}_{=\nabla\data} \right)\\
    &=\frac{1}{2}\left(f_i-\E_j[f_j]\right)s_i+\frac{1}{2}\nabla\data.
    \end{aligned}\]
    As a consequence,
    \[\begin{aligned}\E_{i,j,l}\langle c_{i,j}-\nabla\data,c_{i,l}-\nabla\data\rangle&=\frac{1}{4}\E_i\left\|\left(f_i-\E_j[f_j]\right)s_i-\nabla\data \right\|^2\\
    &=\frac{1}{4}\E_i\left[\left(f_i-\E_j[f_j]\right)^2\left\|s_i\right\|^2\right]+\frac{1}{4}\left\|\nabla\data \right\|^2\\&\qquad-\frac{1}{2}\left\langle\E_i\left[\left(f_i-\E_j[f_j]\right)s_i\right],\nabla\data\right\rangle\\
    &=\frac{1}{4}\E_i\left[\left(f_i-\E_j[f_j]\right)^2\left\|s_i\right\|^2\right]-\frac{1}{4}\left\|\nabla\data \right\|^2,
    \end{aligned}\]
    since \(\E_i[f_is_i]=\nabla\data\) and \(\E_i[s_i]=0\). We can therefore upper bound the desired quantity as follows:
    \begin{equation}\label{eq:upper_bound_cp}
    \E_{i,j,l}\langle c_{i,j}-\nabla\data,c_{i,l}-\nabla\data\rangle\le\frac{1}{4}\E_{i,j}\left[\left(f_i-f_j\right)^2\left\|s_i\right\|^2\right].
    \end{equation}
    \item the pairs are identical, i.e. \(i=k\) and \(j=l\). We can write that
    \[\E_{i,j}\left\|c_{i,j}-\nabla\data\right\|^2=\E_{i,j}\|c_{i,j}\|^2-\|\nabla\data\|^2=\frac{1}{4}\E_{i,j}\left[(f_i-f_j)^2\|s_i-s_j\|^2\right]-\|\nabla\data\|^2.\]
    It then follows that
    \[\E_{i,j}\left[(f_i-f_j)^2\|s_i-s_j\|^2\right]=2\E_{i,j}\left[(f_i-f_j)^2\|s_i\|^2\right]-2\E_{i,j}\left[(f_i-f_j)^2\langle s_i,s_j\rangle\right],\]
    and
    \[\begin{aligned}\E_{i,j}\left[(f_i-f_j)^2\langle s_i,s_j\rangle\right]&=\underbrace{\langle\E_i[f_i^2s_i],\E_j[s_j]\rangle+\langle\E_i[s_i],\E_j[f_j^2s_j]\rangle}_{=0}-2\underbrace{\langle\E_i[f_is_i],\E_j[f_js_j]\rangle}_{=\|\nabla\data\|^2}\\
    &=-2\|\nabla\data\|^2.
    \end{aligned}\]
    Consequently,
    \[\E_{i,j}\left\|c_{i,j}-\nabla\data\right\|^2=\frac{1}{2}\E_{i,j}\left[(f_i-f_j)^2\|s_i\|^2\right].\]
\end{enumerate}
As a consequence, denoting \(I:=\E_{i,j}\left[(f_i-f_j)^2\|s_i\|^2\right]\), we get that the variance of \(\gqdiff{\mu,\Sigma}{N}\) can be upper bounded as follows
\[\small\begin{aligned}\E_{\left(z_i\right)_{i=1}^N\sim\search}\left\|\gqdiff{\mu,\Sigma}{N}\left(\mu,\Sigma;\left(z_i\right)_{i=1}^N\right)-\nabla\data \right\|^2&\le\frac{4}{N^2(N-1)^2}\sum_{i<j}\sum_{k<l}\left(\frac{1}{4}I(\delta_{ik}+\delta_{il}+\delta_{jk}+\delta_{jl}-2\delta_{ijkl})+\frac{1}{2}I\delta_{ijkl}\right)\\
&\le\frac{4}{N^2(N-1)^2}\sum_{i<j}\frac{N-1}{2}I\\
&=\frac{I}{N}.
\end{aligned}
\]
Note that we used the fact that \[\sum_{k<l}(\delta_{ik}+\delta_{il}+\delta_{jk}+\delta_{jl}-2\delta_{ijkl})=2(N-2)\]
and \(\sum_{k<l}\delta_{ijkl}=1\).\\
The last step is then to get a bound on \(I\) depending on the geometry of \(f\).

\subsubsection{Lipschitz case}\label{sec:proof_qfd_lip}

As demonstrated above, it is sufficient to estimate \(I_{\mu,\Sigma}\) (i.e. \(I_\mu\) and \(I_\Sigma\)) to get an upper bound on the variance of \(\gqdiff{\mu,\Sigma}{N}\), where
\[I_{\mu,\Sigma}=\E_{z_i\sim\search,z_j\sim\search}\left[(f(\mu+\Sigma z_i)-f(\mu+\Sigma z_j))^2\|\score{\mu,\Sigma}(\mu+\Sigma z_i)\|^2\right].\]
Since we assume that \(f\) is \(\Lip\)-Lipschitz, it follows that for any \((i,j)\)
\[\left(f(\mu+\Sigma z_i)-f(\mu+\Sigma z_j)\right)^2\le \Lip^2\left\|\Sigma(z_i-z_j)\right\|^2.\]
Hence,
\[
I_{\mu,\Sigma}\le\Lip^2\E_{z_i\sim\search,z_j\sim\search}\left[\left\|\Sigma(z_i-z_j)\right\|^2\left\|\score{\mu,\Sigma}(\mu+\Sigma z_i)\right\|^2\right],
\]
and noticing that \[\E_{z_i\sim\search,z_j\sim\search}\left[\langle\Sigma z_i,\Sigma z_j\rangle\left\|\score{\mu,\Sigma}(\mu+\Sigma z_i)\right\|^2\right]=0,\]
we obtain that,
\[I_{\mu,\Sigma}\le\Lip^2\E_{z\sim\search}\left[\left\|\Sigma z\right\|^2\left\|\score{\mu,\Sigma}(\mu+\Sigma z)\right\|^2\right]+\Lip^2\E_{z\sim\search}\left\|\Sigma z\right\|^2\E_{z\sim\search}\left\|\score{\mu,\Sigma}(\mu+\Sigma z)\right\|^2.\]
Since \(\search \) is standardized, we have that \[\E_{z\sim\search}\left\|\Sigma z\right\|^2=\left\|\Sigma\right\|^2_F,\] and by applying Proposition \ref{prop:score_values} we have that
\[\begin{gathered}
    \E_{z\sim\search}\left[\|\score{\mu}(\mu+\Sigma z)\|^2\right]=\frac{\mi(\base)}{d}\left\|\Sigma^{-1}\right\|_F^2,\\
    \E_{z\sim\search}\left[\|\Sigma z\|^2\,\|\score{\mu}(\mu+\Sigma z)\|^2\right]=\frac{\mii(\base)}{d(d+2)}\left(2d+\|\Sigma\|^2_F\left\|\Sigma^{-1}\right\|_F^2\right),\\
    \E_{z\sim\search}\left[\|\score{\Sigma}(\mu+\Sigma z)\|_F^2\right]=\left(\frac{\mii(\base)}{d}-1\right)\left\|\Sigma^{-1}\right\|_F^2,\\
    \E_{z\sim\search}\left[\|\Sigma z\|^2\,\|\score{\Sigma}(\mu+\Sigma z)\|_F^2\right]=\frac{\mv(\base)+\miii(\base)}{d(d+2)}\|\Sigma\|^2_F\left\|\Sigma^{-1}\right\|_F^2+2\frac{\mv(\base)+2\miii(\base)}{d+2}.
\end{gathered}\]
By combining these equations, we get that
\[I_{\mu}\le\left( \frac{\mi(\base)}{d}+\frac{\mii(\base)}{d(d+2)} \right)\Lip^2\|\Sigma\|^2_F\left\|\Sigma^{-1}\right\|^2_F+2\frac{\mii(\base)}{d+2}\Lip^2,\]
and
\[I_\Sigma\le\left( \frac{\mii(\base)}{d}-1+\frac{\mv(\base)+\miii(\base)}{d(d+2)}\right)\Lip^2\|\Sigma\|^2_F\left\|\Sigma^{-1}\right\|^2_F+2\frac{\mv(\base)+2\miii(\base)}{d+2}\Lip^2.\]

\subsubsection{Smooth case}\label{sec:proof_qfd_smo}

Similarly to the Lipschitz case, it is sufficient to bound \(I_{\mu,\Sigma}\) (i.e. \(I_\mu\) and \(I_\Sigma\)) to get an upper bound on the variance of \(\gqdiff{\mu,\Sigma}{N}\), where
\[I_{\mu,\Sigma}=\E_{z_i\sim\search,z_j\sim\search}\left[(f(\mu+\Sigma z_i)-f(\mu+\Sigma z_j))^2\|\score{\mu,\Sigma}(\mu+\Sigma z_i)\|^2\right].\]
Since \(f\) is \(\Smo\)-smooth, it follows that for any \((i,j)\)
\[\left|f(\mu+\Sigma z_i)-f(\mu+\Sigma z_j)-\langle\Sigma(z_i-z_j),\nabla f(\mu)\rangle\right|\le \frac{\Smo}{2}\left(\|\Sigma z_i\|^2+\|\Sigma z_j\|^2\right).\]
It follows that
\[\left(f(\mu+\Sigma z_i)-f(\mu+\Sigma z_j)\right)^2\le2\langle\Sigma(z_i-z_j),\nabla f(\mu)\rangle^2+\frac{\Smo^2}{2}\left(\|\Sigma z_i\|^2+\|\Sigma z_j\|^2\right)^2.\]
It follows that,
\[\begin{aligned}I_{\mu,\Sigma}& \le 2\E_{z_i\sim\search,z_j\sim\search}\left[\langle\Sigma(z_i-z_j),\nabla f(\mu)\rangle^2\left\|\score{\mu,\Sigma}(\mu+\Sigma z_i)\right\|^2\right]\\
&~~+\frac{\Smo^2}{2}\E_{z\sim\search}\left[\|\Sigma z\|^4\left\|\score{\mu,\Sigma}(\mu+\Sigma z)\right\|^2\right]\\
&~~+\Smo^2\E_{z\sim\search}\left[\|\Sigma z\|^2\left\|\score{\mu,\Sigma}(\mu+\Sigma z)\right\|^2\right]\E_{z\sim\search}\left[\|\Sigma z\|^2\right]\\
&~~+\frac{\Smo^2}{2}\E_{z\sim\search}\left[\left\|\score{\mu,\Sigma}(\mu+\Sigma z)\right\|^2\right]\E_{z\sim\search}\left[\|\Sigma z\|^4\right].
\end{aligned}\]
One can observe that
\[
\langle\Sigma(z_i-z_j),\nabla f(\mu)\rangle^2=(z_i-z_j)^T\Gamma(z_i-z_j),
\]
where \(\Gamma=\Sigma\nabla f(\mu)\nabla f(\mu)^T\Sigma\), and since \(\E_{z_j\sim\search}[z_j]=0\),
\[\begin{aligned}
\E_{z_i\sim\search,z_j\sim\search}\left[\langle\Sigma(z_i-z_j),\nabla f(\mu)\rangle^2\left\|\score{\mu,\Sigma}(\mu+\Sigma z_i)\right\|^2\right]&=\E_{z\sim\search}\left[z^T\Gamma z\,\left\|\score{\mu,\Sigma}(\mu+\Sigma z)\right\|^2\right]\\&\quad+\E_{z\sim\search}\left[z^T\Gamma z\right]\E_{z\sim\search}\left\|\score{\mu,\Sigma}(\mu+\Sigma z)\right\|^2.\end{aligned}
\]
Given that \(\search\) is standardized, \(\E_{z\sim\search}[z^T\Gamma z]=\Tr(\Gamma)\)
and by applying Proposition \ref{prop:score_values}, we get that
\[\small\begin{aligned}
\E_{z_i\sim\search,z_j\sim\search}\left[\langle\Sigma(z_i-z_j),\nabla f(\mu)\rangle^2\left\|\score{\mu}(\mu+\Sigma z_i)\right\|^2\right]&=\frac{\mii(\base)}{d(d+2)}\left(2\Tr(\Gamma \Sigma^{-2})+\Tr(\Gamma)\left\|\Sigma^{-1}\right\|_F^2\right)+\frac{\mi(\base)}{d}\Tr(\Gamma)\left\|\Sigma^{-1}\right\|_F^2\\
    &\le\left(\frac{\mi(\base)}{d}+ \frac{\mii(\base)}{d(d+2)}\right)\sigma_{\max}(\Sigma)^2\left\|\Sigma^{-1}\right\|^2_F\|\nabla f(\mu)\|^2\\&\qquad+2\frac{\mii(\base)}{d(d+2)}\|\nabla f(\mu)\|^2,
\end{aligned}\]
and similarly,
\[\small\begin{aligned}
\E_{z_i\sim\search,z_j\sim\search}\left[\langle\Sigma(z_i-z_j),\nabla f(\mu)\rangle^2\left\|\score{\Sigma}(\mu+\Sigma z_i)\right\|_F^2\right]&=\frac{\mv(\base)+\miii(\base)}{d(d+2)}\Tr(\Gamma)\left\|\Sigma^{-1}\right\|_F^2+2\frac{\mv(\base)+2\miii(\base)}{d(d+2)}\Tr(\Gamma\Sigma^{-2})\\
&\qquad+\left(\frac{\mii(\base)}{d}-1\right)\Tr(\Gamma)\left\|\Sigma^{-1}\right\|_F^2\\&\le\left(\frac{\mv(\base)+\miii(\base)}{d(d+2)}+\frac{\mii(\base)}{d}-1 \right)\sigma_{\max}(\Sigma)^2\left\|\Sigma^{-1}\right\|^2_F\|\nabla f(\mu)\|^2\\&\qquad+2\frac{\mv(\base)+2\miii(\base)}{d(d+2)}\|\nabla f(\mu)\|^2.
\end{aligned}\]
Given the smoothness of \(f\), it holds that
\[\|\nabla f(\mu)\|^2\le\Smo^2\|\mu-x^*\|^2,\]
and since \(\sigma_{\max}(\Sigma)^2\left\|\Sigma^{-1}\right\|^2_F\le d\kappa(\Sigma)^2\) where \(\kappa(\Sigma)=\frac{\sigma_{\max}(\Sigma)}{\sigma_{\min}(\Sigma)}\), we get that
\[
\E_{z_i\sim\search,z_j\sim\search}\left[\langle\Sigma(z_i-z_j),\nabla f(\mu)\rangle^2\left\|\score{\mu}(\mu+\Sigma z_i)\right\|^2\right]\le\left((\hat{\mathbf{C}}_1+\hat{\mathbf{C}}_2)\kappa(\Sigma)^2+2\frac{\hat{\mathbf{C}}_2}{d}\right)\Smo^2\|\mu-x^*\|^2,
\]
where \(\hat{\mathbf{C}}_1\) and \(\hat{\mathbf{C}}_2\) are defined (and estimated) in Table \ref{tab:detail_Smo_csts}. By applying Proposition \ref{prop:score_values} and Lemma \ref{lem:upper_bounds_Sigma}, we can then write that
\[I_\mu\le2\left((\hat{\mathbf{C}}_1+\hat{\mathbf{C}}_2)\kappa(\Sigma)^2+2\frac{\hat{\mathbf{C}}_2}{d}\right)\Smo^2\|\mu-x^*\|^2+\frac{1}{2}\left(\hat{\mathbf{C}}_3(d\kappa(\Sigma)^2+4)+2\hat{\mathbf{C}}_2(d\kappa(\Sigma)^2+2)+\hat{\mathbf{C}}_7\kappa(\Sigma)^2\right)\Smo^2\|\Sigma\|^2_F.\]
Similarly, we get that
\[\begin{aligned}
    I_\Sigma&\le2\left((\hat{\mathbf{C}}_4+\hat{\mathbf{C}}_5)\kappa(\Sigma)^2+2\frac{\hat{\mathbf{C}}_5}{d}\right)\Smo^2\|\mu-x^*\|^2\\
    &~~+\frac{1}{2}\left(\hat{\mathbf{C}}_6(d\kappa(\Sigma)^2+4)+2\hat{\mathbf{C}}_5(d\kappa(\Sigma)^2+2)+\hat{\mathbf{C}}_8\kappa(\Sigma)^2\right)\Smo^2\|\Sigma\|^2_F.
\end{aligned}\]

\subsubsection{Comparison with \(\gdiff{\mu,\Sigma}\)}\label{app:comp_fd_loo}

In this section, we aim at comparing the variance of \(\gqdiff{\mu,\Sigma}{N+1}\) with that of \(\gdiff{\mu,\Sigma}\) with \(N\) samples. We start by reusing computations from Appendix \ref{app:proof_qd}:
\[\begin{aligned}V_{\mathbf{LOO}}(N):=\E_{\left(z_i\right)_{i=1}^N\sim\search}\left\|\gqdiff{\mu,\Sigma}{N}\left(\mu,\Sigma;\left(z_i\right)_{i=1}^N\right)-\nabla\data \right\|^2&=\frac{4}{N^2(N-1)^2}\sum_{i<j}\left(\frac{N-2}{2}(A-G)+\frac{1}{2}I\right)\\
&=\frac{1}{N(N-1)}\bigl((N-2)(A-G)+I\bigr),
\end{aligned}\]
where we did not use the upper bound \eqref{eq:upper_bound_cp} and we denote
\[A=\E_i\left[(f_i-\E_j[f_j])^2\|s_i\|^2\right],\quad G=\|\nabla\data\|^2,\quad I=\E_{i,j}\left[(f_i-f_j)^2\|s_i\|^2\right].\]
Moreover, by rewriting \(I\) and since \(f_i-f_j=f_i-\E_k[f_k]+\E_k[f_k]-f_j\),
\[I=\underbrace{\E_i\left[(f_i-\E_k[f_k])^2\|s_i\|^2\right]}_{=A}+\underbrace{\E_j\left[(f_j-\E_k[f_k])^2\right]\E_i\|s_i\|^2}_{:=C}-2\E_i\left[(f_i-\E_k[f_k])\|s_i\|^2\right]\underbrace{\E_j\left[f_j-\E_k[f_k]\right]}_{=0}\]

Moreover, computing the variance of the minibatch estimate \(\gdiff{\mu,\Sigma}\) with \(N\) samples gives
\[V_{\mathbf{FD}}(N)=\frac{1}{N}\left(\E_i\left[(f_i-f(\mu))^2\|s_i\|^2\right]-G\right).\]
By developing the first term using \(f_i-f(\mu)=f_i-\E_j[f_j]+\E_j[f_j]-f(\mu)\), we get that
\[\begin{aligned}
    \E_i\left[(f_i-f(\mu))^2\|s_i\|^2\right]&=\E_i\left[(f_i-\E_j[f_j])^2\|s_i\|^2\right]+\left(\E_j[f_j]-f(\mu)\right)^2\E_i\|s_i\|^2\\&\qquad+2\E_i\left[(f_i-\E_j[f_j])\|s_i\|^2\right](\E_j[f_j]-f(\mu))\\
    &=A+\Delta^2\E_i\|s_i\|^2+2\Delta E,
\end{aligned}\]
where \(\Delta:=\E_j[f_j]-f(\mu)\) and \(E:=\E_i\left[(f_i-\E_j[f_j])\|s_i\|^2\right]\).

By combining these equations, it holds that
\[
V_{\mathbf{FD}}(N)-V_{\mathbf{LOO}}(N+1)=\frac{1}{N(N+1)}\bigl(A-2G-C+(N+1)\Delta(\Delta\E_i\|s_i\|^2+2E)  \bigr).
\]
Given that \(\Delta=\E_i[f_i]-f(\mu)\ge0\) for convex functions, the asymptotic behavior of these estimators (i.e. for large \(N\)) depends on the sign of \(\Delta\E_i\|s_i\|^2+2E\) and especially \(E\). It appears that \(E\ge0\) as long as the optimal baseline satisfies
\[b^*=\frac{\E_i\left[f_i\|s_i\|^2\right]}{\E_i\|s_i\|^2}\ge \E_i[f_i],\]
making the variance of the leave-one-out estimate asymptotically lower. We give below such an example.

\begin{example}
Let \(f(x)=\frac{1}{2}\|x-x^*\|^2\), let \(\search\) be the standard Gaussian distribution, \(\Sigma=\sigma I_d\), and denote \(v=\mu-x^*\). Then \(\Delta=\frac{\sigma^2d}{2}\), and all the quantities above are explicit. In particular, \(E=d\) for the mean block and \(E=2d(d+1)\) for the covariance block. For the mean parameter, we get
\[\begin{gathered}V_{\mathbf{FD}}(N)=\frac{1}{N}\left((d+1)\|v\|^2+\frac{\sigma^2d(d+2)(d+4)}{4}\right),\\V_{\mathbf{LOO}}(N+1)=\frac{(d+1)\|v\|^2}{N}+\frac{\sigma^2d\left(N(d+4)+d\right)}{2N(N+1)},\end{gathered}\]
and therefore
\[V_{\mathbf{FD}}(N)-V_{\mathbf{LOO}}(N+1)=\frac{\sigma^2d\left((N+1)d(d+4)+8\right)}{4N(N+1)}>0.\]
Similarly, for the scaling parameter,
\[V_{\mathbf{FD}}(N)-V_{\mathbf{LOO}}(N+1)=\frac{(d+1)\left(\sigma^2\left((N+1)d^2(d+8)+24d\right)+16\|v\|^2\right)}{4N(N+1)}>0.\]
Hence, for this function, the leave-one-out estimate has a smaller variance than the finite-difference estimate for any batch size \(N\ge1\) and any \((\mu,\sigma I_d)\).
\end{example}

\subsection{Explicit computation of the density-dependent constants}
\label{app:proof_constants_expl}

We aim at deriving the explicit values of the moments of the score function for classical distributions:
\begin{align*}
    \mi(\base) &= \frac{\int_0^\infty r^{d-1}\frac{\base'(r)^2}{\base(r)}dr}{\int_0^\infty r^{d-1}\base(r)dr}, &
    \mii(\base) &= \frac{\int_0^\infty r^{d+1}\frac{\base'(r)^2}{\base(r)}dr}{\int_0^\infty r^{d-1}\base(r)dr}, \\
    \mv(\base) &= \frac{\int_0^\infty r^{d+3}\frac{\base'(r)^2}{\base(r)}dr}{\int_0^\infty r^{d-1}\base(r)dr}, &
    \miii(\base) &= \frac{\int_0^\infty r^{d+2}\base'(r)dr}{\int_0^\infty r^{d-1}\base(r)dr}, \\
    \mvi(\base) &= \frac{\int_0^\infty r^{d+4}\base'(r)dr}{\int_0^\infty r^{d-1}\base(r)dr}, &
    \mvii(\base) &= \frac{\int_0^\infty r^{d+5}\frac{\base'(r)^2}{\base(r)}dr}{\int_0^\infty r^{d-1}\base(r)dr}.
\end{align*}

In this section, we demonstrate the results summarized in the table below.

\begin{table}[H]
    \centering
    \begin{tabular}{|c|c|c|c|}
        \hline
        \textbf{Constant} & \textbf{Universal bound} & \textbf{Gaussian} & \textbf{Laplace} \\\hline
        \(\mi(\base)\) & \(\ge d\) & \(d\) & \(d+1\)\\
        \(\mii(\base)\) & \(\ge d^2\) & \(d(d+2)\) & \(d(d+1)\)\\
        \(\mv(\base)\) & \(\ge d(d+2)^2\) & \(d(d+2)(d+4)\) & \(d(d+2)(d+3)\) \\
        \(\miii(\base)\) & \(=-d(d+2)\) & \(-d(d+2)\) & \(-d(d+2)\)\\
        \(\mvi(\base)\) & \(\le -d^2(d+4)\) & \(-d(d+2)(d+4)\) & \(-\frac{d(d+2)(d+3)(d+4)}{d+1}\) \\
        \(\mvii(\base)\) & \(\ge d^2(d+2)^2\) & \(d(d+2)(d+4)(d+6)\) & \(\frac{d(d+2)(d+3)(d+4)(d+5)}{d+1}\)\\\hline
    \end{tabular}
    \caption{Bounds and explicit value of the constants \(m_i(\base)\) for symmetric p.d.f. \(\base\) with finite moments, under the constraint that \(\search\) is standardized.}
    \label{tab:constant_val_0}
\end{table}

\subsubsection{Universal bounds}

In this section, we derive lower bounds for the absolute value of the above quantities for a general base density \(\base\). We first require some intermediate results.

First, we recall that the search distribution \(\search\) is assumed to be standardized, meaning \(\E_{z\sim\search}[zz^T] = I_d\). Due to the radial symmetry of \(\search\):
\[\E_{z\sim\search}[zz^T]=\normC\int_{\R^d}zz^T\base(\|z\|)dz=\normC\int_\Sd\int_0^\infty\theta\theta^Tr^{d+1}\base(r)drd\theta.\]
Since \(\int_\Sd\theta\theta^Td\theta=\frac{\VolS}{d}I_d\) and substituting the expression for \(\normC\), it follows that
\[\E_{z\sim\search}[zz^T]=\frac{1}{d}\frac{\int_0^\infty r^{d+1}\base(r)dr}{\int_0^\infty r^{d-1}\base(r)dr}I_d.\]
Therefore, verifying standardization simply requires showing that:
\[\frac{\int_0^\infty r^{d+1}\base(r)dr}{\int_0^\infty r^{d-1}\base(r)dr}=d.\]
In other words, introducing the p.d.f. \(\nu_d:r\mapsto \frac{r^{d-1}\base(r)}{\int_{0}^\infty s^{d-1}\base(s)ds}\), we assume that
\begin{equation}\label{eq:varnud}\E_{r\sim\nu_d}[r^2]=d.\end{equation}
In addition, since \(r^{d+k}\base(r)\to0\) as \(r\to \infty\) up to \(k=4\), an integration by part ensures that for any \(k\ge0\),
\[\int_0^\infty r^{d+k}\base'(r)dr=-(d+k)\int_0^\infty r^{d+k-1}\base(r)dr.\]
Then, denoting \(\psi:r\mapsto \frac{\base'(r)}{\base(r)}\), it holds that
\begin{equation}\label{eq:IBP_k}
    \forall k\ge0,\quad \E_{r\sim\nu_d}\left[r^{k+1}\psi(r)\right]=-(d+k)\E_{r\sim\nu_d}\left[r^k\right].
\end{equation}

Given \eqref{eq:varnud} and \eqref{eq:IBP_k}, we can now study the desired moments. First, note that we can write
\[\mi(\base)=\E_{r\sim\nu_d}[\psi(r)^2].\]
By applying Cauchy-Schwarz inequality, it holds that
\[\left(\E_{r\sim\nu_d}[r\psi(r)]\right)^2\le\E_{r\sim\nu_d}[r^2]\E_{r\sim\nu_d}[\psi(r)^2].\]
Applying \eqref{eq:varnud} and \eqref{eq:IBP_k} for \(k=0\), we have that
\[\mi(\base)\ge\frac{\left(\E_{r\sim\nu_d}[r\psi(r)]\right)^2}{\E_{r\sim\nu_d}[r^2]}\ge d.\]
Similarly, we obtain that
\[\mii(\base)=\E_{r\sim\nu_d}[r^2\psi(r)^2]\ge\left(\E_{r\sim\nu_d}[r\psi(r)]\right)^2=d^2.\]
We can write that \(\mv(\base)=\E_{r\sim\nu_d}[r^4\psi(r)^2]\) and by Cauchy-Schwarz inequality,
\[\left(\E_{r\sim\nu_d}[r^3\psi(r)]\right)^2\le\E_{r\sim\nu_d}[r^4\psi(r)^2]\E_{r\sim\nu_d}[r^2].\]
Using inequality \eqref{eq:IBP_k} for \(k=2\),
\[\E_{r\sim\nu_d}[r^3\psi(r)]=-(d+2)\E_{r\sim\nu_d}[r^2],\]
and consequently,
\[\mv(\base)\ge\frac{(d+2)^2\left(\E_{r\sim\nu_d}[r^2]\right)^2}{\E_{r\sim\nu_d}[r^2]}=d(d+2)^2.\]
Interestingly, the assumption that \(\search\) is standardized imposes that
\[\miii(\base)=\E_{r\sim\nu_d}[r^3\psi(r)]=-(d+2)\E_{r\sim\nu_d}[r^2]=-d(d+2).\]
Applying again \eqref{eq:IBP_k} for \(k=4\) and Cauchy-Schwarz inequality leads to
\[\mvi(\base)=\E_{r\sim\nu_d}[r^5\psi(r)]=-(d+4)\E_{r\sim\nu_d}[r^4]\le-(d+4)\left(\E_{r\sim\nu_d}[r^2]\right)^2=-d^2(d+4).\]
Finally, we can write that
\[\mvii(\base)=\E_{r\sim\nu_d}[r^6\psi(r)^2]\ge\left(\E_{r\sim\nu_d}[r^3\psi(r)]\right)^2=(d+2)^2\left(\E_{r\sim\nu_d}[r^2]\right)^2=d^2(d+2)^2.\]
Note moreover that
\[\mvi(\base)^2=\left(\E_{r\sim\nu_d}[r^5\psi(r)]\right)^2\le\E_{r\sim\nu_d}[r^6\psi(r)^2]\E_{r\sim\nu_d}[r^4]=\mvii(\base)\E_{r\sim\nu_d}[r^4].\]
As demonstrated above, this implies that \[\mvii(\base)\ge\frac{\mvi(\base)^2}{\E_{r\sim\nu_d}[r^4]}=(d+4)^2\E_{r\sim\nu_d}[r^4],\]
and therefore for any \(j\in\{1,2\}\),
\[j\mvi(\base)+\mvii(\base)\ge\left((d+4)^2-j(d+4)\right)\E_{r\sim\nu_d}[r^4]\ge d^2(d-j+4)(d+4).\]

\subsubsection{Classical densities}

\paragraph{Gaussian distribution.} Let the base distribution be defined as
\[\base(r) = \frac{1}{\sqrt{2\pi}}\exp\left(-\frac{r^2}{2}\right).\]
First, we compute the normalizing integral:
\[\begin{aligned}\int_0^\infty r^{d-1}\base(r)dr&=\frac{1}{\sqrt{2\pi}}\int_0^\infty r^{d-1}\exp\left(-\frac{r^2}{2}\right)dr\\&=\frac{1}{\sqrt{2\pi}}\int_0^\infty\left(2u\right)^{\frac{d-1}{2}}e^{-u}\frac{1}{\sqrt{2u}}du\quad\quad {\color{gray}\left(u=\frac{r^2}{2}\right)}\\&=\frac{2^{\frac{d}{2}-1}\Gamma\left(\frac{d}{2}\right)}{\sqrt{2\pi}}.\end{aligned}\]
Consequently, the standardization condition is satisfied:
\[\frac{\int_0^\infty r^{d+1}\base(r)dr}{\int_0^\infty r^{d-1}\base(r)dr}=2\frac{\Gamma\left(\frac{d}{2}+1\right)}{\Gamma\left(\frac{d}{2}\right)}=d.\]

Since \(\base'(r)=-r\base(r)\), we have that \(\frac{\base'(r)^2}{\base(r)} = r^2\base(r)\). This simplifies the computation of the constants based on the squared score:
\[ \mi(\base) = \frac{\int_0^\infty r^{d+1}\base(r)dr}{\int_0^\infty r^{d-1}\base(r)dr} = d, \]
\[ \mii(\base) = \frac{\int_0^\infty r^{d+3}\base(r)dr}{\int_0^\infty r^{d-1}\base(r)dr} = 2^2\frac{\Gamma\left(\frac{d}{2}+2\right)}{\Gamma\left(\frac{d}{2}\right)} = d(d+2), \]
\[ \mv(\base) = \frac{\int_0^\infty r^{d+5}\base(r)dr}{\int_0^\infty r^{d-1}\base(r)dr} = 2^3\frac{\Gamma\left(\frac{d}{2}+3\right)}{\Gamma\left(\frac{d}{2}\right)} = d(d+2)(d+4), \]
\[ \mvii(\base) = \frac{\int_0^\infty r^{d+7}\base(r)dr}{\int_0^\infty r^{d-1}\base(r)dr} = 2^4\frac{\Gamma\left(\frac{d}{2}+4\right)}{\Gamma\left(\frac{d}{2}\right)} = d(d+2)(d+4)(d+6). \]

For \(\mvi(\base)\), since \(\base'(r) = -r\base(r)\), we get:
\[ \mvi(\base) = \frac{-\int_0^\infty r^{d+5}\base(r)dr}{\int_0^\infty r^{d-1}\base(r)dr} = -\mv(\base) = -d(d+2)(d+4). \]

\paragraph{Laplace distribution.} Let the base distribution be defined as
\[\base(r) = \frac{\sqrt{d+1}}{2}\exp\left(-\sqrt{d+1}|r|\right).\]
Denoting \(a:=\sqrt{d+1}\), the normalizing integral is:
\[\int_0^\infty r^{d-1}\base(r)dr=\frac{a}{2}\int_0^\infty r^{d-1}\exp\left(-ar\right)dr=\frac{1}{2a^{d-1}}\int_0^\infty u^{d-1}\exp(-u)du=\frac{\Gamma(d)}{2a^{d-1}}.\]
The standardization condition easily follows:
\[\frac{\int_0^\infty r^{d+1}\base(r)dr}{\int_0^\infty r^{d-1}\base(r)dr}=\frac{1}{a^2}\frac{\Gamma(d+2)}{\Gamma(d)} = \frac{d(d+1)}{d+1} = d.\]

For \(r > 0\), \(\base'(r)=-a\base(r)\), leading to \(\frac{\base'(r)^2}{\base(r)} = a^2\base(r)\). The moments can thus be directly evaluated as:
\[ \mi(\base) = \frac{a^2\int_0^\infty r^{d-1}\base(r)dr}{\int_0^\infty r^{d-1}\base(r)dr} = a^2 = d+1, \]
\[ \mii(\base) = \frac{a^2\int_0^\infty r^{d+1}\base(r)dr}{\int_0^\infty r^{d-1}\base(r)dr} = \frac{a^2}{a^2}\frac{\Gamma(d+2)}{\Gamma(d)} = d(d+1), \]
\[ \mv(\base) = \frac{a^2\int_0^\infty r^{d+3}\base(r)dr}{\int_0^\infty r^{d-1}\base(r)dr} = \frac{a^2}{a^4}\frac{\Gamma(d+4)}{\Gamma(d)} = \frac{d(d+1)(d+2)(d+3)}{d+1} = d(d+2)(d+3), \]
\[ \mvii(\base) = \frac{a^2\int_0^\infty r^{d+5}\base(r)dr}{\int_0^\infty r^{d-1}\base(r)dr} = \frac{a^2}{a^6}\frac{\Gamma(d+6)}{\Gamma(d)} = \frac{d(d+2)(d+3)(d+4)(d+5)}{d+1}. \]

Finally, computing \(\mvi(\base)\) uses the linear term \(\base'(r) = -a\base(r)\):
\[ \mvi(\base) = -\frac{a\int_0^\infty r^{d+4}\base(r)dr}{\int_0^\infty r^{d-1}\base(r)dr} = -\frac{a}{a^5}\frac{\Gamma(d+5)}{\Gamma(d)} = -\frac{d(d+2)(d+3)(d+4)}{d+1}. \]

\section{Deriving Blum-Gladyshev bounds}\label{app:app_bg}

\subsection{Applying Lipschitz bounds}\label{app:bg_lip}

\begin{proposition}[BG in the Lipschitz case]\label{prop:app_bgL}
    Let \(f:\R^d\to\R\) be a continuous \(\Lip\)-Lipschitz function and the search distribution \(\search\) be defined by \eqref{eq:loc-sca}. Suppose that a given unbiased gradient estimate \(\geng_{\mu,\Sigma}\) of \(\nabla_{\mu,\Sigma}\data\) satisfies for any \(\left(\mu,\Sigma\right)\in\Theta_{\Lip,\beta}\),
\begin{equation*}\begin{gathered}\E_{z\sim\search}\left\|\geng_{\mu}(\mu,\Sigma;z)\right\|^2\le a_\mu\left\|\mu- x^*\right\|^2+a_\Sigma\|\Sigma\|^2_F\
+a_*,\\
\E_{z\sim\search}\left\|\geng_{\Sigma}(\mu,\Sigma;z)\right\|_F^2\le b_\mu\left\|\mu- x^*\right\|^2+b_\Sigma\|\Sigma\|^2_F\
+b_*,\end{gathered}\end{equation*}
where \( x^*\in\arg\min_{x\in\R^d}f(x)\). Then, denoting \(\theta=\left(\mu,\Sigma\right)\), the gradient estimate \(\bar\geng_{\mu,\Sigma}\) of \(\nabla \mathcal{L}\) defined in \eqref{eq:full_grad} satisfies \eqref{eq:bgLambda} for
\[\Lambda=\begin{pmatrix}
    I_d &0\\0&d^{-1} I_{{d^2}}
\end{pmatrix},\]
with parameters \(\left(\abg,\bbg+3\Lip^2,\theta^*\right)\) defined by
\begin{equation}\label{eq:abg_Lip}\begin{gathered}\abg=2\max\left\{a_\mu+\frac{b_\mu}{d},\frac{1}{d}\left(a_\Sigma+\frac{b_\Sigma}{d}\right)\right\},\\ \bbg=a_*+\frac{b_*}{d}+2\left(a_\mu+\frac{b_\mu}{d}\right)\|\mu^*-x^*\|^2+2\left(a_\Sigma+\frac{b_\Sigma}{d}\right)\|\Sigma^*\|^2_F,\end{gathered}\end{equation}
and \(\theta^*=\left(\mu^*,\Sigma^*\right)\in\arg\min_{\Theta_{\Lip,\beta}}\mathcal{L}\). In addition, the minibatch gradient estimate \(\bar\geng^N_{\mu,\Sigma}\) satisfies \eqref{eq:bgLambda} with parameters \(\left(\frac{\abg}{N},\frac{\bbg}{N}+4\Lip^2,\theta^*\right)\).
\end{proposition}

\begin{proof}
    Suppose that we have an unbiased gradient estimate \(\geng_{\mu,\Sigma}\) of \(\nabla_{\mu,\Sigma}\data\) such that for any \((\mu,\Sigma)\in\Theta_{\Lip,\beta}\),
\begin{equation*}\begin{gathered}\E_{z\sim\search}\left\|\geng_{\mu}(\mu,\Sigma;z)\right\|^2\le a_\mu\left\|\mu- x^*\right\|^2+a_\Sigma\|\Sigma\|^2_F\
+a_*,\\
\E_{z\sim\search}\left\|\geng_{\Sigma}(\mu,\Sigma;z)\right\|_F^2\le b_\mu\left\|\mu- x^*\right\|^2+b_\Sigma\|\Sigma\|^2_F\
+b_*,\end{gathered}\end{equation*}
where \( x^*\in\arg\min_{x\in\R^d}f(x)\). Given the definition \eqref{eq:full_grad} of \(\bar\geng_{\mu,\Sigma}\), we have that
\[\begin{aligned}\E_{z\sim\search}\left\|\bar\geng_{\mu,\Sigma}(\mu,\Sigma;z)\right\|^2_\Lambda&=\E_{z\sim\search}\left\|\bar\geng_{\mu,\Sigma}(\mu,\Sigma;z)-\nabla_{\mu,\Sigma}\mathcal{L}(\mu,\Sigma)\right\|^2_\Lambda+\left\|\nabla_{\mu,\Sigma}\mathcal{L}(\mu,\Sigma)\right\|^2_\Lambda\\
&=\E_{z\sim\search}\left\|\geng_{\mu,\Sigma}(\mu,\Sigma;z)-\nabla_{\mu,\Sigma}\data(\mu,\Sigma)\right\|^2_\Lambda+\left\|\nabla_{\mu,\Sigma}\mathcal{L}(\mu,\Sigma)\right\|^2_\Lambda\\
&=\E_{z\sim\search}\left\|\geng_{\mu,\Sigma}(\mu,\Sigma;z)\right\|^2_\Lambda+\left\|\nabla_{\mu,\Sigma}\mathcal{L}(\mu,\Sigma)\right\|^2_\Lambda-\left\|\nabla_{\mu,\Sigma}\data(\mu,\Sigma)\right\|^2_\Lambda.\end{aligned}\]
Given the expression of \(\Lambda\) and the fact that \(\|\nabla_\mu\mathcal{L}(\mu,\Sigma)\|^2=\|\nabla_\mu\data(\mu,\Sigma)\|^2\), it is straightforward to write that
\begin{equation}\label{eq:upp_bound_diff_data}\begin{aligned}
\left\|\nabla_{\mu,\Sigma}\mathcal{L}(\mu,\Sigma)\right\|^2_\Lambda-\left\|\nabla_{\mu,\Sigma}\data(\mu,\Sigma)\right\|^2_\Lambda&=\frac{1}{d}\left(\left\|\nabla_{\Sigma}\mathcal{L}(\mu,\Sigma)\right\|^2_F-\left\|\nabla_{\Sigma}\data(\mu,\Sigma)\right\|^2_F\right)\\&\le \frac{1}{d}\left(\|\nabla\reg(\Sigma)\|^2_F+2\|\nabla\reg(\Sigma)\|_F\|\nabla_\Sigma\data(\mu,\Sigma)\|_F\right)\\
&\le3\Lip^2,
\end{aligned}
\end{equation}
where the last inequality follows from the Lipschitzness of \(\data\) and \(\reg\) on \(\Theta_{\Lip,\beta}\) (see Proposition \ref{prop:lipschitz} and its proof in Appendix \ref{sec:proof_lipschitz}). It is therefore sufficient to write an upper bound on the second moment of \(\geng\) in order to get one on \(\bar\geng\). Given our assumptions, it holds that
\[\begin{aligned}
\E_{z\sim\search}\left\|\geng_{\mu,\Sigma}(\mu,\Sigma;z)\right\|^2_\Lambda\le\left(a_\mu+\frac{1}{d}b_\mu\right)\|\mu-x^*\|^2+\left(a_\Sigma+\frac{1}{d}b_\Sigma\right)\|\Sigma\|^2_F+\,a_*+\frac{1}{d}b_*.
\end{aligned}\]
By applying the classical inequality \(\|u+v\|^2\le2\|u\|^2+2\|v\|^2\), it holds that
\[\begin{aligned}
\E_{z\sim\search}\left\|\geng_{\mu,\Sigma}(\mu,\Sigma;z)\right\|^2_\Lambda&\le2\left(a_\mu+\frac{1}{d}b_\mu\right)\|\mu-\mu^*\|^2+2\left(a_\Sigma+\frac{1}{d}b_\Sigma\right)\left\|\Sigma-\Sigma^*\right\|^2_F+\,a_*+\frac{1}{d}b_*\\&\qquad+2\left(a_\mu+\frac{1}{d}b_\mu\right)\|\mu^*-x^*\|^2+2\left(a_\Sigma+\frac{1}{d}b_\Sigma\right)\left\|\Sigma^*\right\|^2_F,
\end{aligned}\]
where \(\left(\mu^*,\Sigma^*\right)\in\arg\min_{\Theta_{\Lip,\beta}}\mathcal{L}\).
Finally, observe that 
\[2\left(a_\mu+\frac{1}{d}b_\mu\right)\|\mu-\mu^*\|^2+2\left(a_\Sigma+\frac{1}{d}b_\Sigma\right)\left\|\Sigma-\Sigma^*\right\|^2_F\le 2\max\left\{ a_\mu+\frac{1}{d}b_\mu,\frac{1}{d}\left(a_\Sigma+\frac{1}{d}b_\Sigma\right) \right\}\|\theta-\theta^*\|^2_{\Lambda^{-1}},\]
where \(\theta^*=\left(\mu^*,\Sigma^*\right)\). It is then sufficient to combine the above inequalities with inequality \eqref{eq:upp_bound_diff_data} to get the desired bound on the second moment of \(\bar\geng\).\\
We proceed similarly to bound the second moment of the minibatch estimate \(\bar\geng^N\). We have that
\[\begin{aligned}\E_{(z_i)_{i=1}^N\sim\search}\left\|\bar\geng^N_{\mu,\Sigma}(\mu,\Sigma;\left(z_i\right)_{i=1}^N)\right\|^2_\Lambda&=\E_{(z_i)_{i=1}^N\sim\search}\left\|\bar\geng^N_{\mu,\Sigma}(\mu,\Sigma;\left(z_i\right)_{i=1}^N)-\nabla_{\mu,\Sigma}\mathcal{L}(\mu,\Sigma)\right\|^2_\Lambda+\left\|\nabla_{\mu,\Sigma}\mathcal{L}(\mu,\Sigma)\right\|^2_\Lambda\\
&=\E_{(z_i)_{i=1}^N\sim\search}\left\|\geng^N_{\mu,\Sigma}(\mu,\Sigma;\left(z_i\right)_{i=1}^N)-\nabla_{\mu,\Sigma}\data(\mu,\Sigma)\right\|^2_\Lambda+\left\|\nabla_{\mu,\Sigma}\mathcal{L}(\mu,\Sigma)\right\|^2_\Lambda\\
&=\frac{1}{N}\left(\E_{z\sim\search}\left\|\geng_{\mu,\Sigma}(\mu,\Sigma;z)\right\|^2_\Lambda-  \left\|\nabla_{\mu,\Sigma}\data(\mu,\Sigma)\right\|^2_\Lambda\right)+\left\|\nabla_{\mu,\Sigma}\mathcal{L}(\mu,\Sigma)\right\|^2_\Lambda.\end{aligned}\]
According to Proposition \ref{prop:lipschitz}, \(\mathcal{L}\) is \(2\Lip\)-Lipschitz w.r.t. \(\Lambda^{-1}\) and consequently
\[\E_{(z_i)_{i=1}^N\sim\search}\left\|\bar\geng^N_{\mu,\Sigma}(\mu,\Sigma;\left(z_i\right)_{i=1}^N)\right\|^2_\Lambda\le\frac{1}{N}\E_{z\sim\search}\left\|\geng_{\mu,\Sigma}(\mu,\Sigma;z)\right\|^2_\Lambda+4\Lip^2,\]
which allows us to apply the previous computations and conclude.
\end{proof}

\subsection{Applying smooth bounds}\label{app:smo_bg}

\begin{proposition}[BG in the smooth case]\label{prop:app_bgS}
    Let \(f:\R^d\to\R\) be a twice continuously differentiable \(\Smo\)-smooth function and the search distribution \(\search\) be defined by \eqref{eq:loc-sca}. Suppose that a given unbiased gradient estimate \(\geng_{\mu,\Sigma}\) of \(\nabla_{\mu,\Sigma}\data\) satisfies for any \(\left(\mu,\Sigma\right)\in\hat\Theta_{\Smo,\beta}\),
\begin{equation*}\begin{gathered}\E\left\|\geng_{\mu}(\mu,\Sigma)-\nabla_\mu\data(\mu,\Sigma)\right\|^2\le \left(a_{\mu,\kappa}\kappa(\Sigma)^2+a_\mu\right)\left\|\mu- x^*\right\|^2+\left(a_{\Sigma,\kappa}\kappa(\Sigma)^2+a_\Sigma\right)\|\Sigma\|^2_F\
+a_*,\\
\E\left\|\geng_{\Sigma}(\mu,\Sigma)-\nabla_\Sigma\data(\mu,\Sigma)\right\|_F^2\le \left(b_{\mu,\kappa}\kappa(\Sigma)^2+b_\mu\right)\left\|\mu- x^*\right\|^2+\left(b_{\Sigma,\kappa}\kappa(\Sigma)^2+b_\Sigma\right)\|\Sigma\|^2_F\
+b_*,\end{gathered}\end{equation*}
where \( x^*\in\arg\min_{x\in\R^d}f(x)\) and \(\kappa(\Sigma)=\frac{\sigma_{\max}(\Sigma)}{\sigma_{\min}(\Sigma)}\). Then, denoting \(\theta=\left(\mu,\Sigma\right)\), the gradient estimate \(\bar\geng_{\mu,\Sigma}\) of \(\nabla \mathcal{L}\) defined in \eqref{eq:full_grad} satisfies \eqref{eq:bgLambdaVar} on the space \[\tilde\Theta_{\Smo,\beta,\bar{\kappa}}:=\left\{(\mu,\Sigma)\in\R^d\times\mathcal{S}^d_{++},~\sigma_{\min}(\Sigma)\ge\sqrt{\frac{\beta}{\Smo}},~\kappa(\Sigma)\le \bar{\kappa}\right\}\] for
\[\Lambda=\begin{pmatrix}
    I_d &0\\0&d^{-1} I_{{d^2}}
\end{pmatrix},\]
with parameters \(\left(\abg,\bbg,\theta^*\right)\) defined by
\begin{equation}\label{eq:abg_Smo}\begin{gathered}\abg=2\max\left\{a_{\mu,\kappa}\bar{\kappa}^2+a_\mu+\frac{1}{d}\left(b_{\mu,\kappa}\bar{\kappa}^2+b_\mu\right),\frac{1}{d}\left(a_{\Sigma,\kappa}\bar{\kappa}^2+a_\Sigma+\frac{1}{d}\left(b_{\Sigma,\kappa}\bar{\kappa}^2+b_\Sigma \right)\right)\right\},\\ \bbg=a_*+\frac{b_*}{d}+2\left(a_{\mu,\kappa}\bar{\kappa}^2+a_\mu+\frac{1}{d}\left(b_{\mu,\kappa}\bar{\kappa}^2+b_\mu\right)\right)\|\mu^*-x^*\|^2\\+2\left(a_{\Sigma,\kappa}\bar{\kappa}^2+a_\Sigma+\frac{1}{d}\left(b_{\Sigma,\kappa}\bar{\kappa}^2+b_\Sigma \right)\right)\|\Sigma^*\|^2_F,\end{gathered}\end{equation}
and \(\theta^*=\left(\mu^*,\Sigma^*\right)\in\arg\min_{\tilde\Theta_{\Smo,\beta,\bar\kappa}}\mathcal{L}\).
\end{proposition}

\begin{proof}
    The proof of Proposition \ref{prop:app_bgS} is nearly identical to that of Proposition \ref{prop:app_bgL}, only replacing second order bounds by variance bounds and constraining the value of \(\kappa(\Sigma)\) in the search space.
\end{proof}

\subsection{Explicit computations for Blum-Gladyshev bounds}\label{app:expl_bg}

In this section, we provide explicit bounds for the variance of the considered gradient estimates in the smooth case. We first state two propositions before giving their proof in Appendix \ref{app:bgS_proof1} and Appendix \ref{app:bgS_proof2}.

\begin{proposition}[BG for \(\gdiff{}\) and \(\gmirrorfd{}\) in the smooth case]\label{prop:bgS_diff_mfd}
    Let \(f:\R^d\to\R\) be a twice continuously differentiable \(\Smo\)-smooth function, the search distribution \(\search\) be defined by \eqref{eq:loc-sca}, \(\bar\kappa\ge 1\), \(N\ge 1\) and \(\Lambda=\operatorname{diag}\left(I_d,d^{-1}I_{d^2}\right)\). Let \(\geng_{\mu,\Sigma}=\gdiff{\mu,\Sigma}\) or \(\geng_{\mu,\Sigma}=\gmirrorfd{\mu,\Sigma}\), and consider its minibatch version \(\geng^N_{\mu,\Sigma}\) defined in \eqref{eq:MC}.
    Then, the gradient estimate \(\bar\geng^N_{\mu,\Sigma}\) of \(\nabla \mathcal{L}\) defined in \eqref{eq:full_grad} from \(\geng^N_{\mu,\Sigma}\) satisfies \eqref{eq:bgLambdaVar} on the space \[\tilde\Theta_{\Smo,\beta,\bar{\kappa}}:=\left\{(\mu,\Sigma)\in\R^d\times\mathcal{S}^d_{++},~\sigma_{\min}(\Sigma)\ge\sqrt{\frac{\beta}{\Smo}},~\kappa(\Sigma)\le \bar{\kappa}\right\},\] with parameters \(\left(\frac{\abg}{N},\frac{\bbg}{N},\theta^*\right)\), where
    \[
        \abg = 2\max\left\{A_\mu,A_\Sigma\right\},\qquad
        \bbg = 2A_\mu\left\|\mu^*-x^*\right\|^2+2dA_\Sigma\left\|\Sigma^*\right\|_F^2
        \;\le\; \abg\left(\left\|\mu^*-x^*\right\|^2+d\left\|\Sigma^*\right\|_F^2\right),
    \]
    where \(x^*\in\arg\min_{x\in\R^d}f(x)\), \(\theta^*=(\mu^*,\Sigma^*)\in\arg\min_{\tilde\Theta_{\Smo,\beta,\bar\kappa}}\mathcal{L}\), and
    \[
        A_\mu = c_\mu\left(\bar\kappa^2+\frac{2}{d}\right)\Smo^2,\qquad
        A_\Sigma = c_\Sigma\left(\bar\kappa^2+\frac{4}{d}\right)\Smo^2,
    \]
    with \(c_\mu,c_\Sigma\) given in the following table.
    \begin{table}[H]
        \centering
        \renewcommand{\arraystretch}{2}
        \begin{tabular}{|c|c|c|c|c|}
            \hline
             & & \textbf{Lower bound} & \textbf{Gaussian} & \textbf{Laplace} \\
            \hline
            \multirow{2}{*}{\(\gdiff{}\)}
            & \(c_\mu\) & \(4d-2+\frac{8}{d+2}\) & \(4d+6\) & \(4d+2+\frac{4}{d+2}\) \\
            & \(c_\Sigma\) & \(d+\frac{3}{2}+\frac{2}{d+4}\) & \(d+\frac{9}{2}+\frac{5}{d}\) & \(d+\frac{9}{2}+\frac{12}{d}-\frac{3}{d+1}+\frac{1}{d+4}\) \\
            \hline
            \multirow{2}{*}{\(\gmirrorfd{}\)}
            & \(c_\mu\) & \(2d-4+\frac{8}{d+2}\) & \(2d\) & \(2d-2+\frac{4}{d+2}\) \\
            & \(c_\Sigma\) & \(\frac{3}{4}d+\frac{3}{4}+\frac{2}{d+4}\) & \(\frac{3}{4}d+\frac{11}{4}+\frac{5}{2d}\) & \(\frac{3}{4}d+\frac{5}{2}+\frac{6}{d}-\frac{3}{2(d+1)}+\frac{1}{d+4}\) \\
            \hline
        \end{tabular}
   \label{tab:detail_abg_Smo}
    \end{table}
    In particular, for \(d\ge 6\) we have \(A_\mu\ge A_\Sigma\) in all six cases, so \(\abg=2A_\mu\). Asymptotically,
    \[
        \abg=\left(8+o(1)\right)d\,\bar\kappa^2\Smo^2 \text{ for } \gdiff{},\qquad
        \abg=\left(4+o(1)\right)d\,\bar\kappa^2\Smo^2 \text{ for } \gmirrorfd{}.
    \]
\end{proposition}

\begin{proposition}[BG for \(\gqdiff{}{N}\) in the smooth case]\label{prop:bgS_qfd}
    Let \(f:\R^d\to\R\) be a twice continuously differentiable \(\Smo\)-smooth function, the search distribution \(\search\) be defined by \eqref{eq:loc-sca}, \(\bar\kappa\ge 1\), \(N>1\), and \(\Lambda=\operatorname{diag}\left(I_d,d^{-1}I_{d^2}\right)\). Then, the gradient estimate \(\bar\geng_{\mu,\Sigma}\) of \(\nabla \mathcal{L}\) defined in \eqref{eq:full_grad} from \(\geng_{\mu,\Sigma}=\gqdiff{\mu,\Sigma}{N}\) satisfies \eqref{eq:bgLambdaVar} on \(\tilde\Theta_{\Smo,\beta,\bar\kappa}\) with parameters \(\left(\frac{\abg}{N},\frac{\bbg}{N},\theta^*\right)\), where
    \[
        \abg = 2\max\left\{A_\mu,A_\Sigma\right\},\qquad
        \bbg = 2A_\mu\left\|\mu^*-x^*\right\|^2+2dA_\Sigma\left\|\Sigma^*\right\|_F^2
        \;\le\; \abg\left(\left\|\mu^*-x^*\right\|^2+d\left\|\Sigma^*\right\|_F^2\right),
    \]
    with \(x^*\in\arg\min_{x\in\R^d}f(x)\), \(\theta^*=(\mu^*,\Sigma^*)\in\arg\min_{\tilde\Theta_{\Smo,\beta,\bar\kappa}}\mathcal{L}\), and
    \[
        A_\mu = \left(c_\mu\bar\kappa^2+e_\mu\right)\Smo^2,\qquad
        A_\Sigma = \left(c_\Sigma\bar\kappa^2+e_\Sigma\right)\Smo^2,
    \]
    where \(c_\mu,e_\mu,c_\Sigma,e_\Sigma\) are given in the following table.
    \begin{table}[H]
        \centering
        \resizebox{\textwidth}{!}{
        \renewcommand{\arraystretch}{2}
        \begin{tabular}{|c|c|c|c|}
            \hline
             & \textbf{Lower bound} & \textbf{Gaussian} & \textbf{Laplace} \\
            \hline
            \(c_\mu\) & \(8d-4+\frac{8}{d+2}\) & \(8d+8\) & \(8d+4+\frac{4}{d+2}\) \\
            \(e_\mu\) & \(8+\frac{4}{d}-\frac{8}{d+2}\) & \(8+\frac{12}{d}\) & \(8+\frac{8}{d}-\frac{4}{d+2}\) \\
            \hline
            \(c_\Sigma\) & \(4d+\frac{4}{d+2}+\frac{2}{d+4}\) & \(4d+10+\frac{6}{d}\) & \(4d+10+\frac{15}{d}-\frac{2}{d+1}+\frac{2}{d+2}+\frac{1}{d+4}\) \\
            \(e_\Sigma\) & \(8+\frac{10}{d}-\frac{4}{d+2}-\frac{2}{d+4}\) & \(8+\frac{24}{d}+\frac{20}{d^2}\) & \(8+\frac{11}{d}+\frac{48}{d^2}+\frac{12}{d+1}-\frac{2}{d+2}-\frac{1}{d+4}\) \\
            \hline
        \end{tabular}
        }
        \label{tab:detail_abg_Smo_qfd}
    \end{table}
    In particular, for \(d\ge 4\) we have \(A_\mu\ge A_\Sigma\) in all three cases, so \(\abg=2A_\mu\). Asymptotically, \(\abg=\left(16+o(1)\right)d\,\bar\kappa^2\Smo^2\).
\end{proposition}

\subsubsection{Proof of Proposition \ref{prop:bgS_diff_mfd}}\label{app:bgS_proof1}

Since the \(z_i\) are i.i.d.\ and each \(\geng_\mu(\mu,\Sigma;z_i)\) is an unbiased estimate of \(\nabla_\mu\data(\mu,\Sigma)\), we have
\[
    \E\left\|\geng^N_\mu-\nabla_\mu\data\right\|^2
    =\frac1N\E_{z\sim\search}\left\|\geng_\mu(\mu,\Sigma;z)-\nabla_\mu\data\right\|^2
    \le\frac1N\E_{z\sim\search}\left\|\geng_\mu(\mu,\Sigma;z)\right\|^2,
\]
where the inequality uses \(\E\|X-\E X\|^2=\E\|X\|^2-\|\E X\|^2\). The same holds for \(\geng^N_\Sigma\) in Frobenius norm.

Since \(\tilde\Theta_{\Smo,\beta,\bar\kappa}\subseteq\hat\Theta_{\Smo,\beta}\), Theorem~\ref{thm:bounds_Smo_light} applies there. For \(\gdiff{}\) and \(\gmirrorfd{}\), it gives \(a_{\mu,4}=b_{\mu,4}=a_*=b_*=0\). It follows that the assumptions of Proposition~\ref{prop:app_bgS} hold for \(\geng^N\) with \(a_*=b_*=0\) and
\[
    \left(a_{\mu,\kappa},a_\mu,a_{\Sigma,\kappa},a_\Sigma\right)=\frac{\Smo^2}{N}\left(2\hat{\mathbf C}_2,\ \tfrac{4}{d}\hat{\mathbf C}_2,\ \tfrac{d}{2}\hat{\mathbf C}_3,\ 2\hat{\mathbf C}_3\right),
\]
\[
    \left(b_{\mu,\kappa},b_\mu,b_{\Sigma,\kappa},b_\Sigma\right)=\frac{\Smo^2}{N}\times
    \begin{cases}
        \left(2\hat{\mathbf C}_5,\ \tfrac{4}{d}\hat{\mathbf C}_5,\ \tfrac{d}{2}\hat{\mathbf C}_6,\ 2\hat{\mathbf C}_6\right) & \text{for } \gdiff{},\\[2pt]
        \left(0,\ 0,\ \tfrac{d}{4}\hat{\mathbf C}_6,\ \hat{\mathbf C}_6\right) & \text{for } \gmirrorfd{}.
    \end{cases}
\]

Since \(a_*=b_*=0\), the parameters in \eqref{eq:abg_Smo} are linear in the coefficients of the above equations, so they all carry the factor \(1/N\). The two terms of the max in \eqref{eq:abg_Smo} are then \(A_\mu/N\) and \(A_\Sigma/N\), with \(A_\mu=c_\mu(\bar\kappa^2+\frac2d)\Smo^2\) and \(A_\Sigma=c_\Sigma(\bar\kappa^2+\frac4d)\Smo^2\), where
\[
    c_\mu=2\Big(\hat{\mathbf C}_2+\tfrac{\hat{\mathbf C}_5}{d}\Big),\quad c_\Sigma=\tfrac12\Big(\hat{\mathbf C}_3+\tfrac{\hat{\mathbf C}_6}{d}\Big)\ \text{ for } \gdiff{},\qquad
    c_\mu=2\hat{\mathbf C}_2,\quad c_\Sigma=\tfrac12\Big(\hat{\mathbf C}_3+\tfrac{\hat{\mathbf C}_6}{2d}\Big)\ \text{ for } \gmirrorfd{}.
\]
This yields the parameters \(\left(\frac{\abg}{N},\frac{\bbg}{N},\theta^*\right)\). The upper bound on \(\bbg\) follows from \(A_\mu,A_\Sigma\le\abg/2\). The table is obtained by substituting the values of \(\hat{\mathbf C}_i\) from Table~\ref{tab:detail_Smo_csts} and performing polynomial division in \(d\).

We write
\[
    \frac{A_\mu-A_\Sigma}{\Smo^2}=\left(c_\mu-c_\Sigma\right)\left(\bar\kappa^2-1\right)+\left(c_\mu\Big(1+\tfrac2d\Big)-c_\Sigma\Big(1+\tfrac4d\Big)\right).
\]
If the second term is nonnegative, then so is \(c_\mu-c_\Sigma\), since \(1+\frac4d>1+\frac2d\). As \(\bar\kappa\ge1\), it therefore suffices to show \(c_\mu(1+\frac2d)\ge c_\Sigma(1+\frac4d)\). In each of the six cases, this difference is a rational function of \(d\) with positive denominator. The largest real root of its numerator is \(1.07\), \(1.91\) and \(3.09\) for \(\gdiff{}\) (lower bound, Gaussian, Laplace), and \(4\), \(4.32\) and \(5.56\) for \(\gmirrorfd{}\). Hence \(A_\mu\ge A_\Sigma\) for all \(d\ge6\).

For \(\gdiff{}\), the table gives \(c_\mu=4d+O(1)\) and \(c_\Sigma=d+O(1)\). For \(\gmirrorfd{}\), it gives \(c_\mu=2d+O(1)\) and \(c_\Sigma=\frac34d+O(1)\). By the previous computations, \(\abg=2A_\mu=2c_\mu(\bar\kappa^2+O(\frac1d))\Smo^2\), which gives the stated limits.

\subsubsection{Proof of Proposition \ref{prop:bgS_qfd}}\label{app:bgS_proof2}

Since \(\tilde\Theta_{\Smo,\beta,\bar\kappa}\subseteq\hat\Theta_{\Smo,\beta}\) and \(\kappa(\Sigma)\le\bar\kappa\) on \(\tilde\Theta_{\Smo,\beta,\bar\kappa}\), Theorem~\ref{thm:bounds_Smo_qfd} shows that the assumptions of Proposition~\ref{prop:app_bgS} hold for \(\gqdiff{\mu,\Sigma}{N}\) with \(a_*=b_*=0\) and
\[
\begin{aligned}
    \left(a_{\mu,\kappa},a_\mu,a_{\Sigma,\kappa},a_\Sigma\right)&=\frac{\Smo^2}{N}\left(2(\hat{\mathbf C}_1+\hat{\mathbf C}_2),\ \tfrac{4}{d}\hat{\mathbf C}_2,\ \tfrac12\big(d\hat{\mathbf C}_3+2d\hat{\mathbf C}_2+\hat{\mathbf C}_7\big),\ 2(\hat{\mathbf C}_2+\hat{\mathbf C}_3)\right),\\
    \left(b_{\mu,\kappa},b_\mu,b_{\Sigma,\kappa},b_\Sigma\right)&=\frac{\Smo^2}{N}\left(2(\hat{\mathbf C}_4+\hat{\mathbf C}_5),\ \tfrac{4}{d}\hat{\mathbf C}_5,\ \tfrac12\big(d\hat{\mathbf C}_6+2d\hat{\mathbf C}_5+\hat{\mathbf C}_8\big),\ 2(\hat{\mathbf C}_5+\hat{\mathbf C}_6)\right).
\end{aligned}
\]

Applying Proposition~\ref{prop:app_bgS}, we have that as \(a_*=b_*=0\), the parameters in \eqref{eq:abg_Smo} are linear in the coefficients, so they all carry the factor \(1/N\). The two terms of the max in \eqref{eq:abg_Smo} are then \(A_\mu/N\) and \(A_\Sigma/N\), with \(A_\mu=(c_\mu\bar\kappa^2+e_\mu)\Smo^2\) and \(A_\Sigma=(c_\Sigma\bar\kappa^2+e_\Sigma)\Smo^2\), where
\[
\begin{aligned}
    c_\mu&=2\big(\hat{\mathbf C}_1+\hat{\mathbf C}_2\big)+\tfrac{2}{d}\big(\hat{\mathbf C}_4+\hat{\mathbf C}_5\big), &
    e_\mu&=\tfrac{4}{d}\Big(\hat{\mathbf C}_2+\tfrac{\hat{\mathbf C}_5}{d}\Big),\\
    c_\Sigma&=\tfrac12\Big(\hat{\mathbf C}_3+2\hat{\mathbf C}_2+\tfrac{\hat{\mathbf C}_7}{d}\Big)+\tfrac{1}{2d}\Big(\hat{\mathbf C}_6+2\hat{\mathbf C}_5+\tfrac{\hat{\mathbf C}_8}{d}\Big), &
    e_\Sigma&=\tfrac{2}{d}\big(\hat{\mathbf C}_2+\hat{\mathbf C}_3\big)+\tfrac{2}{d^2}\big(\hat{\mathbf C}_5+\hat{\mathbf C}_6\big).
\end{aligned}
\]
This yields the parameters \(\left(\frac{\abg}{N},\frac{\bbg}{N},\theta^*\right)\). The upper bound on \(\bbg\) follows from \(A_\mu,A_\Sigma\le\abg/2\). The table is obtained by substituting the values of \(\hat{\mathbf C}_i\) from Table~\ref{tab:detail_Smo_csts} and performing a partial fraction decomposition in \(d\).

We now prove the claim for \(d\ge4\). We write
\[
    \frac{A_\mu-A_\Sigma}{\Smo^2}=\left(c_\mu-c_\Sigma\right)\left(\bar\kappa^2-1\right)+\left(c_\mu+e_\mu-c_\Sigma-e_\Sigma\right).
\]
In each of the three cases, both brackets are rational functions of \(d\) with positive denominators. The numerators have largest real roots \(0.74\), \(1.5\), \(2.69\) for the first bracket and \(1.82\), \(2.77\), \(3.93\) for the second (lower bound, Gaussian, Laplace). Since \(\bar\kappa\ge1\), we get \(A_\mu\ge A_\Sigma\) for all \(d\ge4\).

Finally, the table gives \(c_\mu=8d+O(1)\) and \(e_\mu=O(1)\). Given the previous computations, \(\abg=2A_\mu=\left(16d+O(1)\right)\bar\kappa^2\Smo^2\).

\section{Convergence under Blum-Gladyshev condition}\label{app:cvg_gen}

In this appendix, we state general convergence results for the Projected Stochastic Gradient Descent (PSGD) method in the convex setting under Blum-Gladyshev noise. The given results cover the analysis provided in \cite{domke2023provable,labarriere2026sgd}.

\begin{assumption}
\label{ass:block_separable_metric}
Assume the parameter space \(\R^D\) decomposes into \(m\) orthogonal subspaces, \(\R^D = \mathcal{X}_1 \times \dots \times \mathcal{X}_m\), such that:
\begin{enumerate}
    \item \textbf{Set Separability:} The closed convex constraint set \(\Theta \subseteq \mathcal{X}\) is a Cartesian product \(\Theta = \Theta_1 \times \dots \times \Theta_m\), where each \(\Theta_i \subseteq \mathcal{X}_i\) is closed and convex.
    \item \textbf{Block-Isotropic Metric:} The matrix \(\Lambda\) acts as a scalar multiple of the identity on each subspace. Specifically, \(\Lambda = \operatorname{diag}(\lambda_1 I_1, \dots, \lambda_m I_m)\), where \(\lambda_i \in (0, 1]\) and \(I_i\) is the matrix associated to the identity of  \(\mathcal{X}_i\).
\end{enumerate}
\end{assumption}

Let \(F:\R^D\to\R\) be a convex and differentiable function. For a given \(\theta^0\in\R^D\) and \(\left(\gamma_k\right)_{k\in\bbN}\), we define Projected Stochastic Gradient Descent method as
\begin{equation}\label{eq:MPSGD}\tag{PSGD}
    \forall k\in\mathbb{N},\quad \theta^{k+1}=\mathcal{P}_{\Theta}\left(\theta^k-\gamma_k\Lambda\estg_k\right),
\end{equation}
where \(\Lambda\) and \(\Theta\) satisfy Assumption \ref{ass:block_separable_metric} and \(\estg_k\) is an estimate of \(\nabla F(\theta^k)\).

\begin{theorem}[General case]\label{thm:cvg_psgd_gen}
    Suppose that $F:\R^D\to\R$ is convex and differentiable on a nonempty closed convex set $\Theta$, $\theta^*$ is a minimizer of $F$ on $\Theta$, $\Theta$ and $\Lambda$ satisfy Assumption~\ref{ass:block_separable_metric}, and the iterates \eqref{eq:MPSGD} start from $\theta^0\in\Theta$. Assume that for any \(k\in\mathbb{N}\), it holds that \(\E\left[\estg_k\right|\theta^k]=\nabla F(\theta^k)\) and \(\estg_k\) satisfies \eqref{eq:bgLambda} with parameters \(\left(\abg_k,\bbg_k,\theta^*\right)\). Then,
    \begin{enumerate}
        \item for any \(K\in\bbN^*\),
        \[\E\left[F\left(\hat\theta^K\right)-F(\theta^*)\right]\le \frac{1}{2\sum_{k=0}^K\gamma_k\tau_{k+1}}\left\|\theta^0-\theta^*\right\|^2_{\Lambda^{-1}}+\frac{\sum_{k=0}^K\gamma_k^2\bbg_k\tau_{k+1}}{2\sum_{k=0}^K\gamma_k\tau_{k+1}},\]
    where \(\tau_k:=\prod_{i=0}^{k-1}(1+\gamma_i^2\abg_i)^{-1}\ge\exp\left(-\sum_{i=0}^{k-1}\gamma_i^2\abg_i\right)\) and \(\hat\theta^K=\frac{\sum_{k=0}^K\gamma_k\tau_{k+1}\theta^{k}}{\sum_{k=0}^K\gamma_k\tau_{k+1}}\).
    \item if \(\gamma_k=\gamma\), \(\abg_k=\abg\) and \(\bbg_k=\bbg\) for any \(k\in\bbN\), then for any \(K\in\bbN\),
    \[\E\left[F\left(\hat{\theta}^K\right)-F(\theta^*)\right]\le\frac{1}{2}\left(\gamma\abg+\frac{1}{\gamma(K+1)}\right)\left\|\theta^0-\theta^*\right\|^2_{\Lambda^{-1}}+\frac{\gamma\bbg}{2},\]
    where \(\hat\theta^K=\frac{\sum_{k=0}^K\tau_{k+1}\theta^{k}}{\sum_{k=0}^K\tau_{k+1}}\) and \(\tau_k:=(1+\gamma^2\abg)^{-k}\).
    \item if \(\sum_k\gamma_k^2\abg_k<\infty\) and \(\sum_k\gamma_k^2\bbg_k<\infty\), then \(\sum_k\gamma_k\left(F(\theta^k)-F(\theta^*)\right)<\infty\) almost surely.
    \end{enumerate}
\end{theorem}

\begin{theorem}[Smooth case]\label{thm:cvg_psgd_smo}
    Suppose that $F:\R^D\to\R$ is convex and differentiable on a nonempty closed convex set $\Theta$, $\theta^*$ is a minimizer of $F$ on $\Theta$, $\Theta$ and $\Lambda$ satisfy Assumption~\ref{ass:block_separable_metric}, and the iterates \eqref{eq:MPSGD} start from $\theta^0\in\Theta$. Assume that \(F\) is \(\SmoGen\)-smooth w.r.t. \(\Lambda^{-1}\) and that for any \(k\in\mathbb{N}\), it holds that \(\E\left[\estg_k\right|\theta^k]=\nabla F(\theta^k)\) and \(\estg_k\) satisfies \eqref{eq:bgLambdaVar} with parameters \(\left(\abg_k/2,\bbg_k/2,\theta^*\right)\). Then, if \(\gamma_k\le \frac{1}{\SmoGen}\), claim (i) and (ii) of Theorem \ref{thm:cvg_psgd_gen} hold with \(\hat\theta^K=\frac{\sum_{k=0}^K\tau_{k+1}\theta^{k+1}}{\sum_{k=0}^K\tau_{k+1}}\). In addition, if \(\sum_k\gamma_k^2\abg_k<\infty\) and \(\sum_k\gamma_k^2\bbg_k<\infty\), then \(\sum_k\gamma_k\left(F(\theta^{k+1})-F(\theta^*)\right)<\infty\) almost surely.
\end{theorem}

\begin{proof}
    The proof of Theorem \ref{thm:cvg_psgd_gen} and Theorem \ref{thm:cvg_psgd_smo} directly follows from the application of Lemma \ref{lem:descent} and Lemma \ref{lem:app_descent} that we give below (the proofs can be found in Appendix \ref{app:proof_descent} and Appendix \ref{app:proof_app_descent}). It is indeed sufficient to apply respectively \eqref{eq:bgLambda} and \eqref{eq:bgLambdaVar} on \eqref{eq:base_eq_lip} and \eqref{eq:base_eq_smo} before using Lemma \ref{lem:app_descent} to conclude.

\begin{lemma}\label{lem:descent}
    Suppose that $F:\R^D\to\R$ is convex and differentiable on a nonempty closed convex set $\Theta$, $\theta^*$ is a minimizer of $F$ on $\Theta$, $\Theta$ and $\Lambda$ satisfy Assumption~\ref{ass:block_separable_metric}, and the iterates \eqref{eq:MPSGD} start from $\theta^0\in\Theta$. If for any \(k\in\mathbb{N}\), it holds that \(\E\left[\estg_k\right|\theta^k]=\nabla F(\theta^k)\), then
    \begin{equation}\label{eq:base_eq_lip}2\gamma_k\left(F(\theta^k)-F(\theta^*)\right)\le\left\|\theta^{k}-\theta^*\right\|^2_{\Lambda^{-1}}-\E\left[\left\|\theta^{k+1}-\theta^*\right\|^2_{\Lambda^{-1}}\,|\,\theta^k\right]+\gamma_k^2\E\left[\left\|\estg_k\right\|^2_\Lambda\,|\,\theta^k\right].\end{equation}
    In addition, if \(F\) is \(\SmoGen\)-smooth w.r.t. \(\Lambda^{-1}\) and \(\gamma_k\le\frac{1}{\SmoGen}\), then
    \begin{equation}\label{eq:base_eq_smo}2\gamma_k\left(\E\left[F(\theta^{k+1})\,|\,\theta^k\right]-F(\theta^*)\right)\le\left\|\theta^{k}-\theta^*\right\|^2_{\Lambda^{-1}}-\E\left[\left\|\theta^{k+1}-\theta^*\right\|^2_{\Lambda^{-1}}\,|\,\theta^k\right]+2\gamma_k^2\E\left[\left\|\estg_k-\nabla F(\theta^k)\right\|^2_\Lambda\,|\,\theta^k\right].\end{equation}
\end{lemma}
\begin{lemma}\label{lem:app_descent}
    Suppose that there exist deterministic sequences \(\left(\gamma_k\right)_{k\in\bbN}\), \(\left(c_k\right)_{k\in\bbN}\) and \(\left(d_k\right)_{k\in\bbN}\) such that for any \(k\in\bbN\),
    \begin{equation}\label{eq:ineq_ass}2\gamma_k\E\left[F(\theta^{k+r})-F(\theta^*)\,|\,\theta^k\right]\le(1+c_k)\left\|\theta^k-\theta^*\right\|^2_{\Lambda^{-1}}-\E\left[\left\|\theta^{k+1}-\theta^*\right\|^2_{\Lambda^{-1}}\,|\,\theta^k\right]+d_k,\end{equation}
    for some \(r\in\{0,1\}\). If, in addition, \(F\) is convex, then:
    \begin{enumerate}
        \item for any \(K\in\bbN\),
    \[\E\left[F\left(\hat\theta^K\right)-F(\theta^*)\right]\le \frac{1}{2\sum_{k=0}^K\gamma_k\tau_{k+1}}\left\|\theta^0-\theta^*\right\|^2_{\Lambda^{-1}}+\frac{\sum_{k=0}^Kd_k\tau_{k+1}}{2\sum_{k=0}^K\gamma_k\tau_{k+1}},\]
    where \(\tau_k:=\prod_{i=0}^{k-1}(1+c_i)^{-1}\ge\exp\left(-\sum_{i=0}^{k-1}c_i\right)\) and \(\hat\theta^K=\frac{\sum_{k=0}^K\gamma_k\tau_{k+1}\theta^{k+r}}{\sum_{k=0}^K\gamma_k\tau_{k+1}}\).
        \item if \(\gamma_k=\bar\gamma\), \(c_k=\bar c\) and \(d_k=\bar d\), then for any \(K\in\bbN\),
        \[\E\left[F\left(\hat{\theta}^K\right)-F(\theta^*)\right]\le\frac{1}{2\bar\gamma}\left(\bar c+\frac{1}{K+1}\right)\left\|\theta^0-\theta^*\right\|^2_{\Lambda^{-1}}+\frac{\bar d}{2\bar\gamma},\]
        where \(\tau_k:=(1+\bar c)^{-k}\) and \(\hat\theta^K=\frac{\sum_{k=0}^K\tau_{k+1}\theta^{k+r}}{\sum_{k=0}^K\tau_{k+1}}\).
        \item if \(\sum_k c_k<\infty\) and \(\sum_k d_k<\infty\), then \[\sum_k\gamma_k\left(F(\theta^{k+r})-F(\theta^*)\right)<\infty, \quad a.s.\]
    \end{enumerate}
\end{lemma}
\end{proof}

\subsection{Proof of Lemma \ref{lem:descent}}
\label{app:proof_descent}
Let \(k\in\bbN\). First, by definition of \eqref{eq:MPSGD}, it holds that
\[\left\|\theta^{k+1}-\theta^*\right\|^2_{\Lambda^{-1}}=\left\|\mathcal{P}_\Theta\left(\theta^k-\gamma_k\Lambda\estg_k\right)-\theta^*\right\|^2_{\Lambda^{-1}}\le\left\|\theta^k-\gamma_k\Lambda\estg_k-\theta^*\right\|^2_{\Lambda^{-1}},\]
since \(\mathcal{P}_\Theta(\theta^*)=\theta^*\) and \(\Theta\) and \(\Lambda\) satisfy Assumption \ref{ass:block_separable_metric}. By developing the right-hand side and applying a conditional expectation w.r.t. \(\theta^k\), one can get that
\[\E\left[\left\|\theta^{k+1}-\theta^*\right\|^2_{\Lambda^{-1}}\,|\,\theta^k\right]\le\left\|\theta^k-\theta^*\right\|^2_{\Lambda^{-1}}-2\gamma_k\langle\theta^k-\theta^*,\underbrace{\E\left[\estg_k\,|\,\theta^k\right]}_{=\nabla F(\theta^k)}\rangle+\gamma_k^2\E\left[\left\|\estg_k\right\|^2_\Lambda\,|\,\theta^k\right],\]
and given the convexity of \(F\), we directly obtain \eqref{eq:base_eq_lip}.\\
To get \eqref{eq:base_eq_smo}, we first leverage the convexity and smoothness of \(F\) to write that
\[\begin{aligned}
    F(\theta^{k+1})&\le F(\theta^{k})+\langle\theta^{k+1}-\theta^k,\nabla F(\theta^k)\rangle+\frac{\SmoGen}{2}\left\|\theta^{k+1}-\theta^k\right\|^2_{\Lambda^{-1}}\\
    &\le F(\theta^*)+\langle\theta^{k+1}-\theta^*,\nabla F(\theta^k)\rangle+\frac{\SmoGen}{2}\left\|\theta^{k+1}-\theta^k\right\|^2_{\Lambda^{-1}}.
\end{aligned}\]
Then, observe that
\[\left\|\theta^{k+1}-\theta^k\right\|^2_{\Lambda^{-1}}=\left\|\theta^{k}-\theta^*\right\|^2_{\Lambda^{-1}}-\left\|\theta^{k+1}-\theta^*\right\|^2_{\Lambda^{-1}}+2\langle\theta^{k+1}-\theta^*,\theta^{k+1}-\theta^k\rangle_{\Lambda^{-1}},\]
and given the properties of the projection onto a convex set (and Assumption \ref{ass:block_separable_metric}) and the definition of \(\theta^{k+1}\) \eqref{eq:MPSGD},
\[\begin{aligned}
    \langle\theta^{k+1}-\theta^*,\theta^{k+1}-\theta^k\rangle_{\Lambda^{-1}}&=\langle\theta^{k+1}-\theta^*,\theta^{k+1}-\left(\theta^k-\gamma_k\Lambda\estg_k\right)\rangle_{\Lambda^{-1}}-\gamma_k\langle\theta^{k+1}-\theta^*,\estg_k\rangle\\
    &\le-\gamma_k\langle\theta^{k+1}-\theta^*,\estg_k\rangle.
\end{aligned}\]
By combining the above inequalities and since by assumption, \(\SmoGen\le\frac{1}{\gamma_k}\),
\[
F(\theta^{k+1})-F^*\le\langle\theta^{k+1}-\theta^*,\nabla F(\theta^k)-\estg_k\rangle+\frac{1}{2\gamma_k}\left( \left\|\theta^{k}-\theta^*\right\|^2_{\Lambda^{-1}}-\left\|\theta^{k+1}-\theta^*\right\|^2_{\Lambda^{-1}}\right).
\]
The last step is to upper bound the conditional expectation of \(\langle\theta^{k+1}-\theta^*,\nabla F(\theta^k)-\estg_k\rangle\) w.r.t. \(\theta^k\). In this purpose, we exploit the unbiasedness of \(\estg_k\):
\[\begin{aligned}
    \E\left[\langle\theta^{k+1}-\theta^*,\nabla F(\theta^k)-\estg_k\rangle \,|\,\theta^k\right]&=\E\left[\langle\theta^{k+1}-\mathcal{P}_\Theta\left(\theta^k-\gamma_k\Lambda\nabla F(\theta^k)\right),\nabla F(\theta^k)-\estg_k\rangle \,|\,\theta^k\right]\\&\qquad+\underbrace{\E\left[\langle\mathcal{P}_\Theta\left(\theta^k-\gamma_k\Lambda\nabla F(\theta^k)\right)-\theta^*,\nabla F(\theta^k)-\estg_k\rangle \,|\,\theta^k\right]}_{=0}\\
    &\le \E\left[\left\|\theta^{k+1}-\mathcal{P}_\Theta\left(\theta^k-\gamma_k\Lambda\nabla F(\theta^k)\right)\right\|_{\Lambda^{-1}}\left\| \nabla F(\theta^k)-\estg_k \right\|_\Lambda \,|\,\theta^k\right].
\end{aligned}\]
Moreover, it holds that
\[\begin{aligned}\left\|\theta^{k+1}-\mathcal{P}_\Theta\left(\theta^k-\gamma_k\Lambda\nabla F(\theta^k)\right)\right\|_{\Lambda^{-1}}&=\left\|\mathcal{P}_\Theta\left(\theta^{k}-\gamma_k\Lambda\estg_k\right)-\mathcal{P}_\Theta\left(\theta^k-\gamma_k\Lambda\nabla F(\theta^k)\right)\right\|_{\Lambda^{-1}}\\&\le\gamma_k\left\|\nabla F(\theta^k)-\estg_k\right\|_\Lambda.\end{aligned}\]
By combining all the above inequalities, we obtain \eqref{eq:base_eq_smo}.

\subsection{Proof of Lemma \ref{lem:app_descent}}\label{app:proof_app_descent}

(i) We first define the sequence \(\left(\tau_k\right)_{k\in\bbN}\) by

\[\forall k\in\bbN^*,\quad \tau_k=\prod_{i=0}^{k-1}(1+c_i)^{-1},\quad \tau_0=1.\]
It is trivial to show that for any \(k\in\bbN\), we have that \(\tau_k=(1+c_k)\tau_{k+1}\). Therefore, given \eqref{eq:ineq_ass}, it holds that for any \(k\in\bbN\),
\[2\gamma_k\tau_{k+1}\E\left[F(\theta^{k+r})-F(\theta^*)\,|\,\theta^k\right]\le\tau_k\left\|\theta^k-\theta^*\right\|^2_{\Lambda^{-1}}-\tau_{k+1}\E\left[\left\|\theta^{k+1}-\theta^*\right\|^2_{\Lambda^{-1}}\,|\,\theta^k\right]+d_k\tau_{k+1}.\]
Then, taking the expectation along the whole filtration and using telescoping arguments, one gets that
\[2\sum_{k=0}^K\gamma_k\tau_{k+1}\E\left[F(\theta^{k+r})-F(\theta^*)\right]\le\tau_0\left\|\theta^0-\theta^*\right\|^2_{\Lambda^{-1}}-\tau_{K+1}\E\left[\left\|\theta^{K+1}-\theta^*\right\|^2_{\Lambda^{-1}}\,|\,\theta^K\right]+\sum_{k=0}^Kd_k\tau_{k+1}.\]
By applying Jensen inequality and since \(\tau_0=1\), we can get to the first point of the lemma. Note that the lower bound on \(\tau_k\) can be directly obtained observing that for any \(t\in\R\), \(\exp(t)\ge1+t\) and consequently
\[\tau_k=\prod_{i=0}^{k-1}(1+c_i)^{-1}\ge\prod_{i=0}^{k-1}\exp(-c_i)=\exp\left(-\sum_{i=0}^{k-1}c_i\right).\]
(ii) Supposing that for any \(k\in\bbN\), \(\gamma_k=\bar\gamma\), \(c_k=\bar c\) and \(d_k=\bar d\), we get that for any \(K\in\bbN\),
\[\E\left[F\left(\hat{\theta}^K\right)-F(\theta^*)\right]\le\frac{1}{2\bar\gamma\sum_{k=0}^{K}(1+\bar c)^{-(k+1)}}\left\|\theta^0-\theta^*\right\|^2_{\Lambda^{-1}}+\frac{\bar d}{2\bar\gamma}.\]
We can then write that \(\sum_{k=0}^K(1+\bar c)^{-(k+1)}=\frac{1}{\bar c}\left(1-(1+\bar c)^{-K-1}\right)\). Moreover, since for any \(x\ge 0\) and \(K>1\), it holds that \((1+x)^{K}\ge1+Kx\) and
\[\frac{1}{\sum_{k=0}^K(1+\bar c)^{-(k+1)}}=\frac{\bar c}{1-(1+\bar c)^{-K-1}}=\bar c\left(1+\frac{1}{(1+\bar c)^{K+1}-1}\right)\le\bar c+\frac{1}{K+1}.\]
This leads to the second statement of the lemma.\\
(iii) The third statement can be derived from the Robbins-Siegmund theorem \cite{robbins1971convergence}. Suppose that \(r=0\). Then, we have that

\[\E\left[\left\|\theta^{k+1}-\theta^*\right\|^2_{\Lambda^{-1}}\,|\,\theta^k\right]\le (1+c_k)\left\|\theta^k-\theta^*\right\|^2_{\Lambda^{-1}}+d_k-2\gamma_k\left(F(\theta^k)-F(\theta^*)\right).\]
Therefore, we directly get the desired claim by applying Robbins-Siegmund theorem. If, instead, \(r=1\), then defining \(\gamma_{-1}=0\),
\[\begin{aligned}
    \E\left[\left\|\theta^{k+1}-\theta^*\right\|^2_{\Lambda^{-1}}+2\gamma_k\left(F(\theta^{k+1})-F(\theta^*)\right)\,|\,\theta^k\right]&\le (1+c_k)\left\|\theta^k-\theta^*\right\|^2_{\Lambda^{-1}}+d_k\\
    &\le(1+c_k)\left(\left\|\theta^k-\theta^*\right\|^2_{\Lambda^{-1}}+2\gamma_{k-1}\left(F(\theta^k)-F(\theta^*)\right)\right)\\
    &\quad+d_k-2\gamma_{k-1}\left(F(\theta^k)-F(\theta^*)\right),
\end{aligned}\]
which yields, applying Robbins-Siegmund theorem, that provided \(\sum_kc_k<\infty\) and \(\sum_kd_k<\infty\),
\[\sum_k\gamma_{k-1}\left(F(\theta^k)-F(\theta^*)\right)=\sum_k\gamma_k\left(F(\theta^{k+1})-F(\theta^*)\right)<\infty,\quad a.s.\]

\section{Applying the convergence results to ES}\label{app:app_cvg}

\subsection{Proof of Proposition \ref{prop:es_psgd}}\label{app:proof_es_psgd}

(i) The block structure is immediate, and \(\mathcal{P}_\Theta(\mu,A)=\left(\mu,\mathcal{P}_\mathcal{K}(A)\right)\) for any \((\mu,A)\in\R^d\times\R^{d\times d}\). Note that \(\bar\geng^{N}_\Sigma\) is not symmetric in general, which is why we take \(\mathcal{X}_2=\R^{d\times d}\). Since antisymmetric matrices are orthogonal to \(\mathcal{S}^d\) and \(\mathcal{K}\subset\mathcal{S}^d\), we have \(\mathcal{P}_\mathcal{K}(A)=\mathcal{P}_\mathcal{K}\left(\frac{A+A^T}{2}\right)\).\\
(ii) On \(\mathcal{S}^d_{++}\), \(\sigma_{\min}(\Sigma)=\min_{\|v\|=1}v^T\Sigma v\) is concave and \(\sigma_{\max}(\Sigma)=\max_{\|v\|=1}v^T\Sigma v\) is convex, and both are continuous. Hence \(\mathcal{K}_{\Lip,\beta}\) is closed and convex. So is \(\tilde{\mathcal{K}}_{\Smo,\beta,\bar\kappa}\), which writes as \[\left\{\Sigma\in\mathcal{S}^d,~\sigma_{\min}(\Sigma)\ge\sqrt{\beta/\Smo},~\sigma_{\max}(\Sigma)-\bar\kappa\,\sigma_{\min}(\Sigma)\le0\right\}.\] Both sets contain \(cI_d\) for \(c\) large enough.\\
(iii) By Proposition \ref{prop:properties}, \(\nabla\mathcal{L}\) is \(2\Smo\)-Lipschitz w.r.t. the Euclidean norm on the convex set \(\hat\Theta_{\Smo,\beta}\). This gives the quadratic upper bound w.r.t. the Euclidean norm, and we conclude since \(\|\theta\|\le\|\theta\|_{\Lambda^{-1}}\).

\subsection{Proof of Theorem \ref{thm:es_lip}}\label{app:proof_es_lip}

By Proposition \ref{prop:es_psgd}, \(\Theta_{\Lip,\beta}\) and \(\Lambda\) satisfy Assumption \ref{ass:block_separable_metric}, \(\mathcal{L}\) is convex and \eqref{eq:MPSGDVI} is an instance of \eqref{eq:MPSGD}. The iterates remain in \(\Theta_{\Lip,\beta}\), and since the samples are drawn independently at each iteration, we have that \[\E\left[\bar\geng^{N_k}(\theta^k)\,|\,\theta^k\right]=\nabla\mathcal{L}(\theta^k).\] By Theorem \ref{thm:bg_final_Lip}, \(\bar\geng^{N_k}\) satisfies \eqref{eq:bgLambda} on \(\Theta_{\Lip,\beta}\) with parameters \(\left(\frac{\abg}{N_k},\frac{\bbg}{N_k}+4\Lip^2,\theta^*\right)\).

The first claim follows from Theorem \ref{thm:cvg_psgd_gen}(ii). The bound for the given \(\gamma\) is obtained by minimizing the right-hand side w.r.t. \(\gamma\), i.e. using the fact that the function \(\gamma:\frac{A}{\gamma}+B\gamma\) for \(A,B>0\) is minimized on \([0,+\infty)\) by \(\gamma^*=\sqrt{\frac{A}{B}}\) with value \(2\sqrt{AB}\).

For the second claim, the assumption that \(\sum_{k}\gamma_k^2<\infty\) ensures both that
\[\sum_k\gamma_k^2\frac{\abg}{N_k}<\infty\quad\text{and}\quad\sum_k\gamma_k^2\left(\frac{\bbg}{N_k}+4\Lip^2\right)<\infty, \]which is sufficient to apply Theorem \ref{thm:cvg_psgd_gen}(iii). Finally, if \(\liminf_k\mathcal{L}(\theta^k)>\mathcal{L}(\theta^*)\) on some event, then \[\sum_k\gamma_k\left(\mathcal{L}(\theta^k)-\mathcal{L}(\theta^*)\right)=\infty\] on this event, so this event has probability zero.

\subsection{Proof of Corollary \ref{cor:es_lip_budget}}\label{app:proof_lip_budget}

By Theorem \ref{thm:es_lip}(i) and since \(K+1=\frac{T}{n_\geng(N)}\), we have that
\[\E\left[\mathcal{L}\left(\hat\theta^K\right)\right]-\mathcal{L}(\theta^*)\le R_0\sqrt{\frac{h(N)}{T}},\]
where \(h(N):=\left(\frac{\mathcal{A}}{N}+4\Lip^2\right)n_\geng(N)\) (for \(\gdiff{}\) and \(\gmirrorfd{}\), replace \(\mathcal{A}\) by \(\tilde{\mathcal{A}}\) for \(\gqdiff{}{N}\)). Corollary \ref{cor:es_lip_budget} gives \(C_\geng\) for the minibatch size \(N\) minimizing \(h(N)\).\\
For \(\gdiff{}\), given that \(n_{\gdiff{}}(N)=N+1\), we get that
\[h(N)=\mathcal{A}\frac{N+1}{N}+4\Lip^2(N+1),\]
which is minimized at \(N=\frac{\sqrt{\mathcal{A}}}{2\Lip}\). The corresponding value is \(\left(\sqrt{\mathcal{A}}+2\Lip\right)^2\) leading to the desired bound. Similar computations give that for \(\gmirrorfd{}\), \(n_{\gmirrorfd{}}(N)=2N+1\) and consequently 
\[h(N)=\mathcal{A}\frac{2N+1}{N}+4\Lip^2(2N+1),\]
which yields an optimal batch size \(N=\frac{\sqrt{\mathcal{A}}}{2\sqrt{2}\Lip}\) and \(C_{\gmirrorfd{}}=\left(\sqrt{2\mathcal{A}}+2\Lip\right)^2\). Finally, we have that for \(\gqdiff{}{N}\), \(h(N)=\tilde{\mathcal{A}}+4\Lip^2N\) which is increasing, and \(N=2\) is the smallest admissible value.

\subsection{Proof of Theorem \ref{thm:es_smooth}}\label{app:proof_es_smooth}

By Proposition \ref{prop:es_psgd}, \(\tilde\Theta_{\Smo,\beta,\bar\kappa}\) and \(\Lambda\) satisfy Assumption \ref{ass:block_separable_metric}, \(\mathcal{L}\) is convex and, since \(\tilde\Theta_{\Smo,\beta,\bar\kappa}\subseteq\hat\Theta_{\Smo,\beta}\), \(\mathcal{L}\) is \(2\Smo\)-smooth w.r.t. \(\Lambda^{-1}\) on \(\tilde\Theta_{\Smo,\beta,\bar\kappa}\). As in the proof of Theorem \ref{thm:es_lip}, \(\bar\geng^{N_k}\) is unbiased conditionally on \(\theta^k\). By Theorem \ref{thm:bg_final_smooth}, it satisfies \eqref{eq:bgLambdaVar} on \(\tilde\Theta_{\Smo,\beta,\bar\kappa}\) with parameters \(\left(\frac{\abg}{N_k},\frac{\bbg}{N_k},\theta^*\right)\).
    
The first claim then follows from the second claim of Theorem \ref{thm:cvg_psgd_smo} (more precisely of Theorem \ref{thm:cvg_psgd_gen} in the smooth setting) with \(\SmoGen=2\Smo\). The given \(\gamma\) is obtained by minimizing the right-hand side as in Theorem \ref{thm:es_lip} and taking in account the upper-bound condition. 
    
The second claim follows from the summability result of Theorem \ref{thm:cvg_psgd_smo}. If \(\gamma_k\ge\gamma_{\min}\) for any \(k\in\bbN\), the series \(\sum_k\left(\mathcal{L}(\theta^{k+1})-\mathcal{L}(\theta^*)\right)\) of nonnegative terms converges, so its terms vanish.

\subsection{Proof of Corollary \ref{cor:es_smooth_budget}} \label{app:proof_smooth_budget}

With the given choice of \(K\) and \(N\), we have that \(N=\frac{\mathcal{A}_\geng(K+1)}{2\Smo^2R_0^2}\), hence
\[R_0\sqrt{\frac{N}{2(K+1)\mathcal{A}_\geng}}=\frac{1}{2\Smo}.\]
The step size given in Theorem \ref{thm:es_smooth}(i) is therefore \(\gamma=\frac{1}{2\Smo}\), and
\[\E\left[\mathcal{L}\left(\hat\theta^K\right)\right]-\mathcal{L}(\theta^*)\le\frac{2\Smo R_0^2}{K+1}=\varepsilon.\]
The total number of function evaluations is
\[T_\varepsilon(\geng)=(K+1)\left(c_\geng N+e_\geng\right)=\frac{2\Smo R_0^2}{\varepsilon}\left(\frac{c_\geng\mathcal{A}_\geng}{\Smo\varepsilon}+e_\geng\right)=\frac{2c_\geng\mathcal{A}_\geng R_0^2}{\varepsilon^2}+\frac{2e_\geng\Smo R_0^2}{\varepsilon}.\]
The second claim can be obtained by observing that, denoting \(C_1=2c_\geng\mathcal{A}_\geng R_0^2\) and \(C_2=2e_\geng \Smo R_0^2\), we have that
\(T_\varepsilon(\geng)=\frac{C_1+\varepsilon C_2}{\varepsilon^2}\) and consequently
\[\sqrt{\frac{C_1}{T_\varepsilon(\geng)}}+\frac{C_2}{T_\varepsilon(\geng)}=\frac{\varepsilon}{\sqrt{C_1+\varepsilon C_2}}\left(\sqrt{C_1}+\frac{\varepsilon C_2}{\sqrt{C_1+\varepsilon C_2}}   \right)\ge\varepsilon.
\]

\section{Computing the projections}\label{app:projections}

Let \(\Sigma\in\R^{d\times d}\) and \(\frac{\Sigma+\Sigma^T}{2}=U\operatorname{diag}(\lambda)U^T\) be an eigendecomposition. The projection onto \(\mathcal{K}_{\Lip,\beta}\) simply clips the eigenvalues:
\[\mathcal{P}_{\mathcal{K}_{\Lip,\beta}}(\Sigma)=U\operatorname{diag}\left(\max\left\{\lambda_i,\frac{\beta}{\Lip}\right\}\right)U^T.\]
More generally, \(\tilde{\mathcal{K}}_{\Smo,\beta,\bar\kappa}\) is a spectral set, so its projection writes \(U\operatorname{diag}\left(\mathcal{P}_C(\lambda)\right)U^T\) \cite{lewis1996convex}, where
\[C=\left\{\lambda\in\R^d,~\exists a\ge\sqrt{\beta/\Smo},~a\le\lambda_i\le\bar\kappa a\text{ for all } i\right\}.\]
The projection \(\mathcal{P}_C(\lambda)\) is obtained by clipping \(\lambda\) to \([a^*,\bar\kappa a^*]\), where \(a^*\) minimizes the convex one-dimensional function \(a\mapsto\sum_{i=1}^d\operatorname{dist}\left(\lambda_i,[a,\bar\kappa a]\right)^2\) on \([\sqrt{\beta/\Smo},+\infty)\).

\section{On the role of utility functions}\label{app:fitness}

Several methods rely on \textit{pseudo} gradient steps, involving what can be called \textit{utility weights} \cite{hansen2001completely,wierstra2014natural}. Such \textit{fitness shaping} takes the following form: given \(\left(z_i\right)_{i=1}^N\sim\search\),
\[\tilde\geng^N_{\mu,\Sigma}\left(\mu,\Sigma;\left(z_i\right)_{i=1}^N\right)=\frac{1}{N}\sum_{i=1}^Nu_i\score{\mu,\Sigma}(\mu+\Sigma z_i), \quad u_i=u\left(z_i,\left(z_j\right)_{j=1}^N\right).\]
In this context, the utility function \(u\) can take different forms. It is worth noticing that it allows recovering any of the estimators introduced before.

\paragraph{Rank-based utility} A common approach in Evolution Strategies (especially CMA-ES \cite{hansen2001completely,hansen2016cma}) is to adopt a rank-based utility function, i.e., given the above formulation, to define \(u_i\) as
\[u_i=\xi\left(\mathbf{rank}\left(f(\mu+\Sigma z_i);\left(f(\mu+\Sigma z_j)\right)_{j=1}^N\right)\right),\]
where \(\xi:\left\{1,\ldots,N\right\}\to[u_{\min},u_{\max}]\) is an increasing function and \(\mathbf{rank}\left(a_i,\left(a_j\right)_{j=1}^N\right)\) returns the rank of the \(i\)-th coefficient in increasing order (it is equal to \(1\) for the \(\arg\min\) of the sequence). Denoting by \(g^\mathbf{rank}_{\mu,\Sigma}\) the corresponding estimate, it is then straightforward to write that
\[\E_{z_i\sim\search}\left\| g^\mathbf{rank}_{\mu,\Sigma}\left(\mu,\Sigma;\left(z_i\right)_{i=1}^N\right)\right\|^2\le \underbrace{\max\left\{|u_{\min}|,|u_{\max}|\right\}^2}_{:=(\Delta u)^2}\E_{z\sim\search}\left\|\score{\mu,\Sigma}(\mu+\Sigma z)\right\|^2.\]
Then, given the score moment estimates from Proposition \ref{prop:score_values}, we get that without any assumption on the geometry of \(f\),
\[\begin{gathered}\E_{z_i\sim\search}\left\| g^\mathbf{rank}_{\mu}\left(\mu,\Sigma;\left(z_i\right)_{i=1}^N\right)\right\|^2\le c_\mu (\Delta u)^2\left\|\Sigma^{-1}\right\|^2_F, \\ \E_{z_i\sim\search}\left\| g^\mathbf{rank}_{\Sigma}\left(\mu,\Sigma;\left(z_i\right)_{i=1}^N\right)\right\|_F^2\le c_\Sigma (\Delta u)^2\left\|\Sigma^{-1}\right\|^2_F,\end{gathered}\]
for some \((c_\mu,c_\Sigma)\in\R^+\times \R^+\) depending on \(\base\).

\paragraph{Recovering the \(0\)-PO \cite{naldi2026convergence}} Although the considered method only involves an update of the location \(\mu\) for an isotropic Gaussian density, it appears that the update can be written as
\[\mu^{k+1}=\mu^k+\sqrt{\lambda\delta}\sum_{i=1}^Nu_iz_i=\mu^k+\lambda\delta\sum_{i=1}^Nu_i\score{\mu}(\mu^k+\sqrt{\lambda\delta}z_i),\quad u_i=\frac{\exp(-f(\mu^k+\sqrt{\lambda\delta}z_i)/\delta)}{\sum_{j=1}^N\exp(-f(\mu^k+\sqrt{\lambda\delta}z_j)/\delta)},\]
with \(z_i\sim\search\). This suggests defining the following pseudo gradient
\[\geng^{0\mathbf{prox}}_{\mu,\Sigma}\left(\mu,\Sigma;\left(z_j\right)_{j=1}^N\right)=-\sum_{i=1}^Nu_i\score{\mu,\Sigma}(\mu+\Sigma z_i), \quad u_i=\frac{\exp(-f(\mu+\Sigma z_i)/\delta)}{\sum_{j=1}^N\exp(-f(\mu+\Sigma z_j)/\delta)}.\]
Then, since \(u_i\in[0,1]\) and \(\sum_{i=1}^Nu_i=1\), Jensen's inequality ensures that
\[\left\|\geng^{0\mathbf{prox}}_{\mu,\Sigma}\left(\mu,\Sigma;\left(z_j\right)_{j=1}^N\right) \right\|^2\le\sum_{i=1}^Nu_i\left\|\score{\mu,\Sigma}(\mu+\Sigma z_i)\right\|^2\le\sum_{i=1}^N\left\|\score{\mu,\Sigma}(\mu+\Sigma z_i)\right\|^2,\]
so that \(\E_{z_i\sim\search}\left\|\geng^{0\mathbf{prox}}_{\mu,\Sigma}\left(\mu,\Sigma;\left(z_j\right)_{j=1}^N\right) \right\|^2\le N c_{\mu,\Sigma}\left\|\Sigma^{-1}\right\|^2_F\).

In both cases, choosing a utility function unrelated to the gradient of \(\data\) ensures that, as long as the lowest singular value of \(\Sigma\) is bounded away from \(0\), the second moment of these objects remains bounded, for any function \(f\). On the other hand, such an approach makes the whole variational interpretation collapse since \(\geng^{\mathbf{rank}}\) and \(\geng^{0\mathbf{prox}}\) are not approximating \(\nabla \data\). In other words, the practical advantage of fitness shaping is clear, enabling to get bounds independently from the considered function, and consequently to set \textit{universal} hyperparameters. The downside is a potential lack of theoretical understanding, since the underlying minimization problem is altered.

\end{document}